\documentclass{interact}
\usepackage[T1]{fontenc}
\usepackage[utf8]{inputenc}
\usepackage{url}
\usepackage{tikz}
\usetikzlibrary{arrows.meta}
\usepackage{pgfplots}
\pgfplotsset{compat=1.18}
\usepackage[numbers,sort&compress]{natbib}
\bibpunct[, ]{[}{]}{,}{n}{,}{,}
\renewcommand\bibfont{\fontsize{10}{12}\selectfont}
\theoremstyle{plain}
\newtheorem{lemma}{Lemma}
\newtheorem{theorem}{Theorem}
\allowdisplaybreaks[1]
\begin{document}
\articletype{Research Article}
\title{Identifiability of integrated internal heat generation and optimal experimental design in multilayer slabs}
\author{
\name{Andrii Siasiev\thanks{CONTACT Andrii Siasiev. Email: syasevandr@gmail.com}}
\affil{Department of Mathematical Analysis and Optimization, Oles Honchar Dnipro National University, Dnipro, Ukraine}
}
\maketitle

\begin{abstract}
We investigate identifiability of integrated heat generation per unit area from an unknown fixed source in steady multilayer heat conduction using thickness-averaged temperatures and known internal properties. A three-functional representation establishes the minimum number of symmetric experiments: two when the resistance centre coincides with the midplane, three otherwise. Independent boundary control yields a necessary and sufficient two-experiment criterion and a globally optimal nominal matched design under rectangular resistance constraints. Guaranteed interval bounds hold for nonnegative sources under bounded errors and a positive sensitivity lower bound. Layer midpoint readings recover mean temperature differences exactly; finite-volume calculations corroborate the analysis.
\end{abstract}


\section{Introduction}

\medskip
\noindent\textbf{Motivation.}
Quantifying internal heat generation is important in assessing the thermal state of multilayer structures. Such problems arise, for example, in the analysis of layered composite materials and electronic components~\cite{haji2003,milewski2025}. The spatial distribution of the sources may be unknown, and only limited temperature observations may be available.

In some thermal diagnostic problems, only the integrated source strength is required, rather than its spatial distribution. Reconstructing the entire distribution is unnecessary in this setting. Nevertheless, sources of equal integrated strength may produce different temperature fields, while identical temperature observations need not correspond to equal total generation.

Under steady one-dimensional heat transfer without lateral losses, total heat generation can be obtained from the balance of fluxes at the external surfaces. A different inverse problem arises when separate boundary observations are unavailable or insufficiently reliable but internal temperature measurements are accessible. Can the integrated strength of an unknown source then be uniquely determined, without reconstructing its spatial distribution, by deliberately varying the heat transfer conditions?

For a multilayer slab, the answer depends not only on the number of observations but also on its thermal structure, in particular the layer conductivities and interfacial thermal resistances. This motivates the determination of the minimum number of observations, the conditions for identifiability of the target quantity and methods for stable recovery in the presence of errors.

\medskip
\noindent\textbf{Related work.}
Using a quadratic representation of the temperature field, Boichuk and Lazoryk~\cite{boychyk2026} derived relations for the characteristics of the right boundary of a thin slab in transient heat conduction. In Remark 2, they suggested extending the analysis to a piecewise homogeneous slab with perfect and imperfect thermal contacts. The present work differs in considering a steady problem for an arbitrary finite number of layers and identifying the integrated strength of a distributed source rather than an external boundary characteristic.

Haji-Sheikh et al.~\cite{haji2003} derived analytical representations of steady temperature fields in multilayer bodies with various boundary conditions, including thermal contact resistances. Zhou et al.~\cite{zhou2021} analysed heat transfer in a multilayer rectangular body with a spatially varying heat transfer coefficient, allowing for internal heat generation and contact resistances. Umbricht et al.~\cite{umbricht2025} developed an analytical solution and a numerical scheme for a transient one-dimensional multilayer problem involving diffusion, advection, sources and contact resistances. These studies model the temperature field for prescribed heat exchange conditions and known source terms. Here the direct solution instead provides the basis for an inverse problem: which changes in boundary resistances permit unique recovery of the unknown integrated source strength?

The relationship between mean temperature and source distribution was considered in~\cite{melese1973}. According to its abstract, the study examines nonuniform sources of equal prescribed total strength in slabs and shells and assesses the influence of source distribution on temperature characteristics, including mean temperatures. In our formulation, the integrated generation is unknown, and the influence of the source distribution on its recovery is to be eliminated by selecting the heat transfer conditions.

For homogeneous media with Robin boundary conditions, the explicit Green function in~\cite[Proposition 2.3]{langford2022} gives, upon averaging, an affine dependence of mean temperature on symmetric boundary resistance. The authors of~\cite{betsakos2023} determine source distributions that extremize temperature characteristics for prescribed integrated generation and constraints on the source. Extremal convex integral means of solutions of the one-dimensional Poisson equation are studied in~\cite{papadimitriou2025}. Unlike these formulations for homogeneous media, our study determines which thermal structures of a multilayer slab permit recovery of unknown integrated generation from two observations under symmetric heat transfer, and when a third observation is necessary.

Integral temperature data are also used in inverse problems. In~\cite{koleva2024}, two spatial integral observations are used to reconstruct time-dependent external boundary conditions in a two-dimensional problem with internal contact conditions. In contrast, here boundary resistances are known and serve as control parameters, while internal heat generation is to be determined. In~\cite{hao2014}, weighted spatial and temporal observations are used to recover the spatial and temporal components of a source. A variational approach to identifying a source from integral or final-time observations is investigated in~\cite{oanh2023}. We restrict attention to recovering a single functional of an arbitrary fixed spatial source, which makes it possible to determine the minimum number of steady observations.

A particularly relevant steady inverse problem is investigated in~\cite[Sections 2.7.2 and 3.3]{milewski2025}: a numerical approach is proposed for identifying thermal parameters and a source in a heterogeneous medium from pointwise temperatures; for the source, the case of a single unknown parameter representing constant volumetric heat generation is examined in detail. Our approach neither assumes spatially constant heat generation nor prescribes a parametric source profile. Integrated generation is recovered analytically over the entire source class considered.

In~\cite{berger2017}, a Fisher information matrix is used to select experimental conditions for identifying thermal and hygrothermal parameters, including sensor locations and boundary regimes. In~\cite{jumabekova2020}, D-optimality is used to select observation duration for estimating the thermal conductivity of a multilayer wall. In contrast, our design problem is addressed after exact functional identifiability conditions have been established: for fixed bounds on temperature errors, matched boundary resistances are chosen to minimize the worst-case absolute error in recovering integrated generation.

The studies reviewed therefore offer direct and inverse heat transfer models, methods for determining temperature characteristics under nonuniform heat generation, and optimal measurement design. However, the literature examined does not provide a rigorous answer to the question of the minimum number and matching of steady boundary regimes required to identify the integrated generation of an arbitrary fixed source in a multilayer slab with imperfect thermal contacts from mean temperatures. This is the question addressed here.

\medskip
\noindent\textbf{Objective.} To develop and mathematically justify a method for recovering the integrated strength of an unknown distributed source in a multilayer slab under controlled heat transfer conditions, and to establish the conditions for unique and stable recovery.

\medskip
\noindent\textbf{Specific objectives.}
\begin{enumerate}
\setlength{\itemsep}{0pt}
\setlength{\parsep}{0pt}
\setlength{\topsep}{3pt}
\item Derive a representation of the observation operator accounting for interfacial temperature jumps, and establish the independence of its constituent functionals.
\item Determine the minimum number of symmetric experiments as a function of the thermal structure of the slab.
\item Establish a necessary and sufficient condition for identifiability of integrated generation from two observations under independent control of boundary heat transfer.
\item Determine an optimal nominal matched design subject to prescribed bounds on boundary resistances.
\item Derive guaranteed bounds on integrated generation under bounded errors in boundary resistances and temperature observations.
\item Perform numerical verification and identify conditions for possible physical implementation.
\end{enumerate}

\noindent\textbf{Mathematical contributions.} In contrast to the formulations reviewed above, the following results are established for a multilayer slab with known thermal characteristics and an arbitrary fixed distributed source:
\begin{enumerate}
\setlength{\itemsep}{3pt}
\setlength{\parsep}{0pt}
\setlength{\topsep}{3pt}
\item An exact criterion for the minimum number of symmetric steady experiments is established: two experiments with distinct resistances are necessary and sufficient when the centre of internal thermal resistance coincides with the midplane ($A=S/2$), and three otherwise. Here $S$ is the total internal thermal resistance and $A$ is the thickness-average of accumulated resistance. The necessity of these numbers of observations is proved also for nonnegative sources.
\item A necessary and sufficient matching condition for two independently controlled regimes ($\gamma_1=\gamma_2$ with distinct right boundary resistances, where $\gamma_i=(z_{L,i}+A)/(z_{L,i}+z_{R,i}+S)$) yields exact identification of integrated generation without reconstructing the spatial source profile. Two experiments can thus suffice even for a thermally asymmetric slab.
\item For a rectangular admissible region of boundary resistances, a globally optimal design within the class of two matched experiments is constructed analytically for exactly known resistances and fixed bounds on observation errors. The optimality criterion is minimization of the worst-case absolute error in determining integrated generation.
\item For nonnegative sources with positive total generation, guaranteed two-sided bounds on integrated generation are derived under bounded errors in boundary resistances and temperatures. The bounds require no linearization with respect to errors and apply when the lower sensitivity bound is positive and the internal thermal characteristics are known.
\end{enumerate}

\medskip
\noindent\textbf{Practical relevance.} The criteria allow the number and parameters of steady regimes required for identification to be selected before measurement within the assumed model. For a fixed source, the difference between mean temperatures can be obtained from weighted differences of sensor readings at layer midpoints. Potential applications include thermal diagnostics of multilayer electronic modules and composite panels with embedded heat sources, where internal temperature observations are available but estimating total flux from boundary measurements is difficult, provided that the model assumptions hold.

\section{Multilayer slab model and observation operator}
\subsection{Problem formulation}

Consider a multilayer slab of thickness $d>0$, consisting of $N$ homogeneous layers separated by the planes
\[
0=x_0<x_1<\ldots<x_N=d.
\]
Assume steady one-dimensional heat transfer and known geometric and thermophysical characteristics. The thermal conductivity $\lambda(x)=\lambda_i>0$ is constant within each layer $(x_{i-1},x_i)$, $i=1,\ldots,N$. Interfacial thermal resistances $R_k\geq0$, $k=1,\ldots,N-1$, are prescribed ($R_k=0$ corresponds to perfect contact).

Let $u(x)$ be the temperature and $Q\in L^1(0,d)$ the unknown volumetric heat generation rate. In each layer, the steady heat conduction equation and Fourier's law take the form
\begin{equation}
-\frac{d}{dx}\left(\lambda_i\frac{du}{dx}\right)=Q(x),
\qquad J(x)=-\lambda_i\frac{du}{dx},
\label{eq:heat}
\end{equation}
where $J$ is the heat flux density, positive in the direction of the $x$-axis. Solutions are understood in the class of functions whose temperature and flux are absolutely continuous on each closed layer, with one-sided traces at interfaces. There are no concentrated heat sources at the interfaces, where flux continuity and a temperature jump are imposed:
\begin{equation}
\begin{aligned}
J(x_k-0)&=J(x_k+0)=J(x_k),\\
u(x_k-0)-u(x_k+0)&=R_kJ(x_k).
\end{aligned}
\label{eq:interface}
\end{equation}

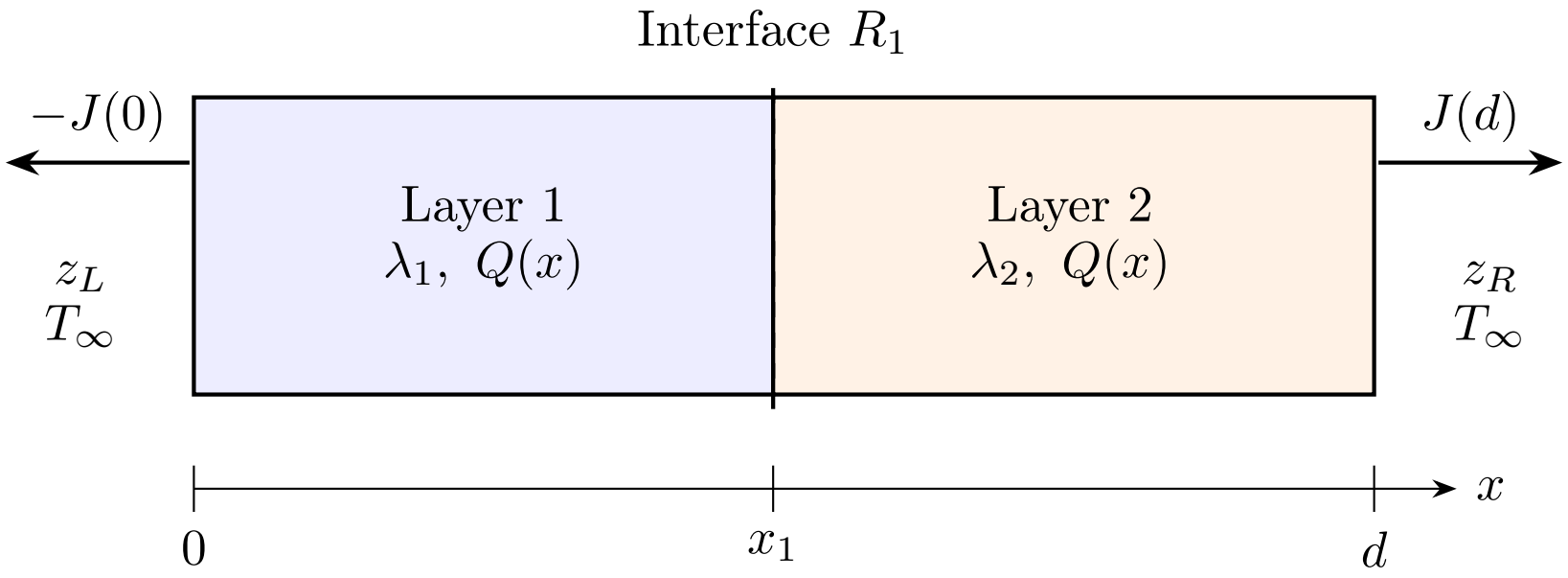
\begin{figure}[htbp]
\centering
\begin{tikzpicture}[x=1cm,y=1cm,>=Stealth,font=\small]
\draw[fill=blue!7,thick] (0,0) rectangle (4.0,2.05);
\draw[fill=orange!10,thick] (4.0,0) rectangle (8.15,2.05);
\draw[thick,dashed] (4.0,-.1)--(4.0,2.2);
\node[align=center] at (2,1.08) {Layer 1\\$\lambda_1,\ Q(x)$};
\node[align=center] at (6.05,1.08) {Layer 2\\$\lambda_2,\ Q(x)$};
\node[above] at (4.0,2.22) {Interface $R_1$};
\draw[->,thick] (-.03,1.6)--(-1.3,1.6) node[midway,above] {$-J(0)$};
\draw[->,thick] (8.18,1.6)--(9.45,1.6) node[midway,above] {$J(d)$};
\node[align=center] at (-.78,.62) {$z_L$\\$T_\infty$};
\node[align=center] at (8.95,.62) {$z_R$\\$T_\infty$};
\draw[->] (0,-.65)--(8.72,-.65) node[right] {$x$};
\foreach \p/\a in {0/0,4/x_1,8.15/d} {
\draw (\p,-.49)--(\p,-.81);
\node[below] at (\p,-.81) {$\a$};
}
\end{tikzpicture}
\caption{Schematic of the heat conduction problem for a two-layer slab. The arrows indicate the positive outward heat flux directions.}
\label{fig:model}
\end{figure}

Convective heat exchange is maintained at both external surfaces with positive heat transfer coefficients $h_L$ and $h_R$. Within each experiment, the ambient temperature $T_\infty$ is the same at both surfaces and is known. Introduce the excess temperature $\theta(x)=u(x)-T_\infty$ and the boundary thermal resistances $z_L=1/h_L$, $z_R=1/h_R$. Then
\begin{equation}
\theta(0)=-z_L J(0),\qquad
\theta(d)=z_R J(d),\qquad z_L,z_R>0.
\label{eq:boundary}
\end{equation}
The signs in \eqref{eq:boundary} follow from the opposite directions of the outward normals at the left and right surfaces. Figure~\ref{fig:model} illustrates the model.

In each experiment, the observation is the thickness-averaged excess temperature
\begin{equation}
Y=\frac{1}{d}\int\limits_{0}^{d}\theta(x)\,dx.
\label{eq:Y}
\end{equation}
The quantity of interest is the integrated heat generation per unit cross-sectional area of the slab:
\begin{equation}
P=\int\limits_{0}^{d} Q(x)\,dx.
\label{eq:P}
\end{equation}

The inverse problem considered here is to recover the functional \eqref{eq:P}, rather than the spatial distribution $Q$. Steady experiments are performed with different boundary resistances. The source $Q$, geometry, layer conductivities and internal contact resistances remain unchanged between experiments. The common ambient temperature may vary between experiments; each observation \eqref{eq:Y} is evaluated relative to the corresponding known $T_\infty$.

If both surface temperatures and the heat transfer coefficients were known, the heat balance would already yield, from a single experiment,
\begin{equation}
P=J(d)-J(0)=\frac{\theta(0)}{z_L}+\frac{\theta(d)}{z_R}.
\label{eq:balance}
\end{equation}
The present work concerns a different information setting: separate surface temperatures are not used, and the only data are the mean values \eqref{eq:Y}.

\subsection{Resistance-based representation}

Introduce the accumulated thermal resistance
\begin{equation}
r(x)=\int\limits_{0}^{x}\frac{ds}{\lambda(s)}+\sum_{x_k<x}R_k,
\qquad S=r(d),\qquad A=\frac{1}{d}\int\limits_{0}^{d} r(x)\,dx .
\label{eq:r}
\end{equation}
Here $S$ denotes the total internal thermal resistance of the slab, and $A$ the thickness-average of accumulated resistance. Since $\lambda_i>0$, we have $0<A<S$. The value assigned to $r$ at an interface does not affect Lebesgue integrals. The associated thermal resistance measure is
\begin{equation}
dr(s)=\frac{ds}{\lambda(s)}+\sum_{k=1}^{N-1}R_k\,\delta_{x_k}(ds),
\label{eq:dr}
\end{equation}
where $\delta_{x_k}$ is the unit point measure at $x_k$.

Besides $P$, consider two linear functionals of the source:
\begin{equation}
\Phi=\int\limits_{0}^{d}[S-r(s)]Q(s)\,ds,\qquad
B=\int\limits_{0}^{d} b(s)Q(s)\,ds,
\label{eq:PhiB}
\end{equation}
where
\begin{equation}
b(s)=\frac{1}{d}\int\limits_{s}^{d}[r(x)-r(s)]\,dx.
\label{eq:b}
\end{equation}
The quantities $S$, $A$ and the function $b$ are determined by the known slab structure and do not depend on boundary resistances. Hence, for a fixed source, $P$, $\Phi$ and $B$ are the same in all experiments.

\subsection{Observation operator and independence of functionals}

\begin{lemma}\label{lem:observation}
For every $Q\in L^1(0,d)$ and $z_L,z_R>0$, the mean excess temperature of the unique steady solution to \eqref{eq:heat}--\eqref{eq:boundary} can be represented as
\begin{equation}
Y=\gamma z_R P+\gamma\Phi-B,\qquad
\gamma=\frac{z_L+A}{z_L+z_R+S}\in(0,1).
\label{eq:observation}
\end{equation}
\end{lemma}

\begin{proof}
Equation \eqref{eq:heat} and flux continuity imply $J'=Q$ almost everywhere in $(0,d)$. Consequently,
\begin{equation}
J(x)=J_0+F(x),\qquad
F(x)=\int\limits_{0}^{x} Q(s)\,ds,\qquad J_0=J(0).
\label{eq:flux}
\end{equation}
Integrating the temperature gradient within the layers, accounting for the temperature jumps at interfaces and using the left boundary condition, we obtain
\begin{equation}
\theta(x)=-[z_L+r(x)]J_0-\int\limits_{(0,x)} F(s)\,dr(s)
\label{eq:theta_stieltjes}
\end{equation}
for $x\in(0,d]\setminus\{x_1,\ldots,x_{N-1}\}$. The function $F$ is absolutely continuous on $[0,d]$ and is therefore continuous at the interfaces. The measure \eqref{eq:dr} satisfies $dr((0,x))=r(x)$, and the integral in \eqref{eq:theta_stieltjes} includes the atoms $R_k F(x_k)$ at $x_k<x$. By Fubini's theorem,
\begin{equation}
\int\limits_{(0,x)} F(s)\,dr(s)
=\int\limits_{0}^{x}[r(x)-r(s)]Q(s)\,ds.
\label{eq:fubini}
\end{equation}
The interchange of integrals is justified because the measure $dr$ is finite and $Q\in L^1(0,d)$.

Since $F(d)=P$, the right boundary condition and \eqref{eq:theta_stieltjes}--\eqref{eq:fubini} yield
\[
-(z_L+S)J_0-\Phi=z_R(J_0+P),
\]
and hence
\begin{equation}
J_0=-\frac{z_R P+\Phi}{z_L+z_R+S}.
\label{eq:J0}
\end{equation}
The denominator is positive, so $J_0$ is uniquely determined. Equations \eqref{eq:flux} and \eqref{eq:theta_stieltjes} determine a solution that is absolutely continuous within each layer and has the required one-sided traces and jumps. This also establishes existence and uniqueness in the specified class.

Averaging \eqref{eq:theta_stieltjes} over the thickness and again applying Fubini's theorem, using \eqref{eq:r} and \eqref{eq:b}, gives
\begin{equation}
Y=-(z_L+A)J_0-B.
\label{eq:YJ}
\end{equation}
Substitution of \eqref{eq:J0} into \eqref{eq:YJ} yields \eqref{eq:observation}.
\end{proof}

Thus, the observation is a linear functional of the source:
\begin{equation}
Y(z_L,z_R)=\int\limits_{0}^{d} w(s;z_L,z_R)Q(s)\,ds,\qquad
w(s;z_L,z_R)=\gamma[z_R+S-r(s)]-b(s).
\label{eq:weight}
\end{equation}
For any number of experiments, the dependence of the observations on the unknown spatial source distribution is described by the three scalar functionals $P,\Phi,B$.

\begin{lemma}\label{lem:independence}
The functionals $P$, $\Phi$ and $B$ are linearly independent on $L^1(0,d)$. Moreover, the mapping
\[
\mathcal{M}:Q\mapsto(P,\Phi,B)
\]
maps $L^\infty(0,d)$ onto $\mathbb{R}^3$.
\end{lemma}

\begin{proof}
Denote the weight functions of these functionals by
\[
g_1(s)=1,\qquad g_2(s)=S-r(s),\qquad g_3(s)=b(s).
\]
On any open layer $I_i=(x_{i-1},x_i)$, the function $r$ is affine and $r'(s)=1/\lambda_i$. Differentiating \eqref{eq:b} within that layer gives
\begin{equation}
b'(s)=-\frac{d-s}{d\lambda_i},\qquad
b''(s)=\frac{1}{d\lambda_i}>0.
\label{eq:bder}
\end{equation}
Consequently, $g_1$ is constant, $g_2$ is affine with nonzero slope, and $g_3$ is quadratic with nonzero leading coefficient. Thus $g_1,g_2,g_3$ are linearly independent already on $I_i$ and, in particular, in $L^2(0,d)$.

All three weights are bounded. Their Gram matrix
\[
G_{jk}=\int\limits_{0}^{d} g_j(s)g_k(s)\,ds,\qquad j,k=1,2,3,
\]
is positive definite because, for any $c\in\mathbb R^3$, $c\ne0$,
\[
c^{\mathsf T} G c=\int\limits_{0}^{d}\left(\sum_{k=1}^3 c_k g_k(s)\right)^2 ds>0 .
\]
For arbitrary $v\in\mathbb R^3$, the system $Gc=v$ has a unique solution. The function $Q(s)=\sum_{k=1}^3c_k g_k(s)$ is bounded and satisfies $\mathcal M Q=v$. This proves both assertions.
\end{proof}

In what follows, identifiability of $P$ means that equality of the observations of two admissible sources in a specified set of experiments implies equality of their integrated generation. Even the entire collection of observations at different positive boundary resistances does not uniquely determine an arbitrary profile $Q$: it depends on only three functionals, whose common kernel is infinite-dimensional. Lemma~\ref{lem:independence} allows all three functionals to be varied independently. For the class of nonnegative sources, the corresponding small perturbations can be constructed around a strictly positive constant source: if $H\in L^\infty(0,d)$, then $Q_0+\varepsilon H\geq0$ for $Q_0>0$ and sufficiently small $|\varepsilon|$.

\section{Minimum number of symmetric experiments}

\subsection{Criterion for identifiability of integrated generation}

First consider experiments for which heat transfer is identical at the two outer surfaces of the slab: $z_L=z_R=z>0$. The value of $z$ may vary between experiments. By \eqref{eq:observation},
\begin{equation}
Y(z)=\frac{(z+A)(zP+\Phi)}{2z+S}-B.
\label{eq:sym_observation}
\end{equation}
Polynomial division of the rational expression yields the canonical form
\begin{equation}
Y(z)=\frac{P}{2}z+C+\frac{D}{2z+S},
\label{eq:sym_canonical}
\end{equation}
where
\begin{equation}
\begin{aligned}
C&=\frac{PA}{2}+\frac{\Phi-PS/2}{2}-B,\\
D&=(\Phi-PS/2)(A-S/2).
\end{aligned}
\label{eq:CD}
\end{equation}
If $A=S/2$, the last term in \eqref{eq:sym_canonical} vanishes for every source. Otherwise, the dependence on $z$ is generally not affine, and the unknown coefficient $D$ must be taken into account when recovering $P$.

\begin{theorem}\label{thm:symmetric}
Suppose that the thermophysical characteristics of the multilayer slab are known and the source $Q\in L^1(0,d)$ is unchanged between steady experiments. Under symmetric heat transfer, the minimum number of error-free observations of mean excess temperature required to determine $P$ uniquely over the entire source class is
\begin{equation}
m_{\min}=
\begin{cases}
2,& A=S/2,\\
3,& A\ne S/2.
\end{cases}
\label{eq:min_count}
\end{equation}
In each case, any set of the indicated number of pairwise distinct positive resistances $z$ is sufficient. The assertion remains valid when the admissible source class is restricted to $Q\geq0$ almost everywhere.
\end{theorem}

\begin{proof}
\textit{Sufficiency.} If $A=S/2$, then $D=0$ and \eqref{eq:sym_canonical} reduces to $Y(z)=Pz/2+C$. For two distinct values $z_1,z_2$, we obtain
\begin{equation}
P=2\frac{Y(z_2)-Y(z_1)}{z_2-z_1}.
\label{eq:P2_sym}
\end{equation}

Now suppose $A\ne S/2$. Multiplying \eqref{eq:sym_observation} by $2z+S$ gives a polynomial of degree at most two:
\begin{equation}
\begin{aligned}
\mathcal{G}(z)&=(2z+S)Y(z)=Pz^2+a_1z+a_0,\\
a_1&=AP+\Phi-2B,\quad a_0=A\Phi-SB.
\end{aligned}
\label{eq:poly_sym}
\end{equation}
Three observations $Y(z_i)$ at pairwise distinct points $z_i$, $i=1,2,3$, determine the polynomial $\mathcal{G}$ uniquely. In particular, extracting the coefficient of $z^2$ in the Lagrange interpolation formula gives
\begin{equation}
P=\sum_{i=1}^{3}
\frac{(2z_i+S)Y(z_i)}
{\displaystyle\prod_{\substack{1\leq j\leq3\\j\ne i}}(z_i-z_j)}.
\label{eq:P3_sym}
\end{equation}
This establishes the sufficiency of three observations.

\textit{Necessity.} By Lemma~\ref{lem:independence}, the components of $(P,\Phi,B)$ can be varied independently by bounded source perturbations.

When $A=S/2$, the quantities $P$ and $C$ are independent because $C=\Phi/2-B$. For any fixed $z_1>0$, the changes $\Delta P=1$ and $\Delta C=-z_1/2$ leave $Y(z_1)$ unchanged. Hence there exists a bounded source perturbation for which $\Delta P\ne0$ and $\Delta Y(z_1)=0$. A single observation is insufficient.

If $A\ne S/2$, the linear transformation $(P,\Phi,B)\mapsto(P,a_1,a_0)$ is invertible: for fixed $P$, the determinant of the coefficient matrix for $\Phi$ and $B$ is $2A-S\ne0$. By Lemma~\ref{lem:independence}, for any pair of distinct prescribed resistances $z_1,z_2>0$ there exists a bounded function $H$ inducing the polynomial perturbation
\begin{equation}
\Delta\mathcal{G}(z)=(z-z_1)(z-z_2).
\label{eq:kernel_poly}
\end{equation}
Here $\Delta P=1$, but $\Delta\mathcal{G}(z_1)=\Delta\mathcal{G}(z_2)=0$. Since $2z_i+S>0$, the corresponding changes in observations also vanish. Two experiments do not identify $P$; a fortiori, one experiment is insufficient, as it can be supplemented by a second with a distinct resistance.

In both cases, the constructed perturbation $H$ belongs to $L^\infty(0,d)$. To prove necessity on the class of nonnegative sources, consider a strictly positive constant source $Q_0$ and the source $Q_0+\varepsilon H$, where $0<|\varepsilon|<Q_0/\|H\|_{\infty}$. Both sources are positive almost everywhere and produce identical observations in the selected experiments, but have different integrated generation. Formulae \eqref{eq:P2_sym} and \eqref{eq:P3_sym} require no sign restriction on $Q$ and apply, in particular, to nonnegative sources.
\end{proof}

Thus, the number of observations required is governed not by the number of layers but by the relationship between two characteristics of the thermal structure, $A$ and $S$. Repetition at the same resistance provides no new independent error-free observation.

\subsection{Geometric interpretation of the condition $A=S/2$}

Introduce the coordinate of the centre of thermal resistance
\begin{equation}
x_R=\frac{1}{S}\int\limits_{(0,d)}s\,dr(s)
=\frac{\displaystyle\int\limits_{0}^{d}\frac{s}{\lambda(s)}\,ds
+\displaystyle\sum_{k=1}^{N-1} R_k x_k}{S}.
\label{eq:center_resistance}
\end{equation}
This accounts for both the distributed resistance of the layers and the concentrated resistance at interfaces. By Fubini's theorem applied to the accumulated resistance,
\[
A=\frac{1}{d}\int\limits_{(0,d)}(d-s)\,dr(s)
=S\left(1-\frac{x_R}{d}\right).
\]
Consequently,
\begin{equation}
A=\frac{S}{2}\quad\Longleftrightarrow\quad x_R=\frac{d}{2}.
\label{eq:center_equiv}
\end{equation}

\begin{figure}[htbp]
\centering
\begin{tikzpicture}[x=1cm,y=1cm,font=\small,>=Stealth]
\begin{scope}
\node[font=\small\bfseries] at (2.8,2.87) {(a) $A=S/2$};
\draw[fill=blue!8] (0,.55) rectangle (5.6,1.00);
\node at (1.3,.775) {$ds/\lambda$};
\draw[orange!85!black,very thick,->] (2.8,.55)--(2.8,1.82);
\node[above,orange!80!black] at (2.8,1.83) {$R=d/\lambda$};
\draw[->] (0,.20)--(6.03,.20) node[right] {$x$};
\foreach \a in {0,2.8,5.6} {\draw (\a,.11)--(\a,.31);}
\node[below] at (0,.11) {$0$};
\node[below] at (2.8,.11) {$d/2$};
\node[below] at (5.6,.11) {$d$};
\fill[blue!70!black] (2.8,-.52) -- (2.71,-.63) -- (2.8,-.74) -- (2.89,-.63) --cycle;
\node[below,blue!70!black] at (2.8,-.74) {$x_R=d/2$};
\end{scope}
\begin{scope}[xshift=7.62cm]
\node[font=\small\bfseries] at (2.8,2.87) {(b) $A\ne S/2$};
\draw[fill=blue!8] (0,.55) rectangle (5.6,1.00);
\node at (3.95,.775) {$ds/\lambda$};
\draw[orange!85!black,very thick,->] (1.4,.55)--(1.4,1.82);
\node[above,orange!80!black] at (1.4,1.83) {$R=d/\lambda$};
\draw[->] (0,.20)--(6.03,.20) node[right] {$x$};
\foreach \a in {0,1.4,2.8,5.6} {\draw (\a,.11)--(\a,.31);}
\node[below] at (0,.11) {$0$};
\node[below] at (1.4,.11) {$d/4$};
\node[below] at (2.8,.11) {$d/2$};
\node[below] at (5.6,.11) {$d$};
\draw[densely dashed,gray] (2.8,.35)--(2.8,1.20);
\fill[blue!70!black] (2.1,-.52) -- (2.01,-.63) -- (2.1,-.74) -- (2.19,-.63) --cycle;
\node[below,blue!70!black] at (2.1,-.74) {$x_R=3d/8$};
\end{scope}
\end{tikzpicture}
\caption{Illustration of criterion \eqref{eq:center_equiv} for constant thermal conductivity $\lambda$ and a single contact resistance $R=d/\lambda$ (total resistance $S=2d/\lambda$). An interface at the midplane (a) preserves the resistance centre, whereas an interface at $d/4$ (b) shifts it. The strip represents distributed resistance; the arrow represents concentrated resistance.}
\label{fig:center}
\end{figure}
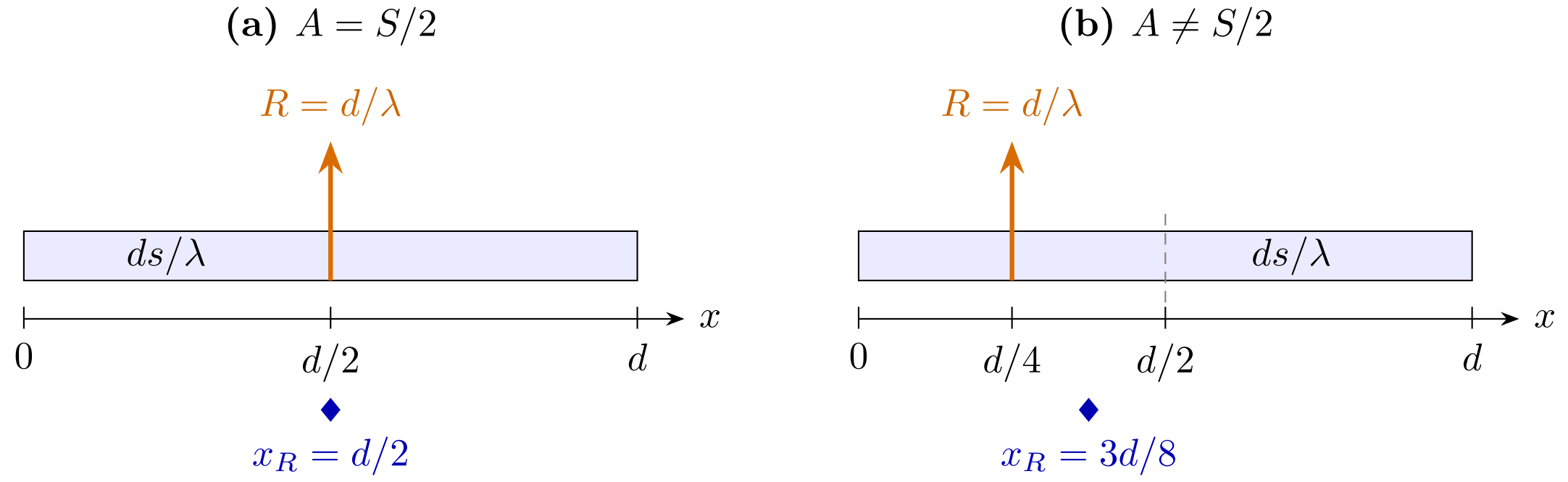

The criterion for two symmetric experiments means that the centre of thermal resistance coincides with the midplane of the slab (Figure~\ref{fig:center}). Mirror symmetry of the resistance distribution is sufficient, but not necessary. Symmetry of the source $Q$ is not assumed.

For a two-layer slab with interface $x_1=a$, conductivities $\lambda_1,\lambda_2$ and contact resistance $R_1=R$, it follows directly from \eqref{eq:r} that
\begin{equation}
A-\frac{S}{2}=
\frac{a(d-a)(1/\lambda_1-1/\lambda_2)+(d-2a)R}{2d}.
\label{eq:two_layer_criterion}
\end{equation}
Thus $A=S/2$ may hold even for unequal layer conductivities, through compensation of distributed and contact resistance contributions.

For a homogeneous slab without internal contact resistance, $r(x)=x/\lambda$, $S=d/\lambda$ and $A=d/(2\lambda)$. In this case, formula \eqref{eq:P2_sym} holds irrespective of the spatial source distribution and does not involve the thermal conductivity. This special case is distinct from the general criterion \eqref{eq:center_equiv} for multilayer structures.

It is also important to distinguish $A=S/2$, a property of the slab, from $\Phi=PS/2$, a property of a particular source. If $A\ne S/2$ but $\Phi=PS/2$, then $D=0$ for that source and the two-point formula \eqref{eq:P2_sym} happens to give the correct result. This does not ensure identifiability over the entire source class. In general, the bias of the two-point estimate
\[
\widehat P_2=2\frac{Y(z_2)-Y(z_1)}{z_2-z_1}
\]
is obtained from \eqref{eq:sym_canonical}:
\begin{equation}
\widehat P_2-P=-\frac{4D}{(2z_1+S)(2z_2+S)}.
\label{eq:bias_sym}
\end{equation}
The magnitude and sign of the bias depend on the source distribution.

\subsection{Exact counterexample and numerical illustration of nonuniqueness}

Consider a benchmark two-layer slab with $d=1$, $a=0.4$, $\lambda_1=1$, $\lambda_2=5$, and $R=0.35$ (in consistent illustrative units). Then $S=0.87$ and $A=0.566$, so $A\ne S/2$. Let the resistances in two symmetric experiments be $z_1=1/3$ and $z_2=1/20$.

For this geometry, an exact example of nonuniqueness is provided by the sources $Q_\pm^{\rm ex}(x)=4\pm p_{\rm ex}(x)$, where
\[
p_{\rm ex}(x)=3+\frac{-60787558760x+46100088000x^2}{5178454591}.
\]
On $[0,1]$, we have $-1<p_{\rm ex}(x)\leq3$ (by evaluating the quadratic at the endpoints and its vertex). Both sources are therefore strictly positive. Substitution into \eqref{eq:poly_sym}, using linearity of the operator, yields the exact identity
\[
(2z+S)\big[Y_+^{\rm ex}(z)-Y_-^{\rm ex}(z)\big]
=\frac{1016560786}{5178454591}(z-z_1)(z-z_2).
\]
In particular, the observations in the two prescribed regimes coincide exactly, although the difference in integrated generation is $1016560786/5178454591>0$.

\begin{figure}[htbp]
\centering
\begin{tikzpicture}[baseline=(current bounding box.north)]
\begin{axis}[
width=0.48\textwidth,height=5.9cm,
title={(a) Two positive sources},title style={font=\small},
xlabel={$x/d$},ylabel={$Q(x)$},
xmin=0,xmax=1,ymin=0,ymax=8,
xtick={0,.25,.5,.75,1},ytick={0,2,4,6,8},
grid=major,grid style={gray!20},tick label style={font=\scriptsize},
label style={font=\small},legend style={font=\scriptsize,at={(0.5,-0.23)},anchor=north,legend columns=1,draw=none,fill=none},
]
\addplot[blue!75!black,thick,no marks] coordinates {(0,1) (0.01,1.11649529) (0.02,1.23121013) (0.03,1.3441445) (0.04,1.45529842) (0.05,1.56467189) (0.06,1.67226489) (0.07,1.77807744) (0.08,1.88210953) (0.09,1.98436116) (0.1,2.08483234) (0.11,2.18352306) (0.12,2.28043332) (0.13,2.37556312) (0.14,2.46891247) (0.15,2.56048136) (0.16,2.65026979) (0.17,2.73827776) (0.18,2.82450528) (0.19,2.90895234) (0.2,2.99161894) (0.21,3.07250508) (0.22,3.15161077) (0.23,3.228936) (0.24,3.30448077) (0.25,3.37824509) (0.26,3.45022895) (0.27,3.52043235) (0.28,3.58885529) (0.29,3.65549778) (0.3,3.7203598) (0.31,3.78344137) (0.32,3.84474249) (0.33,3.90426314) (0.34,3.96200334) (0.35,4.01796308) (0.36,4.07214237) (0.37,4.1245412) (0.38,4.17515957) (0.39,4.22399748) (0.4,4.27105493) (0.41,4.31633193) (0.42,4.35982847) (0.43,4.40154455) (0.44,4.44148018) (0.45,4.47963534) (0.46,4.51601006) (0.47,4.55060431) (0.48,4.5834181) (0.49,4.61445144) (0.5,4.64370432) (0.51,4.67117675) (0.52,4.69686871) (0.53,4.72078022) (0.54,4.74291127) (0.55,4.76326187) (0.56,4.78183201) (0.57,4.79862169) (0.58,4.81363091) (0.59,4.82685967) (0.6,4.83830798) (0.61,4.84797583) (0.62,4.85586322) (0.63,4.86197016) (0.64,4.86629664) (0.65,4.86884266) (0.66,4.86960822) (0.67,4.86859333) (0.68,4.86579797) (0.69,4.86122217) (0.7,4.8548659) (0.71,4.84672918) (0.72,4.83681199) (0.73,4.82511436) (0.74,4.81163626) (0.75,4.79637771) (0.76,4.7793387) (0.77,4.76051923) (0.78,4.7399193) (0.79,4.71753892) (0.8,4.69337808) (0.81,4.66743678) (0.82,4.63971503) (0.83,4.61021282) (0.84,4.57893015) (0.85,4.54586702) (0.86,4.51102344) (0.87,4.4743994) (0.88,4.4359949) (0.89,4.39580994) (0.9,4.35384453) (0.91,4.31009866) (0.92,4.26457233) (0.93,4.21726554) (0.94,4.1681783) (0.95,4.1173106) (0.96,4.06466244) (0.97,4.01023383) (0.98,3.95402476) (0.99,3.89603523) (1,3.83626524)};
\addlegendentry{$Q_-$, $P_-\approx3.9018$}
\addplot[orange!85!black,thick,dashed,no marks] coordinates {(0,7) (0.01,6.88350471) (0.02,6.76878987) (0.03,6.6558555) (0.04,6.54470158) (0.05,6.43532811) (0.06,6.32773511) (0.07,6.22192256) (0.08,6.11789047) (0.09,6.01563884) (0.1,5.91516766) (0.11,5.81647694) (0.12,5.71956668) (0.13,5.62443688) (0.14,5.53108753) (0.15,5.43951864) (0.16,5.34973021) (0.17,5.26172224) (0.18,5.17549472) (0.19,5.09104766) (0.2,5.00838106) (0.21,4.92749492) (0.22,4.84838923) (0.23,4.771064) (0.24,4.69551923) (0.25,4.62175491) (0.26,4.54977105) (0.27,4.47956765) (0.28,4.41114471) (0.29,4.34450222) (0.3,4.2796402) (0.31,4.21655863) (0.32,4.15525751) (0.33,4.09573686) (0.34,4.03799666) (0.35,3.98203692) (0.36,3.92785763) (0.37,3.8754588) (0.38,3.82484043) (0.39,3.77600252) (0.4,3.72894507) (0.41,3.68366807) (0.42,3.64017153) (0.43,3.59845545) (0.44,3.55851982) (0.45,3.52036466) (0.46,3.48398994) (0.47,3.44939569) (0.48,3.4165819) (0.49,3.38554856) (0.5,3.35629568) (0.51,3.32882325) (0.52,3.30313129) (0.53,3.27921978) (0.54,3.25708873) (0.55,3.23673813) (0.56,3.21816799) (0.57,3.20137831) (0.58,3.18636909) (0.59,3.17314033) (0.6,3.16169202) (0.61,3.15202417) (0.62,3.14413678) (0.63,3.13802984) (0.64,3.13370336) (0.65,3.13115734) (0.66,3.13039178) (0.67,3.13140667) (0.68,3.13420203) (0.69,3.13877783) (0.7,3.1451341) (0.71,3.15327082) (0.72,3.16318801) (0.73,3.17488564) (0.74,3.18836374) (0.75,3.20362229) (0.76,3.2206613) (0.77,3.23948077) (0.78,3.2600807) (0.79,3.28246108) (0.8,3.30662192) (0.81,3.33256322) (0.82,3.36028497) (0.83,3.38978718) (0.84,3.42106985) (0.85,3.45413298) (0.86,3.48897656) (0.87,3.5256006) (0.88,3.5640051) (0.89,3.60419006) (0.9,3.64615547) (0.91,3.68990134) (0.92,3.73542767) (0.93,3.78273446) (0.94,3.8318217) (0.95,3.8826894) (0.96,3.93533756) (0.97,3.98976617) (0.98,4.04597524) (0.99,4.10396477) (1,4.16373476)};
\addlegendentry{$Q_+$, $P_+\approx4.0982$}
\addplot[gray,dotted,forget plot] coordinates {(.4,0) (.4,8)};
\end{axis}
\end{tikzpicture}
\begin{tikzpicture}[baseline=(current bounding box.north)]
\begin{axis}[
width=0.48\textwidth,height=5.9cm,
title={(b) Observation difference},title style={font=\small},
xlabel={$z$},ylabel={$10^3[Y_+(z)-Y_-(z)]$},
xmin=.035,xmax=.37,ymin=-3.5,ymax=2.1,
xtick={.05,.125,.2,.3333333},xticklabels={$0.05$,$0.125$,$0.2$,$0.333$},
ytick={-3,-2,-1,0,1,2},grid=major,grid style={gray!20},
tick label style={font=\scriptsize},label style={font=\small},
]
\addplot[gray,thin,no marks] coordinates {(.035,0) (.37,0)};
\addplot[teal!80!black,thick,no marks] coordinates {(0.04,0.606137275) (0.044,0.35572746) (0.048,0.115968105) (0.052,-0.113403226) (0.056,-0.332640415) (0.06,-0.541989138) (0.064,-0.741687194) (0.068,-0.931964817) (0.072,-1.11304498) (0.076,-1.28514366) (0.08,-1.44847014) (0.084,-1.60322725) (0.088,-1.74961161) (0.092,-1.88781386) (0.096,-2.01801892) (0.1,-2.14040616) (0.104,-2.25514963) (0.108,-2.36241825) (0.112,-2.46237602) (0.116,-2.55518213) (0.12,-2.64099124) (0.124,-2.71995354) (0.128,-2.79221496) (0.132,-2.85791733) (0.136,-2.91719849) (0.14,-2.97019244) (0.144,-3.01702949) (0.148,-3.05783637) (0.152,-3.09273636) (0.156,-3.12184938) (0.16,-3.14529216) (0.164,-3.16317829) (0.168,-3.17561834) (0.172,-3.18271998) (0.176,-3.18458807) (0.18,-3.1813247) (0.184,-3.17302938) (0.188,-3.15979901) (0.192,-3.14172805) (0.196,-3.11890856) (0.2,-3.09143027) (0.204,-3.05938067) (0.208,-3.02284507) (0.212,-2.98190668) (0.216,-2.93664664) (0.22,-2.88714415) (0.224,-2.83347645) (0.228,-2.77571892) (0.232,-2.71394516) (0.236,-2.64822698) (0.24,-2.5786345) (0.244,-2.50523621) (0.248,-2.42809895) (0.252,-2.34728805) (0.256,-2.26286731) (0.26,-2.17489904) (0.264,-2.08344415) (0.268,-1.98856215) (0.272,-1.89031123) (0.276,-1.78874822) (0.28,-1.68392873) (0.284,-1.5759071) (0.288,-1.46473648) (0.292,-1.35046885) (0.296,-1.23315504) (0.3,-1.1128448) (0.304,-0.989586769) (0.308,-0.863428569) (0.312,-0.734416784) (0.316,-0.602597011) (0.32,-0.46801388) (0.324,-0.330711082) (0.328,-0.190731388) (0.332,-0.0481166813) (0.336,0.0970920279) (0.34,0.244854574) (0.344,0.395131616) (0.348,0.547884619) (0.352,0.703075829) (0.356,0.860668256) (0.36,1.02062566)};
\addplot[only marks,mark=*,black,mark size=2pt] coordinates {(.05,-1.11022302463e-12) (.333333333333,-8.65973959208e-12)};
\addplot[only marks,mark=diamond*,red!75!black,mark size=2.8pt] coordinates {(.125,-2.73864149058)};
\node[above right,font=\scriptsize] at (axis cs:.05,0) {$z_2$};
\node[above left,font=\scriptsize] at (axis cs:.3333333333,0) {$z_1$};
\node[above right,font=\scriptsize] at (axis cs:.125,-2.73864149) {$z_3$};
\end{axis}
\end{tikzpicture}
\caption{Numerical demonstration of non-identifiability from two symmetric observations. Left: two positive sources; the vertical dotted line marks the interface. Right: the difference between their mean temperatures (multiplied by $10^3$) and three selected resistances. At $z_1,z_2$ the difference is numerically indistinguishable from zero, whereas the third observation distinguishes the sources.}
\label{fig:collision}
\end{figure}
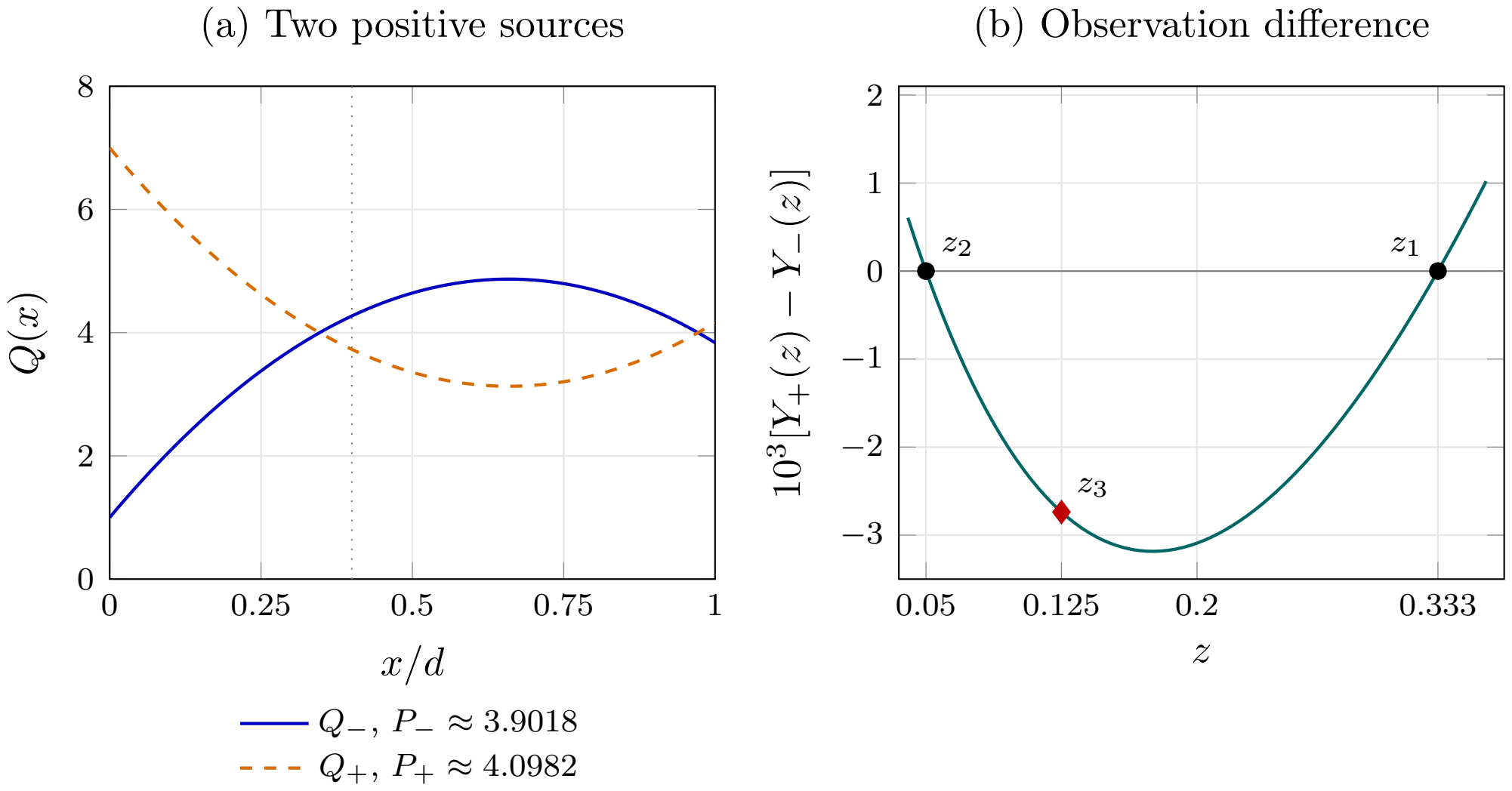

Independently of the exact construction, a pair of nearby positive sources $Q_-,Q_+$ was constructed using a perturbation from the kernel of the numerical observation matrix for quadratic sources, computed by the finite-volume method (Figure~\ref{fig:collision}). Its coefficients are given in the computational dataset~\cite{siasiev2026dataset}, with $P_-\approx3.9018$ and $P_+\approx4.0982$. After Richardson extrapolation, observations in the two selected regimes coincide numerically; analytical verification of the stored coefficients gives a discrepancy of order $3.1\cdot10^{-11}$. At $z_3=1/8$, the difference is $Y_+(z_3)-Y_-(z_3)\approx-2.739\cdot10^{-3}$.

The numerical example illustrates, but does not prove, nonuniqueness; the exact counterexample is given above.

\section{Matched experiments and optimal design}
\subsection{Identifiability criterion under independent control of heat transfer}

We now remove the restriction of symmetric boundary conditions imposed in Section 3. In each steady experiment, the positive resistances $z_L$ and $z_R$ may be chosen independently. As before, the source $Q$ and the thermophysical characteristics of the slab remain unchanged. For two experiments, write
\begin{equation}
\gamma_i=\frac{z_{L,i}+A}{z_{L,i}+z_{R,i}+S},\qquad
Y_i=\gamma_i z_{R,i}P+\gamma_i\Phi-B,\qquad i=1,2 .
\label{eq:matched_observations}
\end{equation}

\begin{theorem}\label{thm:matched}
Under the assumptions of Lemma~\ref{lem:observation}, integrated generation $P$ is uniquely determined by two error-free observations $Y_1,Y_2$ for every fixed source $Q\in L^1(0,d)$ if and only if
\begin{equation}
\gamma_1=\gamma_2=\gamma,\qquad z_{R,1}\ne z_{R,2}.
\label{eq:matched_criterion}
\end{equation}
In this case,
\begin{equation}
P=\frac{Y_2-Y_1}{\gamma(z_{R,2}-z_{R,1})}.
\label{eq:P2_matched}
\end{equation}
One experiment does not ensure identifiability of $P$. These assertions remain valid when the source class is restricted to $Q\geq0$ almost everywhere.
\end{theorem}

\begin{proof}
When \eqref{eq:matched_criterion} holds, subtraction of the two equations \eqref{eq:matched_observations} eliminates both unknown functionals $\Phi$ and $B$, yielding \eqref{eq:P2_matched}.

To prove necessity, note that Lemma~\ref{lem:independence} allows $\Delta P$, $\Delta\Phi$ and $\Delta B$ to be prescribed independently by a bounded source perturbation. Set $\Delta P=1$. If $\gamma_1\ne\gamma_2$, the two equations
\[
\gamma_i\Delta\Phi-\Delta B=-\gamma_i z_{R,i},\qquad i=1,2,
\]
form a nonsingular system for $\Delta\Phi$ and $\Delta B$. The resulting perturbation preserves both observations but changes $P$. If $\gamma_1=\gamma_2$ and $z_{R,1}=z_{R,2}$, the two equations coincide; it suffices to take $\Delta\Phi=0$ and $\Delta B=\gamma_1 z_{R,1}$. The same construction proves the insufficiency of one observation. For nonnegative sources, small bounded perturbations of a strictly positive constant source are used, as in the proof of Theorem~\ref{thm:symmetric}.
\end{proof}

We call a pair of experiments satisfying \eqref{eq:matched_criterion} matched. For any fixed $\gamma\in(0,1)$, the matching condition can be written as
\begin{equation}
z_L+A=\frac{\gamma}{1-\gamma}(z_R+S-A).
\label{eq:matched_line}
\end{equation}
In particular, for $\gamma=1/2$ it reduces to $z_L-z_R=S-2A$. Without additional bounds on resistances, two distinct positive regimes can always be selected on this line. Thus, under independent control of heat transfer, two matched experiments suffice regardless of the number of layers. The necessity of three experiments when $A\ne S/2$ in Theorem~\ref{thm:symmetric} is due precisely to the symmetry restriction on the boundary conditions.

\subsection{Optimal nominal design under resistance bounds}

Assume the resistances are known exactly and the measured excess temperatures are $Y_i^\delta=Y_i+\delta_i$, with $|\delta_i|\leq\eta_i$, $i=1,2$. Order the matched experiments such that $z_{R,2}>z_{R,1}$, and introduce the sensitivity
\begin{equation}
K=\gamma(z_{R,2}-z_{R,1})>0 .
\label{eq:K}
\end{equation}
The estimate $\widehat P=(Y_2^\delta-Y_1^\delta)/K$ satisfies
\begin{equation}
\sup_{|\delta_i|\leq\eta_i}|\widehat P-P|
=\frac{\eta_1+\eta_2}{K}.
\label{eq:nominal_error}
\end{equation}
Equality is attained when the two observation errors have opposite signs and attain their bounds. For prescribed bounds $\eta_i$ independent of the chosen regimes, minimizing the worst-case absolute error reduces to maximizing $K$ (if $\eta_1+\eta_2>0$).

Let the admissible region be defined by independent nondegenerate intervals
\begin{equation}
0<z_L^-<z_L^+,\qquad 0<z_R^-<z_R^+,\qquad
z_L\in[z_L^-,z_L^+],\quad z_R\in[z_R^-,z_R^+].
\label{eq:design_box}
\end{equation}
Introduce the positive coordinates
\begin{equation}
X=z_R+S-A,\qquad V=z_L+A,\qquad
\gamma=\frac{V}{X+V}.
\label{eq:XV}
\end{equation}
The admissible points fill the rectangle $[X_-,X_+]\times[V_-,V_+]$, where $X_\pm=z_R^\pm+S-A$, $V_\pm=z_L^\pm+A$. Equality of $\gamma$ for two distinct points means that they lie on the same ray from the origin $(X,V)=(0,0)$.

\begin{theorem}\label{thm:optimal}
The globally optimal design according to criterion \eqref{eq:K}, among pairs of matched experiments satisfying \eqref{eq:design_box}, is given by
\begin{equation}
(X_2,V_2)=(X_+,V_+),\qquad
(X_1,V_1)=\tau_*(X_+,V_+),\qquad
\tau_*=\max\left\{\frac{X_-}{X_+},\frac{V_-}{V_+}\right\}.
\label{eq:optimal_pair}
\end{equation}
The maximum sensitivity is
\begin{equation}
K_*=\frac{X_+V_+}{X_++V_+}(1-\tau_*).
\label{eq:Kstar}
\end{equation}
\end{theorem}

\begin{proof}
For any matched pair ordered as in \eqref{eq:K}, there exists $0<\tau<1$ such that $(X_1,V_1)=\tau(X_2,V_2)$. Consequently,
\[
K=(1-\tau)\frac{X_2V_2}{X_2+V_2},\qquad
\tau\geq\max\left\{\frac{X_-}{X_2},\frac{V_-}{V_2}\right\}\geq\tau_*.
\]
The function $XV/(X+V)$ increases strictly in each positive argument, since its partial derivatives are $V^2/(X+V)^2$ and $X^2/(X+V)^2$, respectively. Hence $K\leq K_*$. Both bounds are attained simultaneously by the choice \eqref{eq:optimal_pair}: $0<\tau_*<1$, and $\tau_*X_+\geq X_-$ and $\tau_*V_+\geq V_-$. Both points are admissible and distinct, completing the proof.
\end{proof}

In the original variables, the optimal second experiment corresponds to the maximum admissible resistances $z_R^+,z_L^+$; the first is obtained by inverting \eqref{eq:XV} and lies on the boundary of the admissible rectangle (at least one resistance attains its lower bound). This maximizes the observation difference per unit integrated generation, not the resistance difference itself independently of the matching condition.

\subsection{Benchmark example of optimal design}

For the two-layer slab in Section 3.3 with $S=0.87$ and $A=0.566$, impose $1\leq h_L,h_R\leq20$ in the same consistent illustrative units, i.e. $z_L,z_R\in[0.05;1]$. By \eqref{eq:XV}, $X_-=0.354$, $X_+=1.304$, $V_-=0.616$, $V_+=1.566$. Formulae \eqref{eq:optimal_pair}--\eqref{eq:Kstar} give
\[
\begin{aligned}
(z_{L,1},z_{R,1})&\approx(0.05;\,0.208940),\\
(z_{L,2},z_{R,2})&=(1;1),\\
\gamma&\approx0.545645,\qquad K_*\approx0.431638.
\end{aligned}
\]
For a graphical comparison of matched designs, use the ratio $\xi=V/X$, so that $\gamma=\xi/(1+\xi)$.
For a source with integrated generation $P=6.4$, the difference of mean temperatures in these experiments is $Y_2-Y_1=PK_*\approx2.762481$, independently of the source distribution across the thickness. With $\eta_1=\eta_2=0.1$, the worst-case absolute recovery error for exact resistances is $0.2/K_*\approx0.46335$.

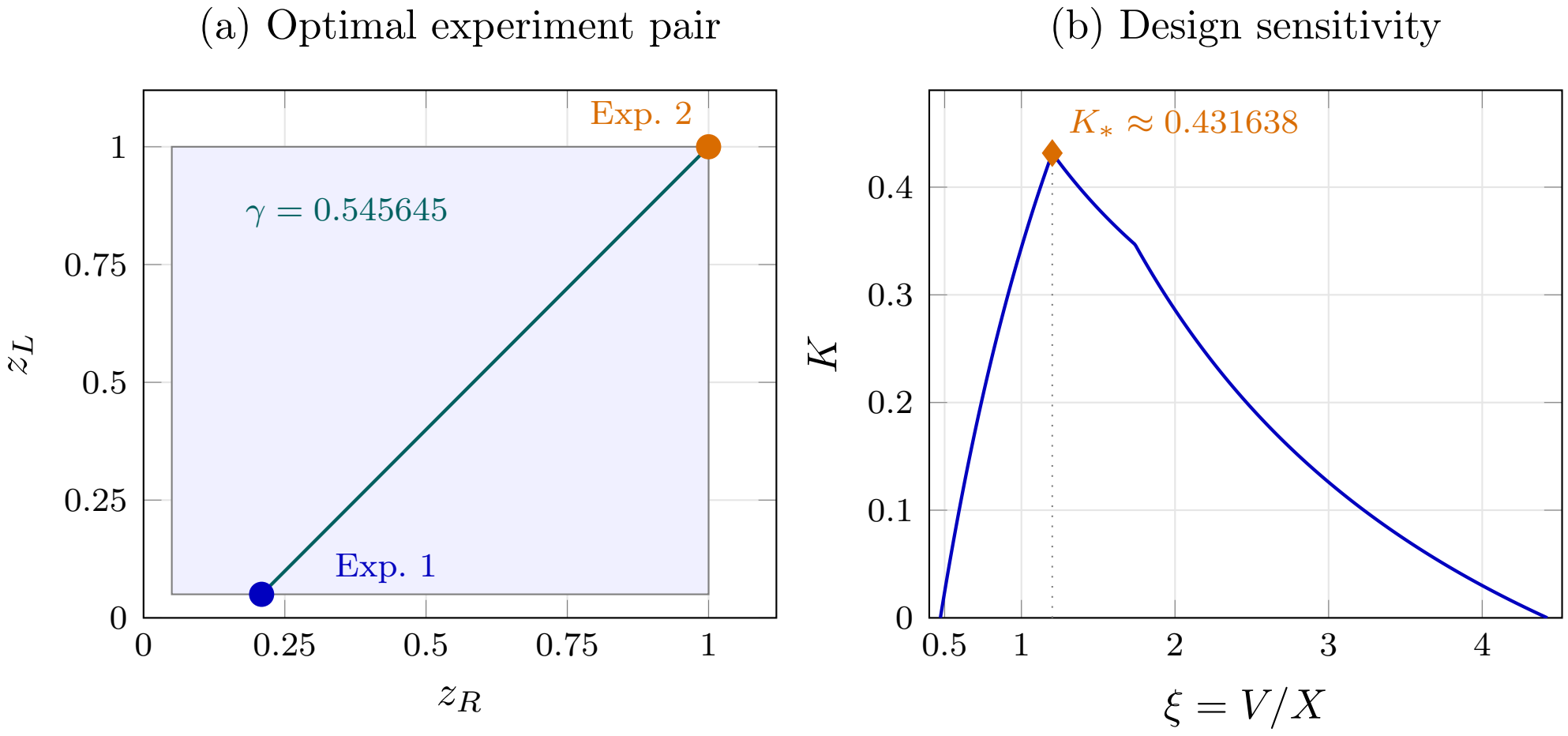
\begin{figure}[htbp]
\centering
\begin{tikzpicture}[baseline=(current bounding box.north)]
\begin{axis}[
width=0.48\textwidth,height=6.0cm,
title={(a) Optimal experiment pair},title style={font=\small},
xlabel={$z_R$},ylabel={$z_L$},
xmin=0,xmax=1.12,ymin=0,ymax=1.12,
xtick={0,.25,.5,.75,1},ytick={0,.25,.5,.75,1},
grid=major,grid style={gray!20},tick label style={font=\scriptsize},label style={font=\small},
]
\draw[fill=blue!6,draw=gray] (axis cs:.05,.05) rectangle (axis cs:1,1);
\addplot[teal!75!black,thick,no marks] coordinates {(.208939974457216,.05) (1,1)};
\addplot[blue!75!black,only marks,mark=*,mark size=2.8pt] coordinates {(.208939974457216,.05)};
\addplot[orange!85!black,only marks,mark=*,mark size=2.8pt] coordinates {(1,1)};
\node[anchor=west,font=\scriptsize,text=blue!75!black] at (axis cs:.31,.105) {Exp.~1};
\node[above left,font=\scriptsize,text=orange!85!black] at (axis cs:1,1) {Exp.~2};
\node[font=\scriptsize,text=teal!75!black] at (axis cs:.36,.86) {$\gamma=0.545645$};
\end{axis}
\end{tikzpicture}
\begin{tikzpicture}[baseline=(current bounding box.north)]
\begin{axis}[
width=0.48\textwidth,height=6.0cm,
title={(b) Design sensitivity},title style={font=\small},
xlabel={$\xi=V/X$},ylabel={$K$},
xmin=.40,xmax=4.52,ymin=0,ymax=.49,
xtick={.5,1,2,3,4},ytick={0,.1,.2,.3,.4},
grid=major,grid style={gray!20},tick label style={font=\scriptsize},label style={font=\small},
]
\addplot[blue!75!black,thick,no marks] coordinates {(0.472392638,0) (0.4802953104,0.006961506041) (0.4881979827,0.0138490777) (0.4961006551,0.02066388657) (0.5040033274,0.02740707965) (0.5119059998,0.03407977992) (0.5198086721,0.04068308703) (0.5277113445,0.04721807787) (0.5356140168,0.05368580715) (0.5435166892,0.060087308) (0.5514193615,0.06642359249) (0.5593220339,0.07269565217) (0.5672247062,0.0789044586) (0.5751273786,0.08505096382) (0.583030051,0.09113610089) (0.5909327233,0.09716078431) (0.5988353957,0.1031259105) (0.606738068,0.1090323583) (0.6146407404,0.1148809892) (0.6225434127,0.120672648) (0.6304460851,0.1264081633) (0.6383487574,0.1320883473) (0.6462514298,0.137713997) (0.6541541021,0.1432858939) (0.6620567745,0.1488048048) (0.6699594468,0.1542714819) (0.6778621192,0.1596866634) (0.6857647915,0.1650510733) (0.6936674639,0.1703654224) (0.7015701362,0.1756304082) (0.7094728086,0.1808467153) (0.7173754809,0.1860150157) (0.7252781533,0.1911359691) (0.7331808256,0.1962102232) (0.741083498,0.2012384138) (0.7489861703,0.2062211653) (0.7568888427,0.2111590909) (0.764791515,0.2160527928) (0.7726941874,0.2209028625) (0.7805968597,0.2257098809) (0.7884995321,0.2304744186) (0.7964022044,0.2351970364) (0.8043048768,0.2398782849) (0.8122075491,0.2445187055) (0.8201102215,0.24911883) (0.8280128938,0.2536791809) (0.8359155662,0.2582002719) (0.8438182385,0.2626826077) (0.8517209109,0.2671266846) (0.8596235832,0.2715329904) (0.8675262556,0.2759020045) (0.8754289279,0.2802341983) (0.8833316003,0.2845300353) (0.8912342726,0.2887899714) (0.899136945,0.2930144547) (0.9070396173,0.2972039258) (0.9149422897,0.3013588184) (0.922844962,0.3054795587) (0.9307476344,0.3095665661) (0.9386503067,0.3136202532) (0.9465529791,0.3176410256) (0.9544556515,0.3216292828) (0.9623583238,0.3255854175) (0.9702609962,0.3295098163) (0.9781636685,0.3334028595) (0.9860663409,0.3372649215) (0.9939690132,0.3410963705) (1.001871686,0.3448975691) (1.009774358,0.3486688742) (1.01767703,0.352410637) (1.025579703,0.3561232033) (1.033482375,0.3598069135) (1.041385047,0.3634621027) (1.04928772,0.3670891009) (1.057190392,0.3706882329) (1.065093064,0.3742598187) (1.072995737,0.3778041734) (1.080898409,0.381321607) (1.088801081,0.3848124253) (1.096703754,0.3882769292) (1.104606426,0.391715415) (1.112509098,0.3951281748) (1.120411771,0.3985154963) (1.128314443,0.4018776627) (1.136217116,0.4052149533) (1.144119788,0.4085276431) (1.15202246,0.4118160031) (1.159925133,0.4150803004) (1.167827805,0.4183207982) (1.175730477,0.4215377557) (1.18363315,0.4247314286) (1.191535822,0.4279020687) (1.199438494,0.4310499244) (1.207341167,0.4303820426) (1.215243839,0.4288466955) (1.223146511,0.4273222638) (1.231049184,0.4258086316) (1.238951856,0.4243056846) (1.246854528,0.4228133099) (1.254757201,0.4213313964) (1.262659873,0.4198598346) (1.270562545,0.4183985162) (1.278465218,0.4169473348) (1.28636789,0.4155061852) (1.294270563,0.4140749637) (1.302173235,0.4126535682) (1.310075907,0.4112418977) (1.31797858,0.4098398529) (1.325881252,0.4084473355) (1.333783924,0.4070642488) (1.341686597,0.4056904973) (1.349589269,0.4043259869) (1.357491941,0.4029706246) (1.365394614,0.4016243186) (1.373297286,0.4002869786) (1.381199958,0.3989585153) (1.389102631,0.3976388405) (1.397005303,0.3963278674) (1.404907975,0.3950255102) (1.412810648,0.3937316842) (1.42071332,0.3924463058) (1.428615993,0.3911692927) (1.436518665,0.3899005633) (1.444421337,0.3886400374) (1.45232401,0.3873876357) (1.460226682,0.3861432798) (1.468129354,0.3849068925) (1.476032027,0.3836783974) (1.483934699,0.3824577194) (1.491837371,0.3812447838) (1.499740044,0.3800395175) (1.507642716,0.3788418477) (1.515545388,0.377651703) (1.523448061,0.3764690127) (1.531350733,0.3752937069) (1.539253405,0.3741257166) (1.547156078,0.3729649739) (1.55505875,0.3718114114) (1.562961422,0.3706649627) (1.570864095,0.3695255622) (1.578766767,0.3683931452) (1.58666944,0.3672676475) (1.594572112,0.3661490061) (1.602474784,0.3650371584) (1.610377457,0.3639320427) (1.618280129,0.3628335981) (1.626182801,0.3617417643) (1.634085474,0.3606564819) (1.641988146,0.3595776921) (1.649890818,0.3585053367) (1.657793491,0.3574393584) (1.665696163,0.3563797004) (1.673598835,0.3553263068) (1.681501508,0.3542791221) (1.68940418,0.3532380916) (1.697306852,0.3522031611) (1.705209525,0.3511742774) (1.713112197,0.3501513874) (1.72101487,0.349134439) (1.728917542,0.3481233806) (1.736820214,0.3471181611) (1.744722887,0.3455241703) (1.752625559,0.3435158658) (1.760528231,0.3415190598) (1.768430904,0.3395336538) (1.776333576,0.3375595506) (1.784236248,0.3355966537) (1.792138921,0.3336448682) (1.800041593,0.3317040998) (1.807944265,0.3297742557) (1.815846938,0.3278552437) (1.82374961,0.325946973) (1.831652282,0.3240493537) (1.839554955,0.3221622968) (1.847457627,0.3202857143) (1.855360299,0.3184195193) (1.863262972,0.3165636258) (1.871165644,0.3147179487) (1.879068317,0.3128824039) (1.886970989,0.3110569082) (1.894873661,0.3092413793) (1.902776334,0.3074357358) (1.910679006,0.3056398971) (1.918581678,0.3038537837) (1.926484351,0.3020773167) (1.934387023,0.3003104181) (1.942289695,0.298553011) (1.950192368,0.296805019) (1.95809504,0.2950663667) (1.965997712,0.2933369794) (1.973900385,0.2916167832) (1.981803057,0.2899057051) (1.989705729,0.2882036728) (1.997608402,0.2865106147) (2.005511074,0.28482646) (2.013413746,0.2831511387) (2.021316419,0.2814845815) (2.029219091,0.2798267198) (2.037121764,0.2781774856) (2.045024436,0.2765368119) (2.052927108,0.2749046322) (2.060829781,0.2732808806) (2.068732453,0.271665492) (2.076635125,0.2700584021) (2.084537798,0.2684595469) (2.09244047,0.2668688635) (2.100343142,0.2652862892) (2.108245815,0.2637117623) (2.116148487,0.2621452216) (2.124051159,0.2605866063) (2.131953832,0.2590358566) (2.139856504,0.257492913) (2.147759176,0.2559577167) (2.155661849,0.2544302096) (2.163564521,0.2529103339) (2.171467194,0.2513980328) (2.179369866,0.2498932496) (2.187272538,0.2483959285) (2.195175211,0.2469060141) (2.203077883,0.2454234515) (2.210980555,0.2439481865) (2.218883228,0.2424801654) (2.2267859,0.2410193349) (2.234688572,0.2395656423) (2.242591245,0.2381190354) (2.250493917,0.2366794626) (2.258396589,0.2352468726) (2.266299262,0.2338212148) (2.274201934,0.232402439) (2.282104606,0.2309904955) (2.290007279,0.229585335) (2.297909951,0.2281869088) (2.305812623,0.2267951686) (2.313715296,0.2254100665) (2.321617968,0.2240315552) (2.329520641,0.2226595878) (2.337423313,0.2212941176) (2.345325985,0.2199350988) (2.353228658,0.2185824857) (2.36113133,0.2172362331) (2.369034002,0.2158962963) (2.376936675,0.2145626309) (2.384839347,0.2132351929) (2.392742019,0.2119139389) (2.400644692,0.2105988258) (2.408547364,0.2092898109) (2.416450036,0.2079868517) (2.424352709,0.2066899065) (2.432255381,0.2053989336) (2.440158053,0.2041138919) (2.448060726,0.2028347407) (2.455963398,0.2015614394) (2.463866071,0.2002939481) (2.471768743,0.1990322271) (2.479671415,0.1977762372) (2.487574088,0.1965259392) (2.49547676,0.1952812946) (2.503379432,0.1940422652) (2.511282105,0.1928088131) (2.519184777,0.1915809006) (2.527087449,0.1903584906) (2.534990122,0.1891415461) (2.542892794,0.1879300305) (2.550795466,0.1867239077) (2.558698139,0.1855231417) (2.566600811,0.1843276968) (2.574503483,0.1831375378) (2.582406156,0.1819526297) (2.590308828,0.1807729379) (2.5982115,0.1795984279) (2.606114173,0.1784290657) (2.614016845,0.1772648176) (2.621919518,0.17610565) (2.62982219,0.1749515297) (2.637724862,0.173802424) (2.645627535,0.1726583001) (2.653530207,0.1715191257) (2.661432879,0.1703848688) (2.669335552,0.1692554976) (2.677238224,0.1681309807) (2.685140896,0.1670112867) (2.693043569,0.1658963847) (2.700946241,0.1647862441) (2.708848913,0.1636808344) (2.716751586,0.1625801253) (2.724654258,0.1614840871) (2.73255693,0.16039269) (2.740459603,0.1593059046) (2.748362275,0.1582237017) (2.756264947,0.1571460525) (2.76416762,0.1560729282) (2.772070292,0.1550043004) (2.779972965,0.1539401408) (2.787875637,0.1528804217) (2.795778309,0.1518251151) (2.803680982,0.1507741935) (2.811583654,0.1497276299) (2.819486326,0.1486853969) (2.827388999,0.1476474679) (2.835291671,0.1466138163) (2.843194343,0.1455844156) (2.851097016,0.1445592397) (2.858999688,0.1435382626) (2.86690236,0.1425214585) (2.874805033,0.1415088021) (2.882707705,0.1405002678) (2.890610377,0.1394958307) (2.89851305,0.1384954657) (2.906415722,0.1374991482) (2.914318395,0.1365068537) (2.922221067,0.1355185578) (2.930123739,0.1345342364) (2.938026412,0.1335538657) (2.945929084,0.1325774217) (2.953831756,0.1316048811) (2.961734429,0.1306362205) (2.969637101,0.1296714166) (2.977539773,0.1287104465) (2.985442446,0.1277532874) (2.993345118,0.1267999167) (3.00124779,0.1258503119) (3.009150463,0.1249044507) (3.017053135,0.123962311) (3.024955807,0.123023871) (3.03285848,0.1220891089) (3.040761152,0.1211580031) (3.048663824,0.1202305322) (3.056566497,0.1193066749) (3.064469169,0.1183864102) (3.072371842,0.1174697171) (3.080274514,0.1165565749) (3.088177186,0.1156469631) (3.096079859,0.1147408611) (3.103982531,0.1138382487) (3.111885203,0.1129391058) (3.119787876,0.1120434124) (3.127690548,0.1111511487) (3.13559322,0.1102622951) (3.143495893,0.109376832) (3.151398565,0.10849474) (3.159301237,0.107616) (3.16720391,0.1067405929) (3.175106582,0.1058684997) (3.183009254,0.1049997017) (3.190911927,0.1041341802) (3.198814599,0.1032719168) (3.206717271,0.102412893) (3.214619944,0.1015570907) (3.222522616,0.1007044917) (3.230425289,0.09985507816) (3.238327961,0.09900883219) (3.246230633,0.09816573612) (3.254133306,0.09732577239) (3.262035978,0.09648892359) (3.26993865,0.09565517241) (3.277841323,0.0948245017) (3.285743995,0.09399689441) (3.293646667,0.09317233362) (3.30154934,0.09235080255) (3.309452012,0.09153228453) (3.317354684,0.09071676301) (3.325257357,0.08990422156) (3.333160029,0.08909464389) (3.341062701,0.0882880138) (3.348965374,0.08748431523) (3.356868046,0.08668353222) (3.364770719,0.08588564894) (3.372673391,0.08509064967) (3.380576063,0.0842985188) (3.388478736,0.08350924083) (3.396381408,0.08272280038) (3.40428408,0.08193918217) (3.412186753,0.08115837104) (3.420089425,0.08038035193) (3.427992097,0.0796051099) (3.43589477,0.0788326301) (3.443797442,0.07806289779) (3.451700114,0.07729589835) (3.459602787,0.07653161724) (3.467505459,0.07577004003) (3.475408131,0.07501115242) (3.483310804,0.07425494016) (3.491213476,0.07350138915) (3.499116148,0.07275048535) (3.507018821,0.07200221484) (3.514921493,0.0712565638) (3.522824166,0.07051351848) (3.530726838,0.06977306527) (3.53862951,0.06903519062) (3.546532183,0.06829988107) (3.554434855,0.06756712329) (3.562337527,0.066836904) (3.5702402,0.06610921005) (3.578142872,0.06538402835) (3.586045544,0.06466134591) (3.593948217,0.06394114984) (3.601850889,0.06322342733) (3.609753561,0.06250816566) (3.617656234,0.06179535219) (3.625558906,0.06108497437) (3.633461578,0.06037701975) (3.641364251,0.05967147594) (3.649266923,0.05896833065) (3.657169596,0.05826757167) (3.665072268,0.05756918688) (3.67297494,0.05687316422) (3.680877613,0.05617949174) (3.688780285,0.05548815754) (3.696682957,0.05479914984) (3.70458563,0.0541124569) (3.712488302,0.05342806708) (3.720390974,0.05274596881) (3.728293647,0.0520661506) (3.736196319,0.05138860104) (3.744098991,0.05071330878) (3.752001664,0.05004026258) (3.759904336,0.04936945124) (3.767807008,0.04870086365) (3.775709681,0.04803448877) (3.783612353,0.04737031562) (3.791515025,0.04670833333) (3.799417698,0.04604853107) (3.80732037,0.04539089808) (3.815223043,0.04473542368) (3.823125715,0.04408209727) (3.831028387,0.04343090831) (3.83893106,0.04278184631) (3.846833732,0.04213490088) (3.854736404,0.04149006169) (3.862639077,0.04084731845) (3.870541749,0.04020666097) (3.878444421,0.03956807912) (3.886347094,0.03893156282) (3.894249766,0.03829710207) (3.902152438,0.03766468692) (3.910055111,0.0370343075) (3.917957783,0.03640595399) (3.925860455,0.03577961665) (3.933763128,0.03515528579) (3.9416658,0.03453295177) (3.949568472,0.03391260504) (3.957471145,0.03329423609) (3.965373817,0.03267783548) (3.97327649,0.03206339383) (3.981179162,0.0314509018) (3.989081834,0.03084035015) (3.996984507,0.03023172965) (4.004887179,0.02962503116) (4.012789851,0.0290202456) (4.020692524,0.02841736393) (4.028595196,0.02781637717) (4.036497868,0.02721727641) (4.044400541,0.02662005277) (4.052303213,0.02602469746) (4.060205885,0.02543120171) (4.068108558,0.02483955683) (4.07601123,0.02424975418) (4.083913902,0.02366178516) (4.091816575,0.02307564124) (4.099719247,0.02249131392) (4.10762192,0.02190879479) (4.115524592,0.02132807545) (4.123427264,0.02074914759) (4.131329937,0.02017200292) (4.139232609,0.01959663321) (4.147135281,0.0190230303) (4.155037954,0.01845118606) (4.162940626,0.0178810924) (4.170843298,0.01731274131) (4.178745971,0.01674612481) (4.186648643,0.01618123496) (4.194551315,0.0156180639) (4.202453988,0.01505660377) (4.21035666,0.01449684681) (4.218259332,0.01393878527) (4.226162005,0.01338241146) (4.234064677,0.01282771774) (4.241967349,0.0122746965) (4.249870022,0.0117233402) (4.257772694,0.01117364133) (4.265675367,0.01062559242) (4.273578039,0.01007918606) (4.281480711,0.009534414868) (4.289383384,0.008991271526) (4.297286056,0.008449748744) (4.305188728,0.007909839279) (4.313091401,0.007371535932) (4.320994073,0.006834831549) (4.328896745,0.006299719013) (4.336799418,0.005766191256) (4.34470209,0.005234241245) (4.352604762,0.004703861994) (4.360507435,0.004175046555) (4.368410107,0.003647788022) (4.376312779,0.00312207953) (4.384215452,0.002597914253) (4.392118124,0.002075285406) (4.400020797,0.001554186244) (4.407923469,0.00103461006) (4.415826141,0.0005165501882) (4.423728814,0)};
\addplot[gray,dotted,no marks] coordinates {(1.2009202454,0) (1.2009202454,.431637630662)};
\addplot[orange!85!black,only marks,mark=diamond*,mark size=3pt] coordinates {(1.2009202454,.431637630662)};
\node[above right,font=\scriptsize,text=orange!85!black] at (axis cs:1.2009202454,.431637630662) {$K_*\approx0.431638$};
\end{axis}
\end{tikzpicture}
\caption{Optimal design for the benchmark two-layer slab. Left: the admissible resistance rectangle and the analytically determined matched pair. Right: sensitivity for 501 admissible ratios $\xi=V/X$, computed by the finite-volume method at the endpoints of the corresponding matched segment. The diamond marks the analytical maximum.}
\label{fig:optimal}
\end{figure}

Figure~\ref{fig:optimal} compares the analytical result with an independent numerical scan of admissible designs (40 cells per layer). The maximum over the discrete set of ratios is approximately $0.431050$, slightly smaller than the analytical value because the exact optimal ratio is not a node of that set.

Theorem~\ref{thm:optimal} establishes nominal optimality for exactly known resistances and prescribed temperature error bounds independent of the selected regimes. Under resistance uncertainty, the actual regimes may violate the matching condition. A separate stability estimate is then required.

\section{Interval stability under resistance uncertainty}
\subsection{Guaranteed bounds on integrated generation}

Now allow actual boundary resistances to differ from their nominal values. Even for nominally matched experiments, equality of the coefficients $\gamma_i$ may therefore fail. Retain the assumptions of a fixed source and known $S$ and $A$, and further restrict the source class to $Q\geq0$, $P>0$.

Introduce $\mu=\Phi/P$. From the definition of $\Phi$ in \eqref{eq:PhiB},
\[
0\leq\mu\leq S.
\]
In particular, $\mu$ is common to both experiments. Rewrite the observation operator \eqref{eq:observation} as
\begin{equation}
Y=Pf(z_L,z_R;\mu)-B,\qquad
f(z_L,z_R;\mu)=\frac{(z_L+A)(z_R+\mu)}{z_L+z_R+S}.
\label{eq:interval_f}
\end{equation}
For $z_L,z_R>0$, $0<A<S$ and $\mu\in[0,S]$, the function $f$ is strictly increasing in both $z_L$ and $z_R$:
\begin{equation}
\begin{aligned}
\frac{\partial f}{\partial z_L}&=\frac{(z_R+\mu)(z_R+S-A)}{(z_L+z_R+S)^2}>0,\\
\frac{\partial f}{\partial z_R}&=\frac{(z_L+A)(z_L+S-\mu)}{(z_L+z_R+S)^2}>0.
\end{aligned}
\label{eq:interval_monotonic}
\end{equation}

Suppose that the possible actual resistances in each of the two experiments lie within the intervals
\[
z_{L,i}\in[z_{L,i}^-,z_{L,i}^+],\qquad
z_{R,i}\in[z_{R,i}^-,z_{R,i}^+],\qquad i=1,2,
\]
with positive lower bounds. All combinations of values in these four intervals are assumed admissible. Define
\[
f_i^\pm(\mu)=f(z_{L,i}^\pm,z_{R,i}^\pm;\mu).
\]
Subtracting the two equations \eqref{eq:interval_f} eliminates $B$ without requiring the actual resistances to be matched. By \eqref{eq:interval_monotonic},
\begin{equation}
f_2^-(\mu)-f_1^+(\mu)
\leq\frac{Y_2-Y_1}{P}
\leq f_2^+(\mu)-f_1^-(\mu).
\label{eq:interval_diff}
\end{equation}
Both bounding differences are affine functions of $\mu$. Thus, setting
\begin{equation}
\begin{aligned}
K_-&=\min_{\mu\in\{0,S\}}\bigl[f_2^-(\mu)-f_1^+(\mu)\bigr],\\
K_+&=\max_{\mu\in\{0,S\}}\bigl[f_2^+(\mu)-f_1^-(\mu)\bigr],
\end{aligned}
\label{eq:interval_K}
\end{equation}
gives $K_-\leq (Y_2-Y_1)/P\leq K_+$.

The bounds $K_-$ and $K_+$ are respectively the exact infimum and supremum of this ratio over admissible resistances and nonnegative sources with $P>0$. Indeed, the extreme resistances in \eqref{eq:interval_diff} can be attained simultaneously, and $\mu$ can approach $S$ or $0$ arbitrarily closely when the source is concentrated near the left or right surface, respectively. The extreme values of $\mu$ itself are not attained by nonzero $L^1$ sources.

\begin{theorem}\label{thm:interval}
Let $Y_i^\delta=Y_i+\delta_i$, where $|\delta_i|\leq\eta_i$ ($i=1,2$), and
\[
\Delta Y^\delta=Y_2^\delta-Y_1^\delta,\qquad
\eta=\eta_1+\eta_2.
\]
Suppose the true observations $Y_i$ are generated by the same admissible nonnegative source with $P>0$ at actual resistances $z_{L,i}\in[z_{L,i}^-,z_{L,i}^+]$, $z_{R,i}\in[z_{R,i}^-,z_{R,i}^+]$. If $K_->0$, the integrated generation of that source satisfies the guaranteed bounds
\begin{equation}
\boxed{\quad
\max\left\{0,\frac{\Delta Y^\delta-\eta}{K_+}\right\}
\leq P\leq
\frac{\Delta Y^\delta+\eta}{K_-}.
\quad}
\label{eq:P_interval}
\end{equation}
\end{theorem}

\begin{proof}
From \eqref{eq:interval_diff}--\eqref{eq:interval_K},
\[
PK_-\leq Y_2-Y_1\leq PK_+.
\]
Since $|\Delta Y^\delta-(Y_2-Y_1)|\leq\eta$, we have
\[
\Delta Y^\delta-\eta\leq PK_+,\qquad
PK_-\leq\Delta Y^\delta+\eta.
\]
The condition $K_->0$ implies that both $K_-$ and $K_+$ are positive. Division by these bounds, together with nonnegativity of $P$, gives \eqref{eq:P_interval}.
\end{proof}

The condition $K_->0$ can be checked before conducting the experiments from the known slab characteristics and admissible resistance error bounds. If $K_-\leq0$, formula \eqref{eq:P_interval} does not apply and a finite upper bound based on the observation difference is not guaranteed in general. For exactly known matched resistances, $K_-=K_+=K>0$, so \eqref{eq:P_interval} reduces to the estimate \eqref{eq:nominal_error}, subject to $P\geq0$.

Only the difference between mean temperatures is used here. Additional information contained in the individual values $Y_1^\delta$ and $Y_2^\delta$ is not exploited; no claim is made that the interval is optimal for the full observation pair. The estimate requires neither linearization with respect to resistance errors nor an assumption that they are small. However, source nonnegativity, a fixed source between experiments and exact knowledge of $S$ and $A$ are essential. For sign-changing sources, the restriction $\mu\in[0,S]$ does not hold in general.

\subsection{Benchmark example}

For the optimal nominal design in Section 4.3, allow independent deviations of actual resistances by up to $\pm2\%$ from nominal values, i.e. $z_{L,i}^\pm=(1\pm0.02)z_{L,i}^{\rm nom}$, $z_{R,i}^\pm=(1\pm0.02)z_{R,i}^{\rm nom}$. Bound the error of each observation by $0.1$ in consistent illustrative units. By \eqref{eq:interval_K},
\[
K_-\approx0.4194199431>0,\qquad
K_+\approx0.4438580193,\qquad\eta=0.2.
\]
For a measured difference $\Delta Y^\delta=2.762481$, formula \eqref{eq:P_interval} gives $\underline P\approx5.773199736$ and $\overline P\approx7.063281202$. Rounding the lower bound down and the upper bound up yields
\[
5.7731\leq P\leq7.0633 .
\]
The reference value $P=6.4$ lies within this interval. This is an illustrative example; the parameters and observations are not obtained from a physical experiment.

\subsection{Numerical verification of the interval estimate}

\begin{figure}[htbp]
\centering
\begin{tikzpicture}
\begin{axis}[
width=0.80\textwidth,height=6.5cm,
xmin=-33,xmax=34,ymin=-.6,ymax=3.6,y dir=reverse,
xlabel={Relative deviation of bounds from $P$ (\%)},
ytick={0,1,2,3},
yticklabels={Source in layer 1,Source in layer 2,Four-layer slab,Three-layer slab},
xtick={-30,-20,-10,0,10,20,30},
xmajorgrids=true,grid style={gray!20},
tick label style={font=\small},label style={font=\small},
yticklabel style={align=right,font=\small},
axis on top,
legend style={at={(0.5,-0.21)},anchor=north,legend columns=1,draw=none,fill=none,font=\small},
]
\addplot[gray,dotted,no marks,forget plot] coordinates {(0,-.6) (0,3.6)};
\addplot[blue!22,line width=6pt,line cap=round,no marks,forget plot] coordinates {(-19.24651730,0) (20.36840489,0)};
\addplot[blue!75!black,line width=2pt,line cap=round,no marks,forget plot] coordinates {(-9.79375989,0) (10.36376268,0)};
\addplot[black,only marks,mark=diamond*,mark size=2.5pt,forget plot] coordinates {(0,0)};
\addplot[blue!22,line width=6pt,line cap=round,no marks,forget plot] coordinates {(-19.55642819,1) (20.69595166,1)};
\addplot[blue!75!black,line width=2pt,line cap=round,no marks,forget plot] coordinates {(-9.79375989,1) (10.36376268,1)};
\addplot[black,only marks,mark=diamond*,mark size=2.5pt,forget plot] coordinates {(0,1)};
\addplot[blue!22,line width=6pt,line cap=round,no marks,forget plot] coordinates {(-28.08293036,2) (29.68830096,2)};
\addplot[blue!75!black,line width=2pt,line cap=round,no marks,forget plot] coordinates {(-14.12812483,2) (14.93518116,2)};
\addplot[black,only marks,mark=diamond*,mark size=2.5pt,forget plot] coordinates {(0,2)};
\addplot[blue!22,line width=6pt,line cap=round,no marks,forget plot] coordinates {(-21.08258130,3) (22.03572276,3)};
\addplot[blue!75!black,line width=2pt,line cap=round,no marks,forget plot] coordinates {(-10.54129065,3) (11.01786138,3)};
\addplot[black,only marks,mark=diamond*,mark size=2.5pt,forget plot] coordinates {(0,3)};
\addlegendimage{blue!22,line width=6pt,no marks}
\addlegendentry{Envelope of 64 test intervals}
\addlegendimage{blue!75!black,line width=2pt,no marks}
\addlegendentry{Interval for nominal observations}
\addlegendimage{black,only marks,mark=diamond*,mark size=2.5pt}
\addlegendentry{Reference generation}
\end{axis}
\end{tikzpicture}
\caption{Interval bounds on integrated generation for four resistance errors of $\pm2\%$ and two temperature errors of $\pm0.1$. Dark segments show bounds for nominal observations; light segments show the envelopes of bounds for 64 tested combinations of extreme errors in each case. The horizontal coordinates represent percentage deviations from the reference integrated generation, which corresponds to zero. These are deterministic bounds, not statistical confidence intervals.}
\label{fig:interval}
\end{figure}
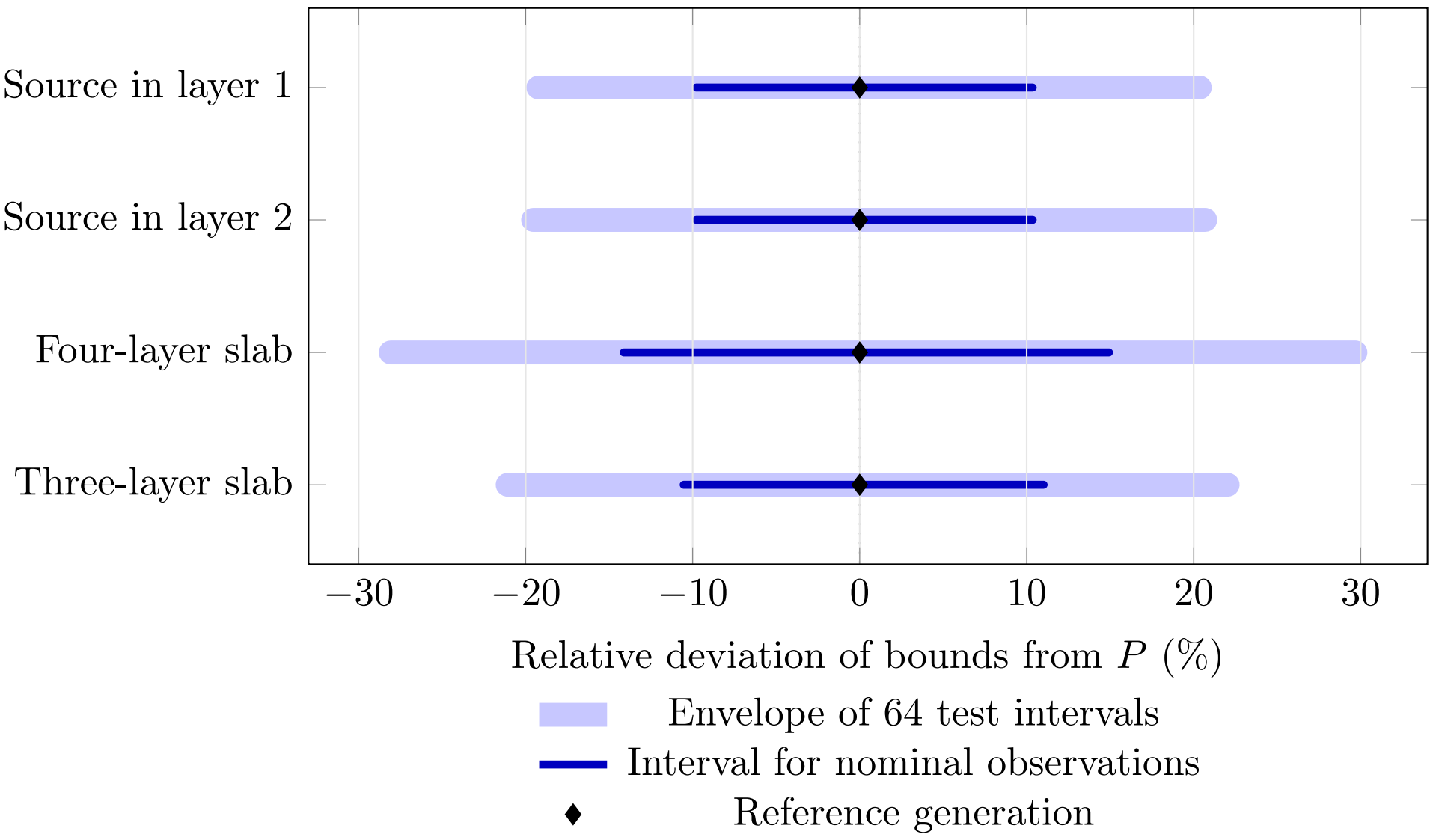

Figure~\ref{fig:interval} presents numerical verification for four nonnegative-source benchmarks: two locations of a source in a two-layer slab, a four-layer slab, and a thermally balanced three-layer slab with a nonuniform source. The corresponding optimal nominal design is used in each case. Resistance and temperature errors are specified as in the benchmark example. Mean temperatures are computed by the finite-volume method (80 cells per layer).

For each problem, $2^6=64$ combinations of extreme values of four resistances and two temperature errors were checked, giving 256 tests in total. All checks in the computational archive satisfy the criterion for inclusion of the reference generation with a tolerance of $10^{-8}$ in the units used. Direct comparison of the stored values without tolerance revealed two deviations from the corresponding interval bound smaller than $10^{-12}$ for the three-layer slab.

To resolve this ambiguity, the same 256 combinations were additionally checked using the analytical expression \eqref{eq:interval_f} in exact rational arithmetic. The true $P$ and $\Phi$ were evaluated by integration of the prescribed layerwise source polynomials, and $S$, $A$, nominal designs and interval bounds by analytical formulae. Inclusion was confirmed in all 256 tests without numerical tolerance; in the two cases mentioned, the true generation coincides exactly with the corresponding interval bound. This is consistent with Theorem~\ref{thm:interval}. Enumeration of benchmark combinations illustrates the estimate but does not replace its proof for the entire admissible class of sources and errors.

\section{Numerical verification}
\subsection{Independent discretization of the direct problem}

The analytical results are checked using a finite-volume method based on local steady heat balances. The temperature field is calculated directly from \eqref{eq:heat}--\eqref{eq:boundary}, without using the observation formula \eqref{eq:observation}, the analytical temperature distribution or the reconstruction formulae.

Each of the $N$ layers is divided into $n$ control volumes of equal width within that layer. Denote the number of cells by $M=Nn$, the width of the $j$th cell $C_j$ by $\Delta_j$, its thermal conductivity by $\lambda^{(j)}$, and the unknown excess temperature at its centre by $\Theta_j$. Introduce the conductance between adjacent cell centres
\begin{equation}
g_j=\left(\frac{\Delta_j}{2\lambda^{(j)}}+
\mathcal R_j+\frac{\Delta_{j+1}}{2\lambda^{(j+1)}}\right)^{-1},
\qquad j=1,\ldots,M-1,
\label{eq:fv_g}
\end{equation}
where $\mathcal R_j$ equals the prescribed contact resistance if the common cell face coincides with an interface, and zero otherwise. At the external surfaces, the convective resistance and the resistance of half of the adjacent cell are included:
\[
g_0=\left(z_L+\frac{\Delta_1}{2\lambda^{(1)}}\right)^{-1},
\qquad
g_M=\left(z_R+\frac{\Delta_M}{2\lambda^{(M)}}\right)^{-1}.
\]
The system of local balances is
\begin{equation}
g_{j-1}(\Theta_j-\Theta_{j-1})+
g_j(\Theta_j-\Theta_{j+1})
=\int\limits_{C_j}Q(x)\,dx,\qquad j=1,\ldots,M,
\label{eq:fv_balance}
\end{equation}
where the auxiliary external values $\Theta_0=\Theta_{M+1}=0$ correspond to the known ambient temperature in the excess-temperature variable. The right-hand side is evaluated using 12-point Gaussian quadrature in each cell. For the polynomial profiles in the benchmarks, this quadrature is exact in exact arithmetic. System \eqref{eq:fv_balance} is tridiagonal and is solved using a banded linear solver.

The numerical counterpart of observation \eqref{eq:Y} and the residual of the integrated heat balance are defined, respectively, by
\begin{equation}
Y_n=\frac{1}{d}\sum_{j=1}^{M}\Delta_j\Theta_j,\qquad
e_{\rm bal}=\left|g_0\Theta_1+g_M\Theta_M-
\sum_{j=1}^{M}\int\limits_{C_j} Q(x)\,dx\right|.
\label{eq:fv_Y}
\end{equation}
The values $Y_n$ obtained in different heat transfer regimes are used in formulae \eqref{eq:P2_sym}, \eqref{eq:P3_sym} and \eqref{eq:P2_matched}. The reference value of $P$ is calculated separately by analytical integration of the prescribed profiles and is used neither in the direct solver nor in the reconstruction formulae.

\subsection{Benchmark parameters}

In all tests $d=1$, and quantities are expressed in consistent illustrative units. Three geometries are used, as listed in Table~\ref{tab:geometries}. Geometry I satisfies $A=S/2$, whereas geometries II--III do not. The four-layer slab has one perfect interface.

\begin{table}[htbp]
\centering
\caption{Geometric and thermophysical parameters of the slabs}
\label{tab:geometries}
\small
\renewcommand{\arraystretch}{1.12}
\setlength{\tabcolsep}{4pt}
\begin{tabular}{c|c|c|c}
\hline
Geometry & Layer widths & Conductivities & Contact resistances\\
\hline
I   & $(0.25;0.5;0.25)$ & $(1.8;0.7;1.8)$ & $(0.1;0.1)$\\
II  & $(0.4;0.6)$ & $(1;5)$ & $0.35$\\
III & $(0.17;0.23;0.31;0.29)$ & $(0.6;3;1.1;5)$ & $(0.12;0;0.08)$\\
\hline
\end{tabular}
\end{table}

Let $\ell_i=x_i-x_{i-1}$ be the thickness of layer $i$, and $t=(x-x_{i-1})/\ell_i\in(0,1)$ its local dimensionless coordinate. Five benchmark sources are specified by layerwise polynomials $q_i(t)$ in Table~\ref{tab:profiles}. For each configuration, the reference integrated generation is calculated as
\[
P=\sum_{i=1}^{N}\ell_i\int\limits_0^1 q_i(t)\,dt .
\]

\begin{table}[htbp]
\centering
\caption{Layerwise source profiles in the five benchmarks}
\label{tab:profiles}
\small
\renewcommand{\arraystretch}{1.12}
\setlength{\tabcolsep}{4.5pt}
\begin{tabular}{c c|c c c c}
\hline
Test & Geometry & $q_1(t)$ & $q_2(t)$ & $q_3(t)$ & $q_4(t)$\\
\hline
1 & I & $1+5t$ & $7-3t+2t^2$ & $2+t+4t^2$ & \textemdash{}\\
2 & II & $16$ & $0$ & \textemdash{} & \textemdash{}\\
3 & II & $0$ & $32/3$ & \textemdash{} & \textemdash{}\\
4 & III & $1+8t$ & $6-5t+3t^2$ & $4+2t^2$ & $0.5+3t$\\
5 & III & $-4+t$ & $7+2t$ & $-2+t$ & $8-3t$\\
\hline
\end{tabular}
\end{table}

Tests 2 and 3 differ in the location of the nonnegative source but have the same $P=6.4$; Test 1 has a nonuniform source in a thermally balanced slab. Test 5 checks the applicability of the identification formulae to sign-changing sources. The interval estimate of Theorem~\ref{thm:interval} does not apply to this case.

The resistances in the symmetric experiments are $z_1=1/3$, $z_2=1/20$ and $z_3=1/8$. For the matched experiments, $z_L,z_R\in[0.05;1]$ and the optimal nominal design \eqref{eq:optimal_pair} is applied. Computations are performed on meshes with $n=10,20,40,80,160$ cells per layer.

\subsection{Comparison of responses in symmetric experiments}

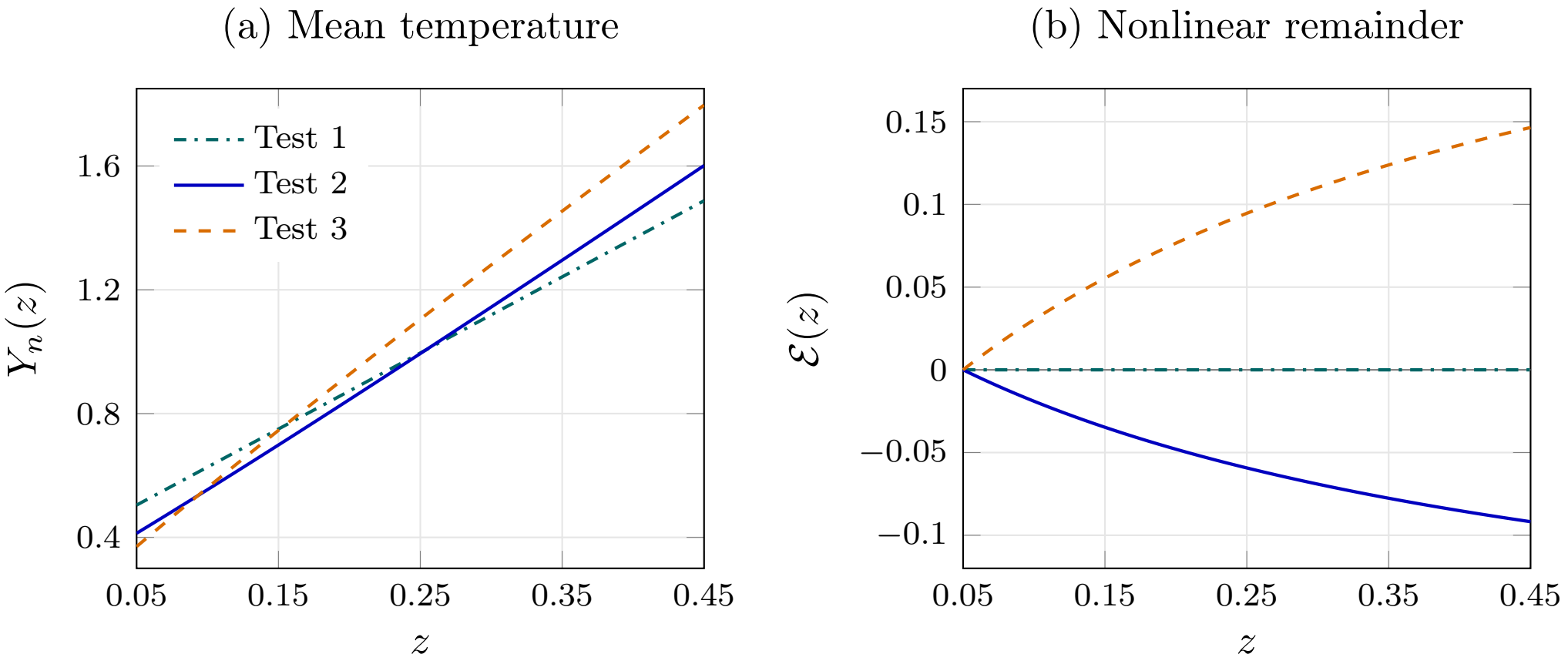
\begin{figure}[htbp]
\centering
\makebox[\textwidth][c]{%
\begin{tikzpicture}[baseline=(current bounding box.north)]
\begin{axis}[
width=0.45\textwidth,height=5.7cm,
title={(a) Mean temperature},title style={font=\small},
xlabel={$z$},ylabel={$Y_n(z)$},
xmin=.05,xmax=.45,ymin=.3,ymax=1.85,
xtick={.05,.15,.25,.35,.45},xticklabel style={/pgf/number format/fixed,/pgf/number format/precision=2},ytick={.4,.8,1.2,1.6},
grid=major,grid style={gray!20},tick label style={font=\scriptsize},label style={font=\small},
legend style={at={(.04,.96)},anchor=north west,draw=none,fill=white,font=\scriptsize},
]
\addplot[teal!80!black,thick,dashdotted,no marks] coordinates {(0.05,0.50432327243) (0.0525,0.51046910576) (0.055,0.5166149391) (0.0575,0.52276077243) (0.06,0.52890660576) (0.0625,0.5350524391) (0.065,0.54119827243) (0.0675,0.54734410576) (0.07,0.5534899391) (0.0725,0.55963577243) (0.075,0.56578160576) (0.0775,0.5719274391) (0.08,0.57807327243) (0.0825,0.58421910576) (0.085,0.5903649391) (0.0875,0.59651077243) (0.09,0.60265660576) (0.0925,0.6088024391) (0.095,0.61494827243) (0.0975,0.62109410576) (0.1,0.6272399391) (0.1025,0.63338577243) (0.105,0.63953160576) (0.1075,0.6456774391) (0.11,0.65182327243) (0.1125,0.65796910576) (0.115,0.6641149391) (0.1175,0.67026077243) (0.12,0.67640660576) (0.1225,0.6825524391) (0.125,0.68869827243) (0.1275,0.69484410576) (0.13,0.7009899391) (0.1325,0.70713577243) (0.135,0.71328160576) (0.1375,0.7194274391) (0.14,0.72557327243) (0.1425,0.73171910576) (0.145,0.7378649391) (0.1475,0.74401077243) (0.15,0.75015660576) (0.1525,0.7563024391) (0.155,0.76244827243) (0.1575,0.76859410576) (0.16,0.7747399391) (0.1625,0.78088577243) (0.165,0.78703160576) (0.1675,0.7931774391) (0.17,0.79932327243) (0.1725,0.80546910576) (0.175,0.8116149391) (0.1775,0.81776077243) (0.18,0.82390660576) (0.1825,0.8300524391) (0.185,0.83619827243) (0.1875,0.84234410576) (0.19,0.8484899391) (0.1925,0.85463577243) (0.195,0.86078160576) (0.1975,0.8669274391) (0.2,0.87307327243) (0.2025,0.87921910576) (0.205,0.8853649391) (0.2075,0.89151077243) (0.21,0.89765660576) (0.2125,0.9038024391) (0.215,0.90994827243) (0.2175,0.91609410576) (0.22,0.9222399391) (0.2225,0.92838577243) (0.225,0.93453160576) (0.2275,0.9406774391) (0.23,0.94682327243) (0.2325,0.95296910576) (0.235,0.9591149391) (0.2375,0.96526077243) (0.24,0.97140660576) (0.2425,0.9775524391) (0.245,0.98369827243) (0.2475,0.98984410576) (0.25,0.9959899391) (0.2525,1.0021357724) (0.255,1.0082816058) (0.2575,1.0144274391) (0.26,1.0205732724) (0.2625,1.0267191058) (0.265,1.0328649391) (0.2675,1.0390107724) (0.27,1.0451566058) (0.2725,1.0513024391) (0.275,1.0574482724) (0.2775,1.0635941058) (0.28,1.0697399391) (0.2825,1.0758857724) (0.285,1.0820316058) (0.2875,1.0881774391) (0.29,1.0943232724) (0.2925,1.1004691058) (0.295,1.1066149391) (0.2975,1.1127607724) (0.3,1.1189066058) (0.3025,1.1250524391) (0.305,1.1311982724) (0.3075,1.1373441058) (0.31,1.1434899391) (0.3125,1.1496357724) (0.315,1.1557816058) (0.3175,1.1619274391) (0.32,1.1680732724) (0.3225,1.1742191058) (0.325,1.1803649391) (0.3275,1.1865107724) (0.33,1.1926566058) (0.3325,1.1988024391) (0.335,1.2049482724) (0.3375,1.2110941058) (0.34,1.2172399391) (0.3425,1.2233857724) (0.345,1.2295316058) (0.3475,1.2356774391) (0.35,1.2418232724) (0.3525,1.2479691058) (0.355,1.2541149391) (0.3575,1.2602607724) (0.36,1.2664066058) (0.3625,1.2725524391) (0.365,1.2786982724) (0.3675,1.2848441058) (0.37,1.2909899391) (0.3725,1.2971357724) (0.375,1.3032816058) (0.3775,1.3094274391) (0.38,1.3155732724) (0.3825,1.3217191058) (0.385,1.3278649391) (0.3875,1.3340107724) (0.39,1.3401566058) (0.3925,1.3463024391) (0.395,1.3524482724) (0.3975,1.3585941058) (0.4,1.3647399391) (0.4025,1.3708857724) (0.405,1.3770316058) (0.4075,1.3831774391) (0.41,1.3893232724) (0.4125,1.3954691058) (0.415,1.4016149391) (0.4175,1.4077607724) (0.42,1.4139066058) (0.4225,1.4200524391) (0.425,1.4261982724) (0.4275,1.4323441058) (0.43,1.4384899391) (0.4325,1.4446357724) (0.435,1.4507816058) (0.4375,1.4569274391) (0.44,1.4630732724) (0.4425,1.4692191058) (0.445,1.4753649391) (0.4475,1.4815107724) (0.45,1.4876566058)};
\addlegendentry{Test 1}
\addplot[blue!75!black,thick,no marks] coordinates {(0.05,0.41325752577) (0.0525,0.42021589744) (0.055,0.42718489796) (0.0575,0.43416436548) (0.06,0.44115414141) (0.0625,0.44815407035) (0.065,0.455164) (0.0675,0.46218378109) (0.07,0.46921326733) (0.0725,0.47625231527) (0.075,0.48330078431) (0.0775,0.49035853659) (0.08,0.49742543689) (0.0825,0.50450135266) (0.085,0.51158615385) (0.0875,0.51867971292) (0.09,0.52578190476) (0.0925,0.53289260664) (0.095,0.54001169811) (0.0975,0.54713906103) (0.1,0.55427457944) (0.1025,0.56141813953) (0.105,0.56856962963) (0.1075,0.57572894009) (0.11,0.5828959633) (0.1125,0.59007059361) (0.115,0.59725272727) (0.1175,0.60444226244) (0.12,0.6116390991) (0.1225,0.61884313901) (0.125,0.62605428571) (0.1275,0.63327244444) (0.13,0.64049752212) (0.1325,0.64772942731) (0.135,0.65496807018) (0.1375,0.66221336245) (0.14,0.66946521739) (0.1425,0.67672354978) (0.145,0.68398827586) (0.1475,0.6912593133) (0.15,0.6985365812) (0.1525,0.70582) (0.155,0.71310949153) (0.1575,0.7204049789) (0.16,0.72770638655) (0.1625,0.73501364017) (0.165,0.74232666667) (0.1675,0.74964539419) (0.17,0.75696975207) (0.1725,0.76429967078) (0.175,0.77163508197) (0.1775,0.77897591837) (0.18,0.78632211382) (0.1825,0.79367360324) (0.185,0.80103032258) (0.1875,0.80839220884) (0.19,0.8157592) (0.1925,0.82313123506) (0.195,0.83050825397) (0.1975,0.83789019763) (0.2,0.84527700787) (0.2025,0.85266862745) (0.205,0.860065) (0.2075,0.86746607004) (0.21,0.87487178295) (0.2125,0.88228208494) (0.215,0.88969692308) (0.2175,0.89711624521) (0.22,0.90454) (0.2225,0.91196813688) (0.225,0.91940060606) (0.2275,0.92683735849) (0.23,0.93427834586) (0.2325,0.9417235206) (0.235,0.94917283582) (0.2375,0.95662624535) (0.24,0.9640837037) (0.2425,0.97154516605) (0.245,0.97901058824) (0.2475,0.98647992674) (0.25,0.99395313869) (0.2525,1.0014301818) (0.255,1.0089110145) (0.2575,1.0163955957) (0.26,1.0238838849) (0.2625,1.0313758423) (0.265,1.0388714286) (0.2675,1.046370605) (0.27,1.0538733333) (0.2725,1.061379576) (0.275,1.0688892958) (0.2775,1.0764024561) (0.28,1.083919021) (0.2825,1.0914389547) (0.285,1.0989622222) (0.2875,1.1064887889) (0.29,1.1140186207) (0.2925,1.1215516838) (0.295,1.1290879452) (0.2975,1.136627372) (0.3,1.144169932) (0.3025,1.1517155932) (0.305,1.1592643243) (0.3075,1.1668160943) (0.31,1.1743708725) (0.3125,1.1819286288) (0.315,1.1894893333) (0.3175,1.1970529568) (0.32,1.2046194702) (0.3225,1.2121888449) (0.325,1.2197610526) (0.3275,1.2273360656) (0.33,1.2349138562) (0.3325,1.2424943974) (0.335,1.2500776623) (0.3375,1.2576636246) (0.34,1.2652522581) (0.3425,1.272843537) (0.345,1.2804374359) (0.3475,1.2880339297) (0.35,1.2956329936) (0.3525,1.3032346032) (0.355,1.3108387342) (0.3575,1.3184453628) (0.36,1.3260544654) (0.3625,1.3336660188) (0.365,1.34128) (0.3675,1.3488963863) (0.37,1.3565151553) (0.3725,1.3641362848) (0.375,1.3717597531) (0.3775,1.3793855385) (0.38,1.3870136196) (0.3825,1.3946439755) (0.385,1.4022765854) (0.3875,1.4099114286) (0.39,1.4175484848) (0.3925,1.4251877341) (0.395,1.4328291566) (0.3975,1.4404727327) (0.4,1.4481184431) (0.4025,1.4557662687) (0.405,1.4634161905) (0.4075,1.4710681899) (0.41,1.4787222485) (0.4125,1.4863783481) (0.415,1.4940364706) (0.4175,1.5016965982) (0.42,1.5093587135) (0.4225,1.5170227988) (0.425,1.5246888372) (0.4275,1.5323568116) (0.43,1.5400267052) (0.4325,1.5476985014) (0.435,1.5553721839) (0.4375,1.5630477364) (0.44,1.5707251429) (0.4425,1.5784043875) (0.445,1.5860854545) (0.4475,1.5937683286) (0.45,1.6014529943)};
\addlegendentry{Test 2}
\addplot[orange!85!black,thick,dashed,no marks] coordinates {(0.05,0.37027928866) (0.0525,0.37994146154) (0.055,0.38958667347) (0.0575,0.39921518274) (0.06,0.40882724242) (0.0625,0.4184231005) (0.065,0.428003) (0.0675,0.4375671791) (0.07,0.44711587129) (0.0725,0.45664930542) (0.075,0.46616770588) (0.0775,0.47567129268) (0.08,0.48516028155) (0.0825,0.49463488406) (0.085,0.50409530769) (0.0875,0.51354175598) (0.09,0.52297442857) (0.0925,0.53239352133) (0.095,0.54179922642) (0.0975,0.55119173239) (0.1,0.5605712243) (0.1025,0.56993788372) (0.105,0.57929188889) (0.1075,0.58863341475) (0.11,0.59796263303) (0.1125,0.60727971233) (0.115,0.61658481818) (0.1175,0.62587811312) (0.12,0.63515975676) (0.1225,0.64442990583) (0.125,0.65368871429) (0.1275,0.66293633333) (0.13,0.6721729115) (0.1325,0.68139859471) (0.135,0.69061352632) (0.1375,0.69981784716) (0.14,0.70901169565) (0.1425,0.71819520779) (0.145,0.72736851724) (0.1475,0.73653175536) (0.15,0.74568505128) (0.1525,0.75482853192) (0.155,0.76396232203) (0.1575,0.7730865443) (0.16,0.78220131933) (0.1625,0.79130676569) (0.165,0.800403) (0.1675,0.80949013693) (0.17,0.81856828926) (0.1725,0.8276375679) (0.175,0.83669808197) (0.1775,0.84574993878) (0.18,0.8547932439) (0.1825,0.86382810121) (0.185,0.8728546129) (0.1875,0.88187287952) (0.19,0.890883) (0.1925,0.89988507171) (0.195,0.90887919048) (0.1975,0.91786545059) (0.2,0.92684394488) (0.2025,0.93581476471) (0.205,0.944778) (0.2075,0.9537337393) (0.21,0.96268206977) (0.2125,0.97162307722) (0.215,0.98055684615) (0.2175,0.98948345977) (0.22,0.998403) (0.2225,1.0073155475) (0.225,1.0162211818) (0.2275,1.0251199811) (0.23,1.0340120226) (0.2325,1.042897382) (0.235,1.0517761343) (0.2375,1.0606483532) (0.24,1.0695141111) (0.2425,1.0783734797) (0.245,1.0872265294) (0.2475,1.0960733297) (0.25,1.1049139489) (0.2525,1.1137484545) (0.255,1.122576913) (0.2575,1.1313993899) (0.26,1.1402159496) (0.2625,1.1490266559) (0.265,1.1578315714) (0.2675,1.166630758) (0.27,1.1754242766) (0.2725,1.1842121873) (0.275,1.1929945493) (0.2775,1.2017714211) (0.28,1.2105428601) (0.2825,1.2193089233) (0.285,1.2280696667) (0.2875,1.2368251453) (0.29,1.2455754138) (0.2925,1.2543205258) (0.295,1.2630605342) (0.2975,1.2717954915) (0.3,1.280525449) (0.3025,1.2892504576) (0.305,1.2979705676) (0.3075,1.3066858283) (0.31,1.3153962886) (0.3125,1.3241019967) (0.315,1.332803) (0.3175,1.3414993455) (0.32,1.3501910795) (0.3225,1.3588782475) (0.325,1.3675608947) (0.3275,1.3762390656) (0.33,1.3849128039) (0.3325,1.3935821531) (0.335,1.4022471558) (0.3375,1.4109078544) (0.34,1.4195642903) (0.3425,1.4282165048) (0.345,1.4368645385) (0.3475,1.4455084313) (0.35,1.4541482229) (0.3525,1.4627839524) (0.355,1.4714156582) (0.3575,1.4800433785) (0.36,1.4886671509) (0.3625,1.4972870125) (0.365,1.505903) (0.3675,1.5145151495) (0.37,1.5231234969) (0.3725,1.5317280774) (0.375,1.5403289259) (0.3775,1.5489260769) (0.38,1.5575195644) (0.3825,1.566109422) (0.385,1.5746956829) (0.3875,1.5832783799) (0.39,1.5918575455) (0.3925,1.6004332115) (0.395,1.6090054096) (0.3975,1.6175741712) (0.4,1.6261395269) (0.4025,1.6347015075) (0.405,1.6432601429) (0.4075,1.6518154629) (0.41,1.660367497) (0.4125,1.6689162743) (0.415,1.6774618235) (0.4175,1.686004173) (0.42,1.6945433509) (0.4225,1.7030793848) (0.425,1.7116123023) (0.4275,1.7201421304) (0.43,1.728668896) (0.4325,1.7371926254) (0.435,1.7457133448) (0.4375,1.7542310802) (0.44,1.7627458571) (0.4425,1.7712577009) (0.445,1.7797666364) (0.4475,1.7882726884) (0.45,1.7967758814)};
\addlegendentry{Test 3}
\end{axis}
\end{tikzpicture}\hspace{0.5em}%
\begin{tikzpicture}[baseline=(current bounding box.north)]
\begin{axis}[
width=0.45\textwidth,height=5.7cm,
title={(b) Nonlinear remainder},title style={font=\small},
xlabel={$z$},ylabel={$\mathcal E(z)$},
xmin=.05,xmax=.45,ymin=-.12,ymax=.17,
xtick={.05,.15,.25,.35,.45},xticklabel style={/pgf/number format/fixed,/pgf/number format/precision=2},ytick={-.1,-.05,0,.05,.1,.15},yticklabel style={/pgf/number format/fixed,/pgf/number format/precision=2},
grid=major,grid style={gray!20},tick label style={font=\scriptsize},label style={font=\small},
]
\addplot[gray,thin,no marks,forget plot] coordinates {(.05,0) (.45,0)};
\addplot[teal!80!black,thick,dashdotted,no marks] coordinates {(0.05,0) (0.0525,2.0050801297e-14) (0.055,3.0348987212e-14) (0.0575,4.9956566661e-14) (0.06,8.6437801361e-14) (0.0625,5.9986737799e-14) (0.065,6.0722260553e-14) (0.0675,7.4940054162e-15) (0.07,3.4541813854e-14) (0.0725,-2.5458801733e-14) (0.075,5.5545845701e-14) (0.0775,2.5118795932e-14) (0.08,-5.3637649877e-14) (0.0825,1.4849232954e-15) (0.085,1.1657341759e-14) (0.0875,4.45060655e-14) (0.09,-2.9254376699e-14) (0.0925,4.8197557057e-14) (0.095,7.5800477006e-14) (0.0975,1.3182510639e-13) (0.1,-1.2767564783e-14) (0.1025,3.3140157285e-14) (0.105,-5.0792703377e-15) (0.1075,9.8338004406e-14) (0.11,7.3469008655e-14) (0.1125,7.4301675923e-14) (0.115,-2.6340041259e-14) (0.1175,8.3322237998e-14) (0.12,3.1863400807e-14) (0.1225,6.9055872132e-14) (0.125,1.2601031329e-14) (0.1275,9.6950225625e-14) (0.13,-7.0748962244e-14) (0.1325,1.0094702851e-13) (0.135,-5.0293103016e-14) (0.1375,7.5439654523e-14) (0.14,-7.2691852537e-14) (0.1425,-8.0851991768e-14) (0.145,-2.9698465909e-15) (0.1475,5.8952842608e-14) (0.15,1.554867346e-13) (0.1525,-1.1401990463e-13) (0.155,-1.9595436385e-14) (0.1575,-2.5091040357e-14) (0.16,1.2784218129e-13) (0.1625,7.6605388699e-14) (0.165,-1.1235457009e-13) (0.1675,1.2551071293e-13) (0.17,1.2695400287e-13) (0.1725,1.9018120412e-13) (0.175,1.6020518245e-13) (0.1775,2.7533531011e-14) (0.18,1.2639889135e-13) (0.1825,-1.8152146453e-14) (0.185,1.3178347302e-13) (0.1875,-1.1762812946e-13) (0.19,-2.0872192863e-14) (0.1925,8.4987572535e-14) (0.195,4.4464432136e-14) (0.1975,-1.9573231924e-13) (0.2,2.1954660312e-13) (0.2025,5.4845017416e-14) (0.205,6.5669691907e-14) (0.2075,-4.4964032497e-15) (0.21,2.0983215165e-13) (0.2125,2.6728619318e-13) (0.215,-5.5067062021e-14) (0.2175,-2.0611290452e-13) (0.22,-9.3092200615e-14) (0.2225,6.4170890823e-14) (0.225,-4.5463632858e-14) (0.2275,-1.7513768213e-13) (0.23,2.9254376699e-13) (0.2325,8.0768725041e-14) (0.235,2.1849189125e-13) (0.2375,3.3772984409e-13) (0.24,9.0982776868e-14) (0.2425,1.7275070263e-13) (0.245,2.6773028239e-13) (0.2475,1.7241763572e-13) (0.25,1.8429702209e-13) (0.2525,1.96009875e-13) (0.255,1.3489209749e-13) (0.2575,-2.6534330289e-14) (0.26,-2.9087843245e-13) (0.2625,1.8651746814e-14) (0.265,6.5170091545e-14) (0.2675,9.514611321e-14) (0.27,-2.209343819e-14) (0.2725,7.9936057773e-14) (0.275,4.0900616227e-13) (0.2775,3.5194069881e-14) (0.28,1.1024514635e-13) (0.2825,-9.4479979396e-14) (0.285,2.4558133305e-13) (0.2875,6.2616578589e-14) (0.29,1.6886492205e-13) (0.2925,2.0139445667e-13) (0.295,-2.6068036618e-13) (0.2975,4.0489833708e-13) (0.3,-8.8262730458e-14) (0.3025,6.5170091545e-14) (0.305,2.2160051572e-13) (0.3075,-2.7289281945e-13) (0.31,2.8677060726e-13) (0.3125,2.3059332221e-13) (0.315,5.0304205246e-13) (0.3175,3.9923619966e-13) (0.32,3.4416913763e-13) (0.3225,1.4599432774e-13) (0.325,3.2585045773e-13) (0.3275,-1.9551027464e-13) (0.33,8.970602039e-14) (0.3325,-1.7252865803e-13) (0.335,-1.0091927294e-13) (0.3375,-1.7263968033e-13) (0.34,2.1938006967e-13) (0.3425,-1.8418599979e-13) (0.345,2.1949109197e-13) (0.3475,1.7685852782e-13) (0.35,-2.162714452e-13) (0.3525,2.4291679779e-13) (0.355,3.4972025276e-14) (0.3575,4.2355008389e-13) (0.36,2.1327384303e-13) (0.3625,-2.4868995752e-13) (0.365,1.7696955013e-13) (0.3675,4.779510121e-13) (0.37,-7.4285022578e-13) (0.3725,4.2710279757e-13) (0.375,2.8932412022e-13) (0.3775,3.9768188742e-13) (0.38,6.0185190165e-13) (0.3825,6.6646688168e-13) (0.385,3.1052937999e-13) (0.3875,-1.667554983e-13) (0.39,2.7089441801e-13) (0.3925,-1.2401191185e-13) (0.395,9.2703622556e-14) (0.3975,4.9749093733e-13) (0.4,2.3736568266e-13) (0.4025,-4.8527848406e-13) (0.405,1.1091128016e-13) (0.4075,1.9051427103e-13) (0.41,5.7776006201e-13) (0.4125,-1.1690648449e-13) (0.415,8.5820239804e-14) (0.4175,-4.4486636597e-13) (0.42,5.5333515547e-13) (0.4225,1.8007817459e-13) (0.425,-1.8651746814e-14) (0.4275,5.2058357625e-13) (0.43,6.1206595348e-13) (0.4325,-1.1501910535e-13) (0.435,1.2234657731e-13) (0.4375,1.4477308241e-13) (0.44,4.9349413445e-13) (0.4425,-3.604894161e-13) (0.445,-3.9035441546e-13) (0.4475,-2.0183854588e-13) (0.45,-3.6548541971e-13)};
\addplot[blue!75!black,thick,no marks] coordinates {(0.05,0) (0.0525,-0.0010416283373) (0.055,-0.002072627814) (0.0575,-0.0030931602909) (0.06,-0.0041033843591) (0.0625,-0.0051034554214) (0.065,-0.0060935257732) (0.0675,-0.0070737446787) (0.07,-0.0080442584465) (0.0725,-0.0090052105023) (0.075,-0.0099567414595) (0.0775,-0.010898989188) (0.08,-0.01183208888) (0.0825,-0.012756173116) (0.085,-0.013671371927) (0.0875,-0.014577812855) (0.09,-0.015475621011) (0.0925,-0.016364919138) (0.095,-0.01724582766) (0.0975,-0.01811846474) (0.1,-0.018982946334) (0.1025,-0.019839386238) (0.105,-0.020687896144) (0.1075,-0.021528585681) (0.11,-0.02236156247) (0.1125,-0.023186932166) (0.115,-0.0240047985) (0.1175,-0.02481526333) (0.12,-0.025618426674) (0.1225,-0.02641438676) (0.125,-0.027203240059) (0.1275,-0.027985081329) (0.13,-0.028760003649) (0.1325,-0.02952809846) (0.135,-0.030289455598) (0.1375,-0.031044163328) (0.14,-0.031792308382) (0.1425,-0.03253397599) (0.145,-0.033269249911) (0.1475,-0.033998212468) (0.15,-0.034720944577) (0.1525,-0.035437525773) (0.155,-0.036148034248) (0.1575,-0.03685254687) (0.16,-0.037551139218) (0.1625,-0.038243885606) (0.165,-0.038930859106) (0.1675,-0.039612131582) (0.17,-0.040287773707) (0.1725,-0.040957854991) (0.175,-0.041622443806) (0.1775,-0.042281607406) (0.18,-0.042935411952) (0.1825,-0.043583922534) (0.185,-0.044227203193) (0.1875,-0.044865316938) (0.19,-0.045498325773) (0.1925,-0.046126290713) (0.195,-0.046749271805) (0.1975,-0.047367328145) (0.2,-0.047980517899) (0.2025,-0.048588898322) (0.205,-0.049192525773) (0.2075,-0.049791455734) (0.21,-0.050385742827) (0.2125,-0.050975440831) (0.215,-0.051560602696) (0.2175,-0.052141280562) (0.22,-0.052717525773) (0.2225,-0.053289388891) (0.225,-0.053856919712) (0.2275,-0.054420167283) (0.23,-0.054979179909) (0.2325,-0.055534005174) (0.235,-0.056084689952) (0.2375,-0.05663128042) (0.24,-0.057173822069) (0.2425,-0.057712359721) (0.245,-0.058246937538) (0.2475,-0.058777599033) (0.25,-0.059304387087) (0.2525,-0.059827343955) (0.255,-0.06034651128) (0.2575,-0.060861930105) (0.26,-0.061373640881) (0.2625,-0.061881683479) (0.265,-0.062386097202) (0.2675,-0.062886920791) (0.27,-0.06338419244) (0.2725,-0.063877949801) (0.275,-0.064368229999) (0.2775,-0.064855069633) (0.28,-0.065338504794) (0.2825,-0.065818571069) (0.285,-0.066295303551) (0.2875,-0.066768736846) (0.29,-0.067238905084) (0.2925,-0.067705841924) (0.295,-0.068169580568) (0.2975,-0.06863015376) (0.3,-0.069087593801) (0.3025,-0.069541932553) (0.305,-0.069993201449) (0.3075,-0.070441431497) (0.31,-0.07088665329) (0.3125,-0.071328897011) (0.315,-0.07176819244) (0.3175,-0.072204568963) (0.32,-0.072638055575) (0.3225,-0.073068680889) (0.325,-0.073496473141) (0.3275,-0.0739214602) (0.33,-0.074343669564) (0.3325,-0.074763128379) (0.335,-0.075179863436) (0.3375,-0.075593901178) (0.34,-0.076005267708) (0.3425,-0.076413988796) (0.345,-0.076820089876) (0.3475,-0.077223596061) (0.35,-0.077624532143) (0.3525,-0.078022922599) (0.355,-0.078418791596) (0.3575,-0.078812162997) (0.36,-0.079203060365) (0.3625,-0.079591506964) (0.365,-0.079977525773) (0.3675,-0.080361139481) (0.37,-0.080742370494) (0.3725,-0.081121240944) (0.375,-0.081497772687) (0.3775,-0.081871987312) (0.38,-0.082243906142) (0.3825,-0.082613550238) (0.385,-0.082980940407) (0.3875,-0.083346097202) (0.39,-0.083709040925) (0.3925,-0.084069791634) (0.395,-0.084428369147) (0.3975,-0.084784793041) (0.4,-0.085139082659) (0.4025,-0.085491257117) (0.405,-0.085841335297) (0.4075,-0.086189335862) (0.41,-0.086535277253) (0.4125,-0.086879177691) (0.415,-0.087221055185) (0.4175,-0.087560927533) (0.42,-0.087898812323) (0.4225,-0.088234726939) (0.425,-0.088568688564) (0.4275,-0.088900714179) (0.43,-0.089230820571) (0.4325,-0.089559024333) (0.435,-0.089885341865) (0.4375,-0.090209789384) (0.44,-0.090532382917) (0.4425,-0.090853138309) (0.445,-0.091172071228) (0.4475,-0.091489197162) (0.45,-0.091804531423)};
\addplot[orange!85!black,thick,dashed,no marks] coordinates {(0.05,0) (0.0525,0.0016621728787) (0.055,0.0033073848096) (0.0575,0.0049358940814) (0.06,0.0065479537645) (0.0625,0.0081438118428) (0.065,0.0097237113402) (0.0675,0.011287890445) (0.07,0.012836582627) (0.0725,0.014370016759) (0.075,0.015888417223) (0.0775,0.017392004023) (0.08,0.018880992894) (0.0825,0.020355595398) (0.085,0.021816019033) (0.0875,0.023262467321) (0.09,0.024695139912) (0.0925,0.026114232667) (0.095,0.027519937755) (0.0975,0.028912443735) (0.1,0.030291935639) (0.1025,0.031658595061) (0.105,0.033012600229) (0.1075,0.034354126087) (0.11,0.035683344368) (0.1125,0.037000423669) (0.115,0.038305529522) (0.1175,0.039598824462) (0.12,0.040880468097) (0.1225,0.04215061717) (0.125,0.043409425626) (0.1275,0.044657044674) (0.13,0.045893622845) (0.1325,0.047119306054) (0.135,0.048334237656) (0.1375,0.049538558502) (0.14,0.050732406992) (0.1425,0.051915919133) (0.145,0.053089228582) (0.1475,0.054252466705) (0.15,0.055405762622) (0.1525,0.056549243255) (0.155,0.057683033374) (0.1575,0.058807255644) (0.16,0.059922030668) (0.1625,0.061027477031) (0.165,0.06212371134) (0.1675,0.06321084827) (0.17,0.064289000597) (0.1725,0.065358279241) (0.175,0.066418793308) (0.1775,0.067470650116) (0.18,0.068513955243) (0.1825,0.069548812555) (0.185,0.070575324244) (0.1875,0.071593590858) (0.19,0.07260371134) (0.1925,0.073605783054) (0.195,0.074599901817) (0.1975,0.075586161933) (0.2,0.076564656222) (0.2025,0.077535476046) (0.205,0.07849871134) (0.2075,0.07945445064) (0.21,0.080402781108) (0.2125,0.08134378856) (0.215,0.082277557494) (0.2175,0.08320417111) (0.22,0.08412371134) (0.2225,0.085036258869) (0.225,0.085941893159) (0.2275,0.086840692472) (0.23,0.087732733897) (0.2325,0.088618093363) (0.235,0.089496845669) (0.2375,0.0903690645) (0.24,0.091234822452) (0.2425,0.092094191045) (0.245,0.092947240752) (0.2475,0.093794041011) (0.25,0.094634660245) (0.2525,0.095469165886) (0.255,0.096297624384) (0.2575,0.097120101232) (0.26,0.09793666098) (0.2625,0.098747367254) (0.265,0.099552282769) (0.2675,0.10035146935) (0.27,0.10114498794) (0.2725,0.10193289862) (0.275,0.10271526064) (0.2775,0.10349213239) (0.28,0.10426357148) (0.2825,0.10502963469) (0.285,0.10579037801) (0.2875,0.10654585667) (0.29,0.10729612513) (0.2925,0.10804123711) (0.295,0.10878124559) (0.2975,0.10951620281) (0.3,0.11024616032) (0.3025,0.11097116897) (0.305,0.11169127891) (0.3075,0.11240653962) (0.31,0.11311699993) (0.3125,0.113822708) (0.315,0.11452371134) (0.3175,0.11522005686) (0.32,0.11591179081) (0.3225,0.11659895886) (0.325,0.11728160608) (0.3275,0.11795977691) (0.33,0.11863351526) (0.3325,0.11930286444) (0.335,0.11996786718) (0.3375,0.12062856571) (0.34,0.12128500166) (0.3425,0.12193721616) (0.345,0.1225852498) (0.3475,0.12322914265) (0.35,0.12386893427) (0.3525,0.12450466372) (0.355,0.12513636957) (0.3575,0.12576408989) (0.36,0.12638786228) (0.3625,0.12700772388) (0.365,0.12762371134) (0.3675,0.12823586087) (0.37,0.12884420823) (0.3725,0.12944878874) (0.375,0.13004963727) (0.3775,0.13064678826) (0.38,0.13124027576) (0.3825,0.13183013336) (0.385,0.13241639427) (0.3875,0.13299909128) (0.39,0.13357825679) (0.3925,0.13415392282) (0.395,0.13472612098) (0.3975,0.13529488251) (0.4,0.13586023829) (0.4025,0.1364222188) (0.405,0.1369808542) (0.4075,0.13753617425) (0.41,0.13808820838) (0.4125,0.13863698568) (0.415,0.13918253487) (0.4175,0.13972488436) (0.42,0.14026406222) (0.4225,0.14080009618) (0.425,0.14133301367) (0.4275,0.14186284177) (0.43,0.14238960729) (0.4325,0.1429133367) (0.435,0.14343405617) (0.4375,0.14395179157) (0.44,0.14446656848) (0.4425,0.14497841219) (0.445,0.1454873477) (0.4475,0.14599339972) (0.45,0.1464965927)};
\end{axis}
\end{tikzpicture}}
\caption{Mean excess temperature (a) and the remainder relative to linear growth of slope $P/2$ (b). For Test 1, the remainder is indistinguishable from zero on the scale of the plot. For Tests 2 and 3, with identical integrated generation, the sign and magnitude of the remainder depend on source location.}
\label{fig:sym_response}
\end{figure}

Figure~\ref{fig:sym_response} shows $Y_n(z)$ for Tests 1--3 on the mesh $n=160$, and the remainder $\mathcal E(z)=Y_n(z)-Y_n(z_0)-P(z-z_0)/2$ for $z_0=0.05$. According to \eqref{eq:sym_canonical}, this remainder characterizes the contribution of the nonlinear term.

\subsection{Results of integrated generation recovery}

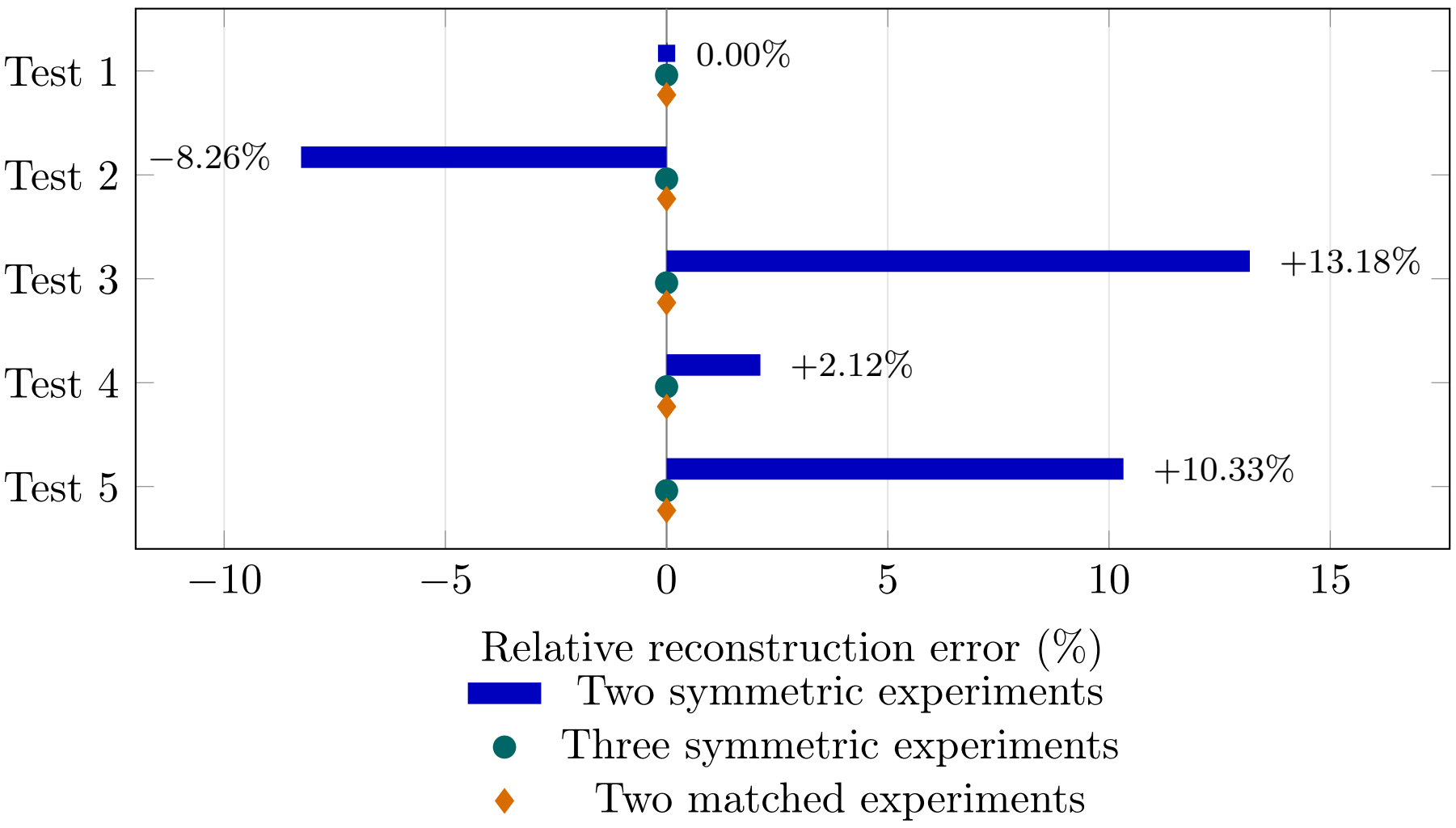
\begin{figure}[htbp]
\centering
\begin{tikzpicture}
\begin{axis}[
width=.86\textwidth,height=6.0cm,
xmin=-12,xmax=17.7,ymin=-.6,ymax=4.6,y dir=reverse,
xlabel={Relative reconstruction error (\%)},
ytick={0,1,2,3,4},yticklabels={Test 1,Test 2,Test 3,Test 4,Test 5},
xtick={-10,-5,0,5,10,15},
xmajorgrids=true,grid style={gray!20},
tick label style={font=\small},label style={font=\small},
legend style={at={(.5,-.20)},anchor=north,legend columns=1,draw=none,fill=none,font=\small},
]
\addplot[gray,thin,no marks,forget plot] coordinates {(0,-.6) (0,4.6)};
\addplot[blue!75!black,line width=5pt,no marks,forget plot] coordinates {(0,-0.17) (0.00000000,-0.17)};
\addplot[blue!75!black,only marks,mark=square*,mark size=1.8pt,forget plot] coordinates {(0,-0.17)};
\node[anchor=west,font=\scriptsize] at (axis cs:0.30000000,-0.17) {$0.00\%$};
\addplot[teal!80!black,only marks,mark=*,mark size=2.5pt,forget plot] coordinates {(8.4199314188e-11,0.04)};
\addplot[orange!85!black,only marks,mark=diamond*,mark size=2.7pt,forget plot] coordinates {(-2.2924035551e-11,0.23)};
\addplot[blue!75!black,line width=5pt,no marks,forget plot] coordinates {(0,0.83) (-8.26128765,0.83)};
\node[anchor=east,font=\scriptsize] at (axis cs:-8.56128765,0.83) {$-8.26\%$};
\addplot[teal!80!black,only marks,mark=*,mark size=2.5pt,forget plot] coordinates {(-2.5229818235e-11,1.04)};
\addplot[orange!85!black,only marks,mark=diamond*,mark size=2.7pt,forget plot] coordinates {(6.9014238768e-11,1.23)};
\addplot[blue!75!black,line width=5pt,no marks,forget plot] coordinates {(0,1.83) (13.18290583,1.83)};
\node[anchor=west,font=\scriptsize] at (axis cs:13.48290583,1.83) {$+13.18\%$};
\addplot[teal!80!black,only marks,mark=*,mark size=2.5pt,forget plot] coordinates {(-3.2321367804e-11,2.04)};
\addplot[orange!85!black,only marks,mark=diamond*,mark size=2.7pt,forget plot] coordinates {(7.7562956058e-11,2.23)};
\addplot[blue!75!black,line width=5pt,no marks,forget plot] coordinates {(0,2.83) (2.12048338,2.83)};
\node[anchor=west,font=\scriptsize] at (axis cs:2.42048338,2.83) {$+2.12\%$};
\addplot[teal!80!black,only marks,mark=*,mark size=2.5pt,forget plot] coordinates {(-7.2908587277e-10,3.04)};
\addplot[orange!85!black,only marks,mark=diamond*,mark size=2.7pt,forget plot] coordinates {(1.6609352723e-11,3.23)};
\addplot[blue!75!black,line width=5pt,no marks,forget plot] coordinates {(0,3.83) (10.32627128,3.83)};
\node[anchor=west,font=\scriptsize] at (axis cs:10.62627128,3.83) {$+10.33\%$};
\addplot[teal!80!black,only marks,mark=*,mark size=2.5pt,forget plot] coordinates {(-6.4605398371e-10,4.04)};
\addplot[orange!85!black,only marks,mark=diamond*,mark size=2.7pt,forget plot] coordinates {(2.7395221801e-11,4.23)};
\addlegendimage{blue!75!black,line width=5pt,no marks}
\addlegendentry{Two symmetric experiments}
\addlegendimage{teal!80!black,only marks,mark=*,mark size=2.5pt}
\addlegendentry{Three symmetric experiments}
\addlegendimage{orange!85!black,only marks,mark=diamond*,mark size=2.7pt}
\addlegendentry{Two matched experiments}
\end{axis}
\end{tikzpicture}
\caption{Relative reconstruction error $100(\widehat P-P)/P$ for three experimental designs. A systematic bias is observed for two symmetric observations in asymmetric slabs; the errors of the two valid designs are indistinguishable from zero on the scale of the figure.}
\label{fig:rec_errors}
\end{figure}

Table~\ref{tab:reconstruction} and Figure~\ref{fig:rec_errors} compare three reconstruction methods. Let $P_{\mathrm{c}2}$ denote the estimate obtained from the slope of the line through two symmetric observations, $P_{\mathrm{c}3}$ the reconstruction from three symmetric observations by \eqref{eq:P3_sym}, and $P_{\mathrm{a}2}$ the reconstruction from two matched experiments by \eqref{eq:P2_matched}. No measurement errors are introduced into the observations in this comparison.

\begin{table}[htbp]
\centering
\caption{Results of integrated generation recovery for $n=160$}
\label{tab:reconstruction}
\renewcommand{\arraystretch}{1.12}
\setlength{\tabcolsep}{8pt}
\begin{tabular}{c|r r r r}
\hline
Test & $P$ & $P_{\mathrm{c}2}$ & $P_{\mathrm{c}3}$ & $P_{\mathrm{a}2}$\\
\hline
1 & $4.916667$ & $4.916667$ & $4.916667$ & $4.916667$\\
2 & $6.400000$ & $5.871278$ & $6.400000$ & $6.400000$\\
3 & $6.400000$ & $7.243706$ & $6.400000$ & $6.400000$\\
4 & $3.911667$ & $3.994613$ & $3.911667$ & $3.911667$\\
5 & $2.665000$ & $2.940195$ & $2.665000$ & $2.665000$\\
\hline
\end{tabular}
\end{table}

In Test 1, where $A=S/2$, all three methods give the reference generation to computational accuracy. In Tests 2--5, applying the two-point formula \eqref{eq:P2_sym} outside its applicability condition produces systematic errors consistent with \eqref{eq:bias_sym}. In particular, for the same $P=6.4$, the estimates in Tests 2 and 3 deviate from the true value in opposite directions (by approximately $-8.26\%$ and $+13.18\%$). The maximum absolute deviations from the reference generation for the valid three-point symmetric and two-point matched reconstructions are respectively $2.86\cdot10^{-11}$ and $4.97\cdot10^{-12}$ (bounds rounded upwards across the five tests).

The optimal design was additionally checked for both asymmetric geometries: a scan of 501 ratios $V/X$ and a local numerical search yield maximum sensitivities of $0.431637630303$ and $0.435432748943$, with relative discrepancies from the analytical maxima smaller than $10^{-9}$. This checks the computational implementation of Theorem~\ref{thm:optimal}; it is not a proof of optimality.

\subsection{Mesh convergence and interpretation of accuracy}

\begin{figure}[htbp]
\centering
\begin{tikzpicture}
\begin{loglogaxis}[
width=.86\textwidth,height=6.1cm,
log basis x=2,log basis y=10,
xmin=8,xmax=100,ymin=2e-7,ymax=2.5e-3,
xlabel={Cells per layer, $n$},ylabel={$|Y_n-Y_{2n}|$},
xtick={10,20,40,80},xticklabels={10,20,40,80},
ytick={1e-6,1e-5,1e-4,1e-3},
grid=major,grid style={gray!20},
tick label style={font=\small},label style={font=\small},
legend style={at={(.5,-.19)},anchor=north,legend columns=3,column sep=6pt,draw=none,fill=none,font=\small},
]
\addplot[teal!80!black,thick,mark=*,mark size=2.4pt] coordinates {(10,0.0014964709408) (20,0.000374194271417) (40,9.35533513775e-05) (80,2.33886365393e-05)};
\addlegendentry{Test 1}
\addplot[blue!75!black,thick,dashed,mark=square*,mark size=2.4pt] coordinates {(10,0.00128) (20,0.000319999999989) (40,8.00000000098e-05) (80,2.00000000348e-05)};
\addlegendentry{Test 2}
\addplot[orange!85!black,thick,dashdotted,mark=triangle*,mark size=2.4pt] coordinates {(10,0.000576000000003) (20,0.000143999999972) (40,3.59999999491e-05) (80,9.00000003856e-06)};
\addlegendentry{Test 3}
\addplot[red!70!black,thick,dotted,mark=diamond*,mark size=2.4pt] coordinates {(10,0.000200723212337) (20,5.01937584844e-05) (40,1.25492491337e-05) (80,3.13736317459e-06)};
\addlegendentry{Test 4}
\addplot[black,thick,dashdotted,mark=x,mark size=2.4pt] coordinates {(10,2.60413847012e-05) (20,6.51034628918e-06) (40,1.62758670319e-06) (80,4.06896492167e-07)};
\addlegendentry{Test 5}
\addplot[gray,thick,dashed,no marks] coordinates {(10,.0004) (80,.00000625)};
\addlegendentry{Reference $n^{-2}$}
\end{loglogaxis}
\end{tikzpicture}
\caption{Differences between mean temperatures on successive meshes in the first symmetric regime. A line of slope $-2$ on the log--log plot provides a reference for the observed convergence rate. The difference between results on adjacent meshes is not directly an error with respect to the exact solution.}
\label{fig:mesh}
\end{figure}
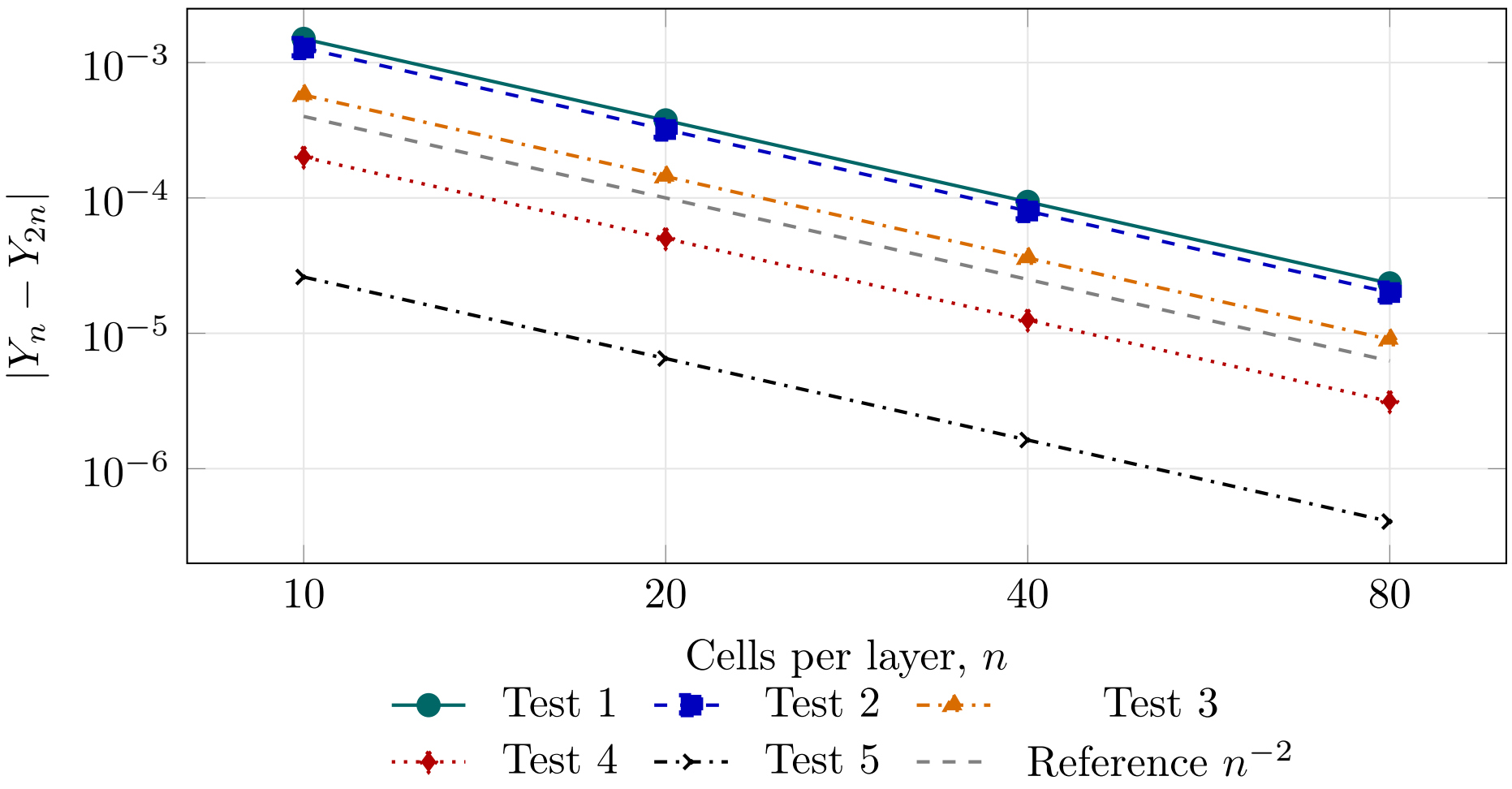

A small discrepancy between reconstructed and reference generation does not by itself imply equally accurate numerical temperature fields. To examine the behaviour of the direct solver, Figure~\ref{fig:mesh} shows the differences $|Y_n-Y_{2n}|$ in the first symmetric regime $z=1/3$ when the number of cells per layer is successively doubled. The observed ratio of successive differences is close to four in all five tests, consistent with second-order mesh convergence of the mean temperatures investigated.

For all five profiles, exact mean temperatures were also obtained by direct layerwise integration of polynomials in rational arithmetic, determining the initial flux from the right boundary condition (without using \eqref{eq:observation}). Comparing 125 values on five meshes gives a maximum absolute error of $1.996\cdot10^{-3}$ at $n=10$ and $7.797\cdot10^{-6}$ at $n=160$ (rounded upwards). This confirms second-order convergence for the mean temperatures studied, not machine accuracy of the field. The high reconstruction accuracy arises because the discrete scheme preserves the algebraic structure of the observation operator. On the layer-aligned mesh, $S,A$ are preserved exactly (the midpoint rule applies to $A$), and the sum of the right-hand sides of the discrete balances equals $P$ under exact integration. Thus the discrete observation has the form \eqref{eq:observation} with the same $S,A,P$ and common discrete functionals in place of $\Phi,B$ in all experiments. The reconstruction formulae eliminate these functionals even on a coarse mesh. Agreement of reconstructed generation with the reference value is not an independent measure of temperature-field accuracy. The maximum residual of the discrete energy balance \eqref{eq:fv_Y}, over all 25 combinations of test and mesh, does not exceed $3.55\cdot10^{-12}$.

The original solver, parameters and all computational data, including exact interval checks and comparison against the continuous solution, are retained in the verification component (version 1.2) of the published computational dataset (version 1.0.0)~\cite{siasiev2026dataset}. Rerunning the original tests with NumPy 2.3.5 and SciPy 1.17.0 reproduced eight result files. The numerical results verify the consistency of the computational implementation with the analytical model, but do not constitute experimental validation of the physical assumptions.

\section{Physical interpretation and limitations of the model}
\subsection{Dimensional example of matched experiments}

We give a dimensional illustration of the two-layer reference problem in Sections 3.3 and 4.3. Let the length, thermal conductivity and power per unit area scales be $d_0=0.02$ m, $\lambda_0=0.2$ W/(m$\cdot$K) and $P_0=10$ W/m$^2$, respectively. The corresponding resistance and excess temperature scales are
\[
R_0=\frac{d_0}{\lambda_0}=0.1\ \text{m}^2\!\cdot\!\text{K/W},
\qquad
\theta_0=P_0R_0=1\ \text{K}.
\]
The parameters are chosen to check the order of magnitude; no specific materials or equipment were selected.

Consider a slab of thickness $20$ mm consisting of layers of thickness $8$ and $12$ mm with thermal conductivities $0.2$ and $1$ W/(m$\cdot$K), respectively. The internal contact resistance is $R_1=0.035$ m$^2\cdot$K/W. Then
\[
S=0.087\ \text{m}^2\!\cdot\!\text{K/W},\qquad
A=0.0566\ \text{m}^2\!\cdot\!\text{K/W}.
\]
For two possible source locations, let
\[
\begin{aligned}
Q^{(1)}(x)&=\begin{cases}
8000\ \text{W/m}^3,&0<x<0.008\ \text{m},\\
0,&0.008\ \text{m}<x<0.02\ \text{m},
\end{cases}\\[0.3em]
Q^{(2)}(x)&=\begin{cases}
0,&0<x<0.008\ \text{m},\\
\dfrac{64}{0.012}\ \text{W/m}^3,&0.008\ \text{m}<x<0.02\ \text{m},
\end{cases}
\end{aligned}
\]
For both sources, $P=64$ W/m$^2$. For example, for a specimen with a square surface of side length $250$ mm, the total generated power is $4$ W. For this geometry, the one-dimensional assumption requires verification: in particular, under natural convection, heat transfer may be nonuniform across the specimen surface.

Impose the following constraint on nominal boundary resistances: $z_L,z_R\in[0.005;0.1]$ m$^2\cdot$K/W. Theorem~\ref{thm:optimal} yields the design in Table~\ref{tab:physical_plan}. Here $h_L,h_R$ are equivalent heat transfer coefficients in the boundary law \eqref{eq:boundary}, rather than characteristics of a predetermined convective cooling method; the tabulated parameters are rounded.

\begin{table}[htbp]
\centering
\caption{Nominal resistances and equivalent heat transfer coefficients}
\label{tab:physical_plan}
\renewcommand{\arraystretch}{1.15}
\setlength{\tabcolsep}{12pt}
\begin{tabular}{l|r r}
\hline
Quantity & Experiment 1 & Experiment 2\\
\hline
$z_L$, m$^2\cdot$K/W & $0.005$ & $0.1$\\
$z_R$, m$^2\cdot$K/W & $0.020894$ & $0.1$\\
$h_L$, W/(m$^2\cdot$K) & $200$ & $10$\\
$h_R$, W/(m$^2\cdot$K) & $47.861$ & $10$\\
\hline
\end{tabular}
\end{table}

The sensitivity of this design is $K_*\approx0.043164$ m$^2\cdot$K/W, and the difference between the mean temperatures $Y_2-Y_1=PK_*\approx2.7625$ K is independent of which of the two sources is used. Within each pair of experiments, the selected source profile must remain unchanged.

\subsection{Temperature fields and measurement requirements}

\begin{figure}[htbp]
\centering
\makebox[\textwidth][c]{%
\begin{tikzpicture}[baseline=(current bounding box.north)]
\begin{axis}[
width=.45\textwidth,height=5.9cm,
title={(a) Experiment 1},title style={font=\small},
xlabel={$x$, mm},ylabel={$\theta(x)$, K},
xmin=0,xmax=20,ymin=0,ymax=4.6,
xtick={0,4,8,12,16,20},ytick={0,1,2,3,4},
grid=major,grid style={gray!20},tick label style={font=\scriptsize},label style={font=\small},
legend style={at={(.5,.95)},anchor=north,draw=none,fill=white,font=\scriptsize},
]
\addplot[gray,dotted,forget plot,no marks] coordinates {(8,0) (8,4.6)};
\addplot[blue!75!black,thick,no marks] coordinates {(0,0.24913706503) (0.025,0.25536549165) (0.075,0.2677223449) (0.125,0.27997919815) (0.175,0.29213605141) (0.225,0.30419290466) (0.275,0.31614975791) (0.325,0.32800661116) (0.375,0.33976346441) (0.425,0.35142031766) (0.475,0.36297717091) (0.525,0.37443402416) (0.575,0.38579087742) (0.625,0.39704773067) (0.675,0.40820458392) (0.725,0.41926143717) (0.775,0.43021829042) (0.825,0.44107514367) (0.875,0.45183199692) (0.925,0.46248885017) (0.975,0.47304570343) (1.025,0.48350255668) (1.075,0.49385940993) (1.125,0.50411626318) (1.175,0.51427311643) (1.225,0.52432996968) (1.275,0.53428682293) (1.325,0.54414367618) (1.375,0.55390052944) (1.425,0.56355738269) (1.475,0.57311423594) (1.525,0.58257108919) (1.575,0.59192794244) (1.625,0.60118479569) (1.675,0.61034164894) (1.725,0.61939850219) (1.775,0.62835535545) (1.825,0.6372122087) (1.875,0.64596906195) (1.925,0.6546259152) (1.975,0.66318276845) (2.025,0.6716396217) (2.075,0.67999647495) (2.125,0.6882533282) (2.175,0.69641018146) (2.225,0.70446703471) (2.275,0.71242388796) (2.325,0.72028074121) (2.375,0.72803759446) (2.425,0.73569444771) (2.475,0.74325130096) (2.525,0.75070815422) (2.575,0.75806500747) (2.625,0.76532186072) (2.675,0.77247871397) (2.725,0.77953556722) (2.775,0.78649242047) (2.825,0.79334927372) (2.875,0.80010612697) (2.925,0.80676298023) (2.975,0.81331983348) (3.025,0.81977668673) (3.075,0.82613353998) (3.125,0.83239039323) (3.175,0.83854724648) (3.225,0.84460409973) (3.275,0.85056095298) (3.325,0.85641780624) (3.375,0.86217465949) (3.425,0.86783151274) (3.475,0.87338836599) (3.525,0.87884521924) (3.575,0.88420207249) (3.625,0.88945892574) (3.675,0.89461577899) (3.725,0.89967263225) (3.775,0.9046294855) (3.825,0.90948633875) (3.875,0.914243192) (3.925,0.91890004525) (3.975,0.9234568985) (4.025,0.92791375175) (4.075,0.932270605) (4.125,0.93652745826) (4.175,0.94068431151) (4.225,0.94474116476) (4.275,0.94869801801) (4.325,0.95255487126) (4.375,0.95631172451) (4.425,0.95996857776) (4.475,0.96352543101) (4.525,0.96698228427) (4.575,0.97033913752) (4.625,0.97359599077) (4.675,0.97675284402) (4.725,0.97980969727) (4.775,0.98276655052) (4.825,0.98562340377) (4.875,0.98838025703) (4.925,0.99103711028) (4.975,0.99359396353) (5.025,0.99605081678) (5.075,0.99840767003) (5.125,1.0006645233) (5.175,1.0028213765) (5.225,1.0048782298) (5.275,1.006835083) (5.325,1.0086919363) (5.375,1.0104487895) (5.425,1.0121056428) (5.475,1.013662496) (5.525,1.0151193493) (5.575,1.0164762025) (5.625,1.0177330558) (5.675,1.018889909) (5.725,1.0199467623) (5.775,1.0209036155) (5.825,1.0217604688) (5.875,1.0225173221) (5.925,1.0231741753) (5.975,1.0237310286) (6.025,1.0241878818) (6.075,1.0245447351) (6.125,1.0248015883) (6.175,1.0249584416) (6.225,1.0250152948) (6.275,1.0249721481) (6.325,1.0248290013) (6.375,1.0245858546) (6.425,1.0242427078) (6.475,1.0237995611) (6.525,1.0232564143) (6.575,1.0226132676) (6.625,1.0218701208) (6.675,1.0210269741) (6.725,1.0200838273) (6.775,1.0190406806) (6.825,1.0178975338) (6.875,1.0166543871) (6.925,1.0153112403) (6.975,1.0138680936) (7.025,1.0123249468) (7.075,1.0106818001) (7.125,1.0089386533) (7.175,1.0070955066) (7.225,1.0051523598) (7.275,1.0031092131) (7.325,1.0009660663) (7.375,0.99872291959) (7.425,0.99637977284) (7.475,0.99393662609) (7.525,0.99139347934) (7.575,0.98875033259) (7.625,0.98600718585) (7.675,0.9831640391) (7.725,0.98022089235) (7.775,0.9771777456) (7.825,0.97403459885) (7.875,0.9707914521) (7.925,0.96744830535) (7.975,0.9640051586) (8,0.96223358523)};
\addlegendentry{$Q^{(1)}$}
\addplot[blue!75!black,thick,no marks,forget plot] coordinates {(8,0.46619304041) (8.0375,0.4656615684) (8.1125,0.46459862437) (8.1875,0.46353568035) (8.2625,0.46247273632) (8.3375,0.4614097923) (8.4125,0.46034684827) (8.4875,0.45928390425) (8.5625,0.45822096022) (8.6375,0.4571580162) (8.7125,0.45609507218) (8.7875,0.45503212815) (8.8625,0.45396918413) (8.9375,0.4529062401) (9.0125,0.45184329608) (9.0875,0.45078035205) (9.1625,0.44971740803) (9.2375,0.448654464) (9.3125,0.44759151998) (9.3875,0.44652857595) (9.4625,0.44546563193) (9.5375,0.4444026879) (9.6125,0.44333974388) (9.6875,0.44227679986) (9.7625,0.44121385583) (9.8375,0.44015091181) (9.9125,0.43908796778) (9.9875,0.43802502376) (10.0625,0.43696207973) (10.1375,0.43589913571) (10.2125,0.43483619168) (10.2875,0.43377324766) (10.3625,0.43271030363) (10.4375,0.43164735961) (10.5125,0.43058441558) (10.5875,0.42952147156) (10.6625,0.42845852754) (10.7375,0.42739558351) (10.8125,0.42633263949) (10.8875,0.42526969546) (10.9625,0.42420675144) (11.0375,0.42314380741) (11.1125,0.42208086339) (11.1875,0.42101791936) (11.2625,0.41995497534) (11.3375,0.41889203131) (11.4125,0.41782908729) (11.4875,0.41676614326) (11.5625,0.41570319924) (11.6375,0.41464025522) (11.7125,0.41357731119) (11.7875,0.41251436717) (11.8625,0.41145142314) (11.9375,0.41038847912) (12.0125,0.40932553509) (12.0875,0.40826259107) (12.1625,0.40719964704) (12.2375,0.40613670302) (12.3125,0.40507375899) (12.3875,0.40401081497) (12.4625,0.40294787094) (12.5375,0.40188492692) (12.6125,0.4008219829) (12.6875,0.39975903887) (12.7625,0.39869609485) (12.8375,0.39763315082) (12.9125,0.3965702068) (12.9875,0.39550726277) (13.0625,0.39444431875) (13.1375,0.39338137472) (13.2125,0.3923184307) (13.2875,0.39125548667) (13.3625,0.39019254265) (13.4375,0.38912959862) (13.5125,0.3880666546) (13.5875,0.38700371058) (13.6625,0.38594076655) (13.7375,0.38487782253) (13.8125,0.3838148785) (13.8875,0.38275193448) (13.9625,0.38168899045) (14.0375,0.38062604643) (14.1125,0.3795631024) (14.1875,0.37850015838) (14.2625,0.37743721435) (14.3375,0.37637427033) (14.4125,0.3753113263) (14.4875,0.37424838228) (14.5625,0.37318543826) (14.6375,0.37212249423) (14.7125,0.37105955021) (14.7875,0.36999660618) (14.8625,0.36893366216) (14.9375,0.36787071813) (15.0125,0.36680777411) (15.0875,0.36574483008) (15.1625,0.36468188606) (15.2375,0.36361894203) (15.3125,0.36255599801) (15.3875,0.36149305398) (15.4625,0.36043010996) (15.5375,0.35936716594) (15.6125,0.35830422191) (15.6875,0.35724127789) (15.7625,0.35617833386) (15.8375,0.35511538984) (15.9125,0.35405244581) (15.9875,0.35298950179) (16.0625,0.35192655776) (16.1375,0.35086361374) (16.2125,0.34980066971) (16.2875,0.34873772569) (16.3625,0.34767478166) (16.4375,0.34661183764) (16.5125,0.34554889362) (16.5875,0.34448594959) (16.6625,0.34342300557) (16.7375,0.34236006154) (16.8125,0.34129711752) (16.8875,0.34023417349) (16.9625,0.33917122947) (17.0375,0.33810828544) (17.1125,0.33704534142) (17.1875,0.33598239739) (17.2625,0.33491945337) (17.3375,0.33385650934) (17.4125,0.33279356532) (17.4875,0.33173062129) (17.5625,0.33066767727) (17.6375,0.32960473325) (17.7125,0.32854178922) (17.7875,0.3274788452) (17.8625,0.32641590117) (17.9375,0.32535295715) (18.0125,0.32429001312) (18.0875,0.3232270691) (18.1625,0.32216412507) (18.2375,0.32110118105) (18.3125,0.32003823702) (18.3875,0.318975293) (18.4625,0.31791234897) (18.5375,0.31684940495) (18.6125,0.31578646093) (18.6875,0.3147235169) (18.7625,0.31366057288) (18.8375,0.31259762885) (18.9125,0.31153468483) (18.9875,0.3104717408) (19.0625,0.30940879678) (19.1375,0.30834585275) (19.2125,0.30728290873) (19.2875,0.3062199647) (19.3625,0.30515702068) (19.4375,0.30409407665) (19.5125,0.30303113263) (19.5875,0.30196818861) (19.6625,0.30090524458) (19.7375,0.29984230056) (19.8125,0.29877935653) (19.8875,0.29771641251) (19.9625,0.29665346848) (20,0.29612199647)};
\addplot[blue!75!black,thin,densely dotted,no marks,forget plot] coordinates {(8,0.96223358523) (8,0.46619304041)};
\addplot[orange!85!black,thick,dashed,no marks] coordinates {(0,0.076231503688) (0.025,0.07813729128) (0.075,0.081948866465) (0.125,0.085760441649) (0.175,0.089572016833) (0.225,0.093383592018) (0.275,0.097195167202) (0.325,0.10100674239) (0.375,0.10481831757) (0.425,0.10862989276) (0.475,0.11244146794) (0.525,0.11625304312) (0.575,0.12006461831) (0.625,0.12387619349) (0.675,0.12768776868) (0.725,0.13149934386) (0.775,0.13531091905) (0.825,0.13912249423) (0.875,0.14293406941) (0.925,0.1467456446) (0.975,0.15055721978) (1.025,0.15436879497) (1.075,0.15818037015) (1.125,0.16199194534) (1.175,0.16580352052) (1.225,0.16961509571) (1.275,0.17342667089) (1.325,0.17723824607) (1.375,0.18104982126) (1.425,0.18486139644) (1.475,0.18867297163) (1.525,0.19248454681) (1.575,0.196296122) (1.625,0.20010769718) (1.675,0.20391927237) (1.725,0.20773084755) (1.775,0.21154242273) (1.825,0.21535399792) (1.875,0.2191655731) (1.925,0.22297714829) (1.975,0.22678872347) (2.025,0.23060029866) (2.075,0.23441187384) (2.125,0.23822344902) (2.175,0.24203502421) (2.225,0.24584659939) (2.275,0.24965817458) (2.325,0.25346974976) (2.375,0.25728132495) (2.425,0.26109290013) (2.475,0.26490447532) (2.525,0.2687160505) (2.575,0.27252762568) (2.625,0.27633920087) (2.675,0.28015077605) (2.725,0.28396235124) (2.775,0.28777392642) (2.825,0.29158550161) (2.875,0.29539707679) (2.925,0.29920865198) (2.975,0.30302022716) (3.025,0.30683180234) (3.075,0.31064337753) (3.125,0.31445495271) (3.175,0.3182665279) (3.225,0.32207810308) (3.275,0.32588967827) (3.325,0.32970125345) (3.375,0.33351282863) (3.425,0.33732440382) (3.475,0.341135979) (3.525,0.34494755419) (3.575,0.34875912937) (3.625,0.35257070456) (3.675,0.35638227974) (3.725,0.36019385493) (3.775,0.36400543011) (3.825,0.36781700529) (3.875,0.37162858048) (3.925,0.37544015566) (3.975,0.37925173085) (4.025,0.38306330603) (4.075,0.38687488122) (4.125,0.3906864564) (4.175,0.39449803159) (4.225,0.39830960677) (4.275,0.40212118195) (4.325,0.40593275714) (4.375,0.40974433232) (4.425,0.41355590751) (4.475,0.41736748269) (4.525,0.42117905788) (4.575,0.42499063306) (4.625,0.42880220824) (4.675,0.43261378343) (4.725,0.43642535861) (4.775,0.4402369338) (4.825,0.44404850898) (4.875,0.44786008417) (4.925,0.45167165935) (4.975,0.45548323454) (5.025,0.45929480972) (5.075,0.4631063849) (5.125,0.46691796009) (5.175,0.47072953527) (5.225,0.47454111046) (5.275,0.47835268564) (5.325,0.48216426083) (5.375,0.48597583601) (5.425,0.48978741119) (5.475,0.49359898638) (5.525,0.49741056156) (5.575,0.50122213675) (5.625,0.50503371193) (5.675,0.50884528712) (5.725,0.5126568623) (5.775,0.51646843749) (5.825,0.52028001267) (5.875,0.52409158785) (5.925,0.52790316304) (5.975,0.53171473822) (6.025,0.53552631341) (6.075,0.53933788859) (6.125,0.54314946378) (6.175,0.54696103896) (6.225,0.55077261415) (6.275,0.55458418933) (6.325,0.55839576451) (6.375,0.5622073397) (6.425,0.56601891488) (6.475,0.56983049007) (6.525,0.57364206525) (6.575,0.57745364044) (6.625,0.58126521562) (6.675,0.5850767908) (6.725,0.58888836599) (6.775,0.59269994117) (6.825,0.59651151636) (6.875,0.60032309154) (6.925,0.60413466673) (6.975,0.60794624191) (7.025,0.6117578171) (7.075,0.61556939228) (7.125,0.61938096746) (7.175,0.62319254265) (7.225,0.62700411783) (7.275,0.63081569302) (7.325,0.6346272682) (7.375,0.63843884339) (7.425,0.64225041857) (7.475,0.64606199376) (7.525,0.64987356894) (7.575,0.65368514412) (7.625,0.65749671931) (7.675,0.66130829449) (7.725,0.66511986968) (7.775,0.66893144486) (7.825,0.67274302005) (7.875,0.67655459523) (7.925,0.68036617041) (7.975,0.6841777456) (8,0.68608353319)};
\addlegendentry{$Q^{(2)}$}
\addplot[orange!85!black,thick,dashed,no marks,forget plot] coordinates {(8,1.219704059) (8.0375,1.2202757953) (8.1125,1.2213892678) (8.1875,1.2224727404) (8.2625,1.223526213) (8.3375,1.2245496855) (8.4125,1.2255431581) (8.4875,1.2265066306) (8.5625,1.2274401032) (8.6375,1.2283435757) (8.7125,1.2292170483) (8.7875,1.2300605208) (8.8625,1.2308739934) (8.9375,1.2316574659) (9.0125,1.2324109385) (9.0875,1.2331344111) (9.1625,1.2338278836) (9.2375,1.2344913562) (9.3125,1.2351248287) (9.3875,1.2357283013) (9.4625,1.2363017738) (9.5375,1.2368452464) (9.6125,1.2373587189) (9.6875,1.2378421915) (9.7625,1.2382956641) (9.8375,1.2387191366) (9.9125,1.2391126092) (9.9875,1.2394760817) (10.0625,1.2398095543) (10.1375,1.2401130268) (10.2125,1.2403864994) (10.2875,1.2406299719) (10.3625,1.2408434445) (10.4375,1.2410269171) (10.5125,1.2411803896) (10.5875,1.2413038622) (10.6625,1.2413973347) (10.7375,1.2414608073) (10.8125,1.2414942798) (10.8875,1.2414977524) (10.9625,1.2414712249) (11.0375,1.2414146975) (11.1125,1.2413281701) (11.1875,1.2412116426) (11.2625,1.2410651152) (11.3375,1.2408885877) (11.4125,1.2406820603) (11.4875,1.2404455328) (11.5625,1.2401790054) (11.6375,1.2398824779) (11.7125,1.2395559505) (11.7875,1.2391994231) (11.8625,1.2388128956) (11.9375,1.2383963682) (12.0125,1.2379498407) (12.0875,1.2374733133) (12.1625,1.2369667858) (12.2375,1.2364302584) (12.3125,1.2358637309) (12.3875,1.2352672035) (12.4625,1.234640676) (12.5375,1.2339841486) (12.6125,1.2332976212) (12.6875,1.2325810937) (12.7625,1.2318345663) (12.8375,1.2310580388) (12.9125,1.2302515114) (12.9875,1.2294149839) (13.0625,1.2285484565) (13.1375,1.227651929) (13.2125,1.2267254016) (13.2875,1.2257688742) (13.3625,1.2247823467) (13.4375,1.2237658193) (13.5125,1.2227192918) (13.5875,1.2216427644) (13.6625,1.2205362369) (13.7375,1.2193997095) (13.8125,1.218233182) (13.8875,1.2170366546) (13.9625,1.2158101272) (14.0375,1.2145535997) (14.1125,1.2132670723) (14.1875,1.2119505448) (14.2625,1.2106040174) (14.3375,1.2092274899) (14.4125,1.2078209625) (14.4875,1.206384435) (14.5625,1.2049179076) (14.6375,1.2034213802) (14.7125,1.2018948527) (14.7875,1.2003383253) (14.8625,1.1987517978) (14.9375,1.1971352704) (15.0125,1.1954887429) (15.0875,1.1938122155) (15.1625,1.192105688) (15.2375,1.1903691606) (15.3125,1.1886026332) (15.3875,1.1868061057) (15.4625,1.1849795783) (15.5375,1.1831230508) (15.6125,1.1812365234) (15.6875,1.1793199959) (15.7625,1.1773734685) (15.8375,1.175396941) (15.9125,1.1733904136) (15.9875,1.1713538861) (16.0625,1.1692873587) (16.1375,1.1671908313) (16.2125,1.1650643038) (16.2875,1.1629077764) (16.3625,1.1607212489) (16.4375,1.1585047215) (16.5125,1.156258194) (16.5875,1.1539816666) (16.6625,1.1516751391) (16.7375,1.1493386117) (16.8125,1.1469720843) (16.8875,1.1445755568) (16.9625,1.1421490294) (17.0375,1.1396925019) (17.1125,1.1372059745) (17.1875,1.134689447) (17.2625,1.1321429196) (17.3375,1.1295663921) (17.4125,1.1269598647) (17.4875,1.1243233373) (17.5625,1.1216568098) (17.6375,1.1189602824) (17.7125,1.1162337549) (17.7875,1.1134772275) (17.8625,1.1106907) (17.9375,1.1078741726) (18.0125,1.1050276451) (18.0875,1.1021511177) (18.1625,1.0992445903) (18.2375,1.0963080628) (18.3125,1.0933415354) (18.3875,1.0903450079) (18.4625,1.0873184805) (18.5375,1.084261953) (18.6125,1.0811754256) (18.6875,1.0780588981) (18.7625,1.0749123707) (18.8375,1.0717358433) (18.9125,1.0685293158) (18.9875,1.0652927884) (19.0625,1.0620262609) (19.1375,1.0587297335) (19.2125,1.055403206) (19.2875,1.0520466786) (19.3625,1.0486601511) (19.4375,1.0452436237) (19.5125,1.0417970962) (19.5875,1.0383205688) (19.6625,1.0348140414) (19.7375,1.0312775139) (19.8125,1.0277109865) (19.8875,1.024114459) (19.9625,1.0204879316) (20,1.0186596679)};
\addplot[orange!85!black,thin,densely dotted,no marks,forget plot] coordinates {(8,0.68608353319) (8,1.219704059)};
\end{axis}
\end{tikzpicture}\hspace{0.5em}%
\begin{tikzpicture}[baseline=(current bounding box.north)]
\begin{axis}[
width=.45\textwidth,height=5.9cm,
title={(b) Experiment 2},title style={font=\small},
xlabel={$x$, mm},ylabel={$\theta(x)$, K},
xmin=0,xmax=20,ymin=0,ymax=4.6,
xtick={0,4,8,12,16,20},ytick={0,1,2,3,4},
grid=major,grid style={gray!20},tick label style={font=\scriptsize},label style={font=\small},
]
\addplot[gray,dotted,forget plot,no marks] coordinates {(8,0) (8,4.6)};
\addplot[blue!75!black,thick,no marks,forget plot] coordinates {(0,3.7240418118) (0.025,3.7286968641) (0.075,3.7379069686) (0.125,3.7470170732) (0.175,3.7560271777) (0.225,3.7649372822) (0.275,3.7737473868) (0.325,3.7824574913) (0.375,3.7910675958) (0.425,3.7995777004) (0.475,3.8079878049) (0.525,3.8162979094) (0.575,3.8245080139) (0.625,3.8326181185) (0.675,3.840628223) (0.725,3.8485383275) (0.775,3.8563484321) (0.825,3.8640585366) (0.875,3.8716686411) (0.925,3.8791787456) (0.975,3.8865888502) (1.025,3.8938989547) (1.075,3.9011090592) (1.125,3.9082191638) (1.175,3.9152292683) (1.225,3.9221393728) (1.275,3.9289494774) (1.325,3.9356595819) (1.375,3.9422696864) (1.425,3.9487797909) (1.475,3.9551898955) (1.525,3.9615) (1.575,3.9677101045) (1.625,3.9738202091) (1.675,3.9798303136) (1.725,3.9857404181) (1.775,3.9915505226) (1.825,3.9972606272) (1.875,4.0028707317) (1.925,4.0083808362) (1.975,4.0137909408) (2.025,4.0191010453) (2.075,4.0243111498) (2.125,4.0294212544) (2.175,4.0344313589) (2.225,4.0393414634) (2.275,4.0441515679) (2.325,4.0488616725) (2.375,4.053471777) (2.425,4.0579818815) (2.475,4.0623919861) (2.525,4.0667020906) (2.575,4.0709121951) (2.625,4.0750222997) (2.675,4.0790324042) (2.725,4.0829425087) (2.775,4.0867526132) (2.825,4.0904627178) (2.875,4.0940728223) (2.925,4.0975829268) (2.975,4.1009930314) (3.025,4.1043031359) (3.075,4.1075132404) (3.125,4.1106233449) (3.175,4.1136334495) (3.225,4.116543554) (3.275,4.1193536585) (3.325,4.1220637631) (3.375,4.1246738676) (3.425,4.1271839721) (3.475,4.1295940767) (3.525,4.1319041812) (3.575,4.1341142857) (3.625,4.1362243902) (3.675,4.1382344948) (3.725,4.1401445993) (3.775,4.1419547038) (3.825,4.1436648084) (3.875,4.1452749129) (3.925,4.1467850174) (3.975,4.148195122) (4.025,4.1495052265) (4.075,4.150715331) (4.125,4.1518254355) (4.175,4.1528355401) (4.225,4.1537456446) (4.275,4.1545557491) (4.325,4.1552658537) (4.375,4.1558759582) (4.425,4.1563860627) (4.475,4.1567961672) (4.525,4.1571062718) (4.575,4.1573163763) (4.625,4.1574264808) (4.675,4.1574365854) (4.725,4.1573466899) (4.775,4.1571567944) (4.825,4.156866899) (4.875,4.1564770035) (4.925,4.155987108) (4.975,4.1553972125) (5.025,4.1547073171) (5.075,4.1539174216) (5.125,4.1530275261) (5.175,4.1520376307) (5.225,4.1509477352) (5.275,4.1497578397) (5.325,4.1484679443) (5.375,4.1470780488) (5.425,4.1455881533) (5.475,4.1439982578) (5.525,4.1423083624) (5.575,4.1405184669) (5.625,4.1386285714) (5.675,4.136638676) (5.725,4.1345487805) (5.775,4.132358885) (5.825,4.1300689895) (5.875,4.1276790941) (5.925,4.1251891986) (5.975,4.1225993031) (6.025,4.1199094077) (6.075,4.1171195122) (6.125,4.1142296167) (6.175,4.1112397213) (6.225,4.1081498258) (6.275,4.1049599303) (6.325,4.1016700348) (6.375,4.0982801394) (6.425,4.0947902439) (6.475,4.0912003484) (6.525,4.087510453) (6.575,4.0837205575) (6.625,4.079830662) (6.675,4.0758407666) (6.725,4.0717508711) (6.775,4.0675609756) (6.825,4.0632710801) (6.875,4.0588811847) (6.925,4.0543912892) (6.975,4.0498013937) (7.025,4.0451114983) (7.075,4.0403216028) (7.125,4.0354317073) (7.175,4.0304418118) (7.225,4.0253519164) (7.275,4.0201620209) (7.325,4.0148721254) (7.375,4.00948223) (7.425,4.0039923345) (7.475,3.998402439) (7.525,3.9927125436) (7.575,3.9869226481) (7.625,3.9810327526) (7.675,3.9750428571) (7.725,3.9689529617) (7.775,3.9627630662) (7.825,3.9564731707) (7.875,3.9500832753) (7.925,3.9435933798) (7.975,3.9370034843) (8,3.9336585366)};
\addplot[blue!75!black,thick,no marks,forget plot] coordinates {(8,2.9970731707) (8.0375,2.9960696864) (8.1125,2.9940627178) (8.1875,2.9920557491) (8.2625,2.9900487805) (8.3375,2.9880418118) (8.4125,2.9860348432) (8.4875,2.9840278746) (8.5625,2.9820209059) (8.6375,2.9800139373) (8.7125,2.9780069686) (8.7875,2.976) (8.8625,2.9739930314) (8.9375,2.9719860627) (9.0125,2.9699790941) (9.0875,2.9679721254) (9.1625,2.9659651568) (9.2375,2.9639581882) (9.3125,2.9619512195) (9.3875,2.9599442509) (9.4625,2.9579372822) (9.5375,2.9559303136) (9.6125,2.9539233449) (9.6875,2.9519163763) (9.7625,2.9499094077) (9.8375,2.947902439) (9.9125,2.9458954704) (9.9875,2.9438885017) (10.0625,2.9418815331) (10.1375,2.9398745645) (10.2125,2.9378675958) (10.2875,2.9358606272) (10.3625,2.9338536585) (10.4375,2.9318466899) (10.5125,2.9298397213) (10.5875,2.9278327526) (10.6625,2.925825784) (10.7375,2.9238188153) (10.8125,2.9218118467) (10.8875,2.9198048781) (10.9625,2.9177979094) (11.0375,2.9157909408) (11.1125,2.9137839721) (11.1875,2.9117770035) (11.2625,2.9097700348) (11.3375,2.9077630662) (11.4125,2.9057560976) (11.4875,2.9037491289) (11.5625,2.9017421603) (11.6375,2.8997351916) (11.7125,2.897728223) (11.7875,2.8957212544) (11.8625,2.8937142857) (11.9375,2.8917073171) (12.0125,2.8897003484) (12.0875,2.8876933798) (12.1625,2.8856864112) (12.2375,2.8836794425) (12.3125,2.8816724739) (12.3875,2.8796655052) (12.4625,2.8776585366) (12.5375,2.8756515679) (12.6125,2.8736445993) (12.6875,2.8716376307) (12.7625,2.869630662) (12.8375,2.8676236934) (12.9125,2.8656167247) (12.9875,2.8636097561) (13.0625,2.8616027875) (13.1375,2.8595958188) (13.2125,2.8575888502) (13.2875,2.8555818815) (13.3625,2.8535749129) (13.4375,2.8515679443) (13.5125,2.8495609756) (13.5875,2.847554007) (13.6625,2.8455470383) (13.7375,2.8435400697) (13.8125,2.841533101) (13.8875,2.8395261324) (13.9625,2.8375191638) (14.0375,2.8355121951) (14.1125,2.8335052265) (14.1875,2.8314982578) (14.2625,2.8294912892) (14.3375,2.8274843206) (14.4125,2.8254773519) (14.4875,2.8234703833) (14.5625,2.8214634146) (14.6375,2.819456446) (14.7125,2.8174494774) (14.7875,2.8154425087) (14.8625,2.8134355401) (14.9375,2.8114285714) (15.0125,2.8094216028) (15.0875,2.8074146341) (15.1625,2.8054076655) (15.2375,2.8034006969) (15.3125,2.8013937282) (15.3875,2.7993867596) (15.4625,2.7973797909) (15.5375,2.7953728223) (15.6125,2.7933658537) (15.6875,2.791358885) (15.7625,2.7893519164) (15.8375,2.7873449477) (15.9125,2.7853379791) (15.9875,2.7833310105) (16.0625,2.7813240418) (16.1375,2.7793170732) (16.2125,2.7773101045) (16.2875,2.7753031359) (16.3625,2.7732961672) (16.4375,2.7712891986) (16.5125,2.76928223) (16.5875,2.7672752613) (16.6625,2.7652682927) (16.7375,2.763261324) (16.8125,2.7612543554) (16.8875,2.7592473868) (16.9625,2.7572404181) (17.0375,2.7552334495) (17.1125,2.7532264808) (17.1875,2.7512195122) (17.2625,2.7492125436) (17.3375,2.7472055749) (17.4125,2.7451986063) (17.4875,2.7431916376) (17.5625,2.741184669) (17.6375,2.7391777004) (17.7125,2.7371707317) (17.7875,2.7351637631) (17.8625,2.7331567944) (17.9375,2.7311498258) (18.0125,2.7291428571) (18.0875,2.7271358885) (18.1625,2.7251289199) (18.2375,2.7231219512) (18.3125,2.7211149826) (18.3875,2.7191080139) (18.4625,2.7171010453) (18.5375,2.7150940767) (18.6125,2.713087108) (18.6875,2.7110801394) (18.7625,2.7090731707) (18.8375,2.7070662021) (18.9125,2.7050592335) (18.9875,2.7030522648) (19.0625,2.7010452962) (19.1375,2.6990383275) (19.2125,2.6970313589) (19.2875,2.6950243902) (19.3625,2.6930174216) (19.4375,2.691010453) (19.5125,2.6890034843) (19.5875,2.6869965157) (19.6625,2.684989547) (19.7375,2.6829825784) (19.8125,2.6809756098) (19.8875,2.6789686411) (19.9625,2.6769616725) (20,2.6759581882)};
\addplot[blue!75!black,thin,densely dotted,no marks,forget plot] coordinates {(8,3.9336585366) (8,2.9970731707)};
\addplot[orange!85!black,thick,dashed,no marks,forget plot] coordinates {(0,2.3637630662) (0.025,2.36671777) (0.075,2.3726271777) (0.125,2.3785365854) (0.175,2.384445993) (0.225,2.3903554007) (0.275,2.3962648084) (0.325,2.402174216) (0.375,2.4080836237) (0.425,2.4139930314) (0.475,2.419902439) (0.525,2.4258118467) (0.575,2.4317212544) (0.625,2.437630662) (0.675,2.4435400697) (0.725,2.4494494774) (0.775,2.455358885) (0.825,2.4612682927) (0.875,2.4671777004) (0.925,2.473087108) (0.975,2.4789965157) (1.025,2.4849059233) (1.075,2.490815331) (1.125,2.4967247387) (1.175,2.5026341463) (1.225,2.508543554) (1.275,2.5144529617) (1.325,2.5203623693) (1.375,2.526271777) (1.425,2.5321811847) (1.475,2.5380905923) (1.525,2.544) (1.575,2.5499094077) (1.625,2.5558188153) (1.675,2.561728223) (1.725,2.5676376307) (1.775,2.5735470383) (1.825,2.579456446) (1.875,2.5853658537) (1.925,2.5912752613) (1.975,2.597184669) (2.025,2.6030940767) (2.075,2.6090034843) (2.125,2.614912892) (2.175,2.6208222997) (2.225,2.6267317073) (2.275,2.632641115) (2.325,2.6385505226) (2.375,2.6444599303) (2.425,2.650369338) (2.475,2.6562787456) (2.525,2.6621881533) (2.575,2.668097561) (2.625,2.6740069686) (2.675,2.6799163763) (2.725,2.685825784) (2.775,2.6917351916) (2.825,2.6976445993) (2.875,2.703554007) (2.925,2.7094634146) (2.975,2.7153728223) (3.025,2.72128223) (3.075,2.7271916376) (3.125,2.7331010453) (3.175,2.739010453) (3.225,2.7449198606) (3.275,2.7508292683) (3.325,2.756738676) (3.375,2.7626480836) (3.425,2.7685574913) (3.475,2.774466899) (3.525,2.7803763066) (3.575,2.7862857143) (3.625,2.792195122) (3.675,2.7981045296) (3.725,2.8040139373) (3.775,2.8099233449) (3.825,2.8158327526) (3.875,2.8217421603) (3.925,2.8276515679) (3.975,2.8335609756) (4.025,2.8394703833) (4.075,2.8453797909) (4.125,2.8512891986) (4.175,2.8571986063) (4.225,2.8631080139) (4.275,2.8690174216) (4.325,2.8749268293) (4.375,2.8808362369) (4.425,2.8867456446) (4.475,2.8926550523) (4.525,2.8985644599) (4.575,2.9044738676) (4.625,2.9103832753) (4.675,2.9162926829) (4.725,2.9222020906) (4.775,2.9281114983) (4.825,2.9340209059) (4.875,2.9399303136) (4.925,2.9458397213) (4.975,2.9517491289) (5.025,2.9576585366) (5.075,2.9635679443) (5.125,2.9694773519) (5.175,2.9753867596) (5.225,2.9812961672) (5.275,2.9872055749) (5.325,2.9931149826) (5.375,2.9990243902) (5.425,3.0049337979) (5.475,3.0108432056) (5.525,3.0167526132) (5.575,3.0226620209) (5.625,3.0285714286) (5.675,3.0344808362) (5.725,3.0403902439) (5.775,3.0462996516) (5.825,3.0522090592) (5.875,3.0581184669) (5.925,3.0640278746) (5.975,3.0699372822) (6.025,3.0758466899) (6.075,3.0817560976) (6.125,3.0876655052) (6.175,3.0935749129) (6.225,3.0994843206) (6.275,3.1053937282) (6.325,3.1113031359) (6.375,3.1172125436) (6.425,3.1231219512) (6.475,3.1290313589) (6.525,3.1349407666) (6.575,3.1408501742) (6.625,3.1467595819) (6.675,3.1526689895) (6.725,3.1585783972) (6.775,3.1644878049) (6.825,3.1703972125) (6.875,3.1763066202) (6.925,3.1822160279) (6.975,3.1881254355) (7.025,3.1940348432) (7.075,3.1999442509) (7.125,3.2058536585) (7.175,3.2117630662) (7.225,3.2176724739) (7.275,3.2235818815) (7.325,3.2294912892) (7.375,3.2354006969) (7.425,3.2413101045) (7.475,3.2472195122) (7.525,3.2531289199) (7.575,3.2590383275) (7.625,3.2649477352) (7.675,3.2708571429) (7.725,3.2767665505) (7.775,3.2826759582) (7.825,3.2885853659) (7.875,3.2944947735) (7.925,3.3004041812) (7.975,3.3063135889) (8,3.3092682927)};
\addplot[orange!85!black,thick,dashed,no marks,forget plot] coordinates {(8,4.1365853659) (8.0375,4.137471777) (8.1125,4.1392145993) (8.1875,4.1409274216) (8.2625,4.1426102439) (8.3375,4.1442630662) (8.4125,4.1458858885) (8.4875,4.1474787108) (8.5625,4.1490415331) (8.6375,4.1505743554) (8.7125,4.1520771777) (8.7875,4.15355) (8.8625,4.1549928223) (8.9375,4.1564056446) (9.0125,4.1577884669) (9.0875,4.1591412892) (9.1625,4.1604641115) (9.2375,4.1617569338) (9.3125,4.1630197561) (9.3875,4.1642525784) (9.4625,4.1654554007) (9.5375,4.166628223) (9.6125,4.1677710453) (9.6875,4.1688838676) (9.7625,4.1699666899) (9.8375,4.1710195122) (9.9125,4.1720423345) (9.9875,4.1730351568) (10.0625,4.1739979791) (10.1375,4.1749308014) (10.2125,4.1758336237) (10.2875,4.176706446) (10.3625,4.1775492683) (10.4375,4.1783620906) (10.5125,4.1791449129) (10.5875,4.1798977352) (10.6625,4.1806205575) (10.7375,4.1813133798) (10.8125,4.1819762021) (10.8875,4.1826090244) (10.9625,4.1832118467) (11.0375,4.183784669) (11.1125,4.1843274913) (11.1875,4.1848403136) (11.2625,4.1853231359) (11.3375,4.1857759582) (11.4125,4.1861987805) (11.4875,4.1865916028) (11.5625,4.1869544251) (11.6375,4.1872872474) (11.7125,4.1875900697) (11.7875,4.187862892) (11.8625,4.1881057143) (11.9375,4.1883185366) (12.0125,4.1885013589) (12.0875,4.1886541812) (12.1625,4.1887770035) (12.2375,4.1888698258) (12.3125,4.1889326481) (12.3875,4.1889654704) (12.4625,4.1889682927) (12.5375,4.188941115) (12.6125,4.1888839373) (12.6875,4.1887967596) (12.7625,4.1886795819) (12.8375,4.1885324042) (12.9125,4.1883552265) (12.9875,4.1881480488) (13.0625,4.1879108711) (13.1375,4.1876436934) (13.2125,4.1873465157) (13.2875,4.187019338) (13.3625,4.1866621603) (13.4375,4.1862749826) (13.5125,4.1858578049) (13.5875,4.1854106272) (13.6625,4.1849334495) (13.7375,4.1844262718) (13.8125,4.1838890941) (13.8875,4.1833219164) (13.9625,4.1827247387) (14.0375,4.182097561) (14.1125,4.1814403833) (14.1875,4.1807532056) (14.2625,4.1800360279) (14.3375,4.1792888502) (14.4125,4.1785116725) (14.4875,4.1777044948) (14.5625,4.1768673171) (14.6375,4.1760001394) (14.7125,4.1751029617) (14.7875,4.174175784) (14.8625,4.1732186063) (14.9375,4.1722314286) (15.0125,4.1712142509) (15.0875,4.1701670732) (15.1625,4.1690898955) (15.2375,4.1679827178) (15.3125,4.1668455401) (15.3875,4.1656783624) (15.4625,4.1644811847) (15.5375,4.163254007) (15.6125,4.1619968293) (15.6875,4.1607096516) (15.7625,4.1593924739) (15.8375,4.1580452962) (15.9125,4.1566681185) (15.9875,4.1552609408) (16.0625,4.1538237631) (16.1375,4.1523565854) (16.2125,4.1508594077) (16.2875,4.14933223) (16.3625,4.1477750523) (16.4375,4.1461878746) (16.5125,4.1445706969) (16.5875,4.1429235192) (16.6625,4.1412463415) (16.7375,4.1395391638) (16.8125,4.1378019861) (16.8875,4.1360348084) (16.9625,4.1342376307) (17.0375,4.132410453) (17.1125,4.1305532753) (17.1875,4.1286660976) (17.2625,4.1267489199) (17.3375,4.1248017422) (17.4125,4.1228245645) (17.4875,4.1208173868) (17.5625,4.1187802091) (17.6375,4.1167130314) (17.7125,4.1146158537) (17.7875,4.112488676) (17.8625,4.1103314983) (17.9375,4.1081443206) (18.0125,4.1059271429) (18.0875,4.1036799652) (18.1625,4.1014027875) (18.2375,4.0990956098) (18.3125,4.0967584321) (18.3875,4.0943912544) (18.4625,4.0919940767) (18.5375,4.089566899) (18.6125,4.0871097213) (18.6875,4.0846225436) (18.7625,4.0821053659) (18.8375,4.0795581882) (18.9125,4.0769810105) (18.9875,4.0743738328) (19.0625,4.0717366551) (19.1375,4.0690694774) (19.2125,4.0663722997) (19.2875,4.063645122) (19.3625,4.0608879443) (19.4375,4.0581007666) (19.5125,4.0552835889) (19.5875,4.0524364112) (19.6625,4.0495592335) (19.7375,4.0466520558) (19.8125,4.0437148781) (19.8875,4.0407477004) (19.9625,4.0377505227) (20,4.0362369338)};
\addplot[orange!85!black,thin,densely dotted,no marks,forget plot] coordinates {(8,3.3092682927) (8,4.1365853659)};
\end{axis}
\end{tikzpicture}}
\caption{Dimensional illustration of temperature fields for two source locations at the same integrated power $P=64$ W/m$^2$. The vertical dashed line at $x=8$ mm denotes the interface; discontinuities in the curves represent temperature jumps. The vertical scales are identical in both experiments. Results of the direct finite-volume calculation.}
\label{fig:physical_fields}
\end{figure}
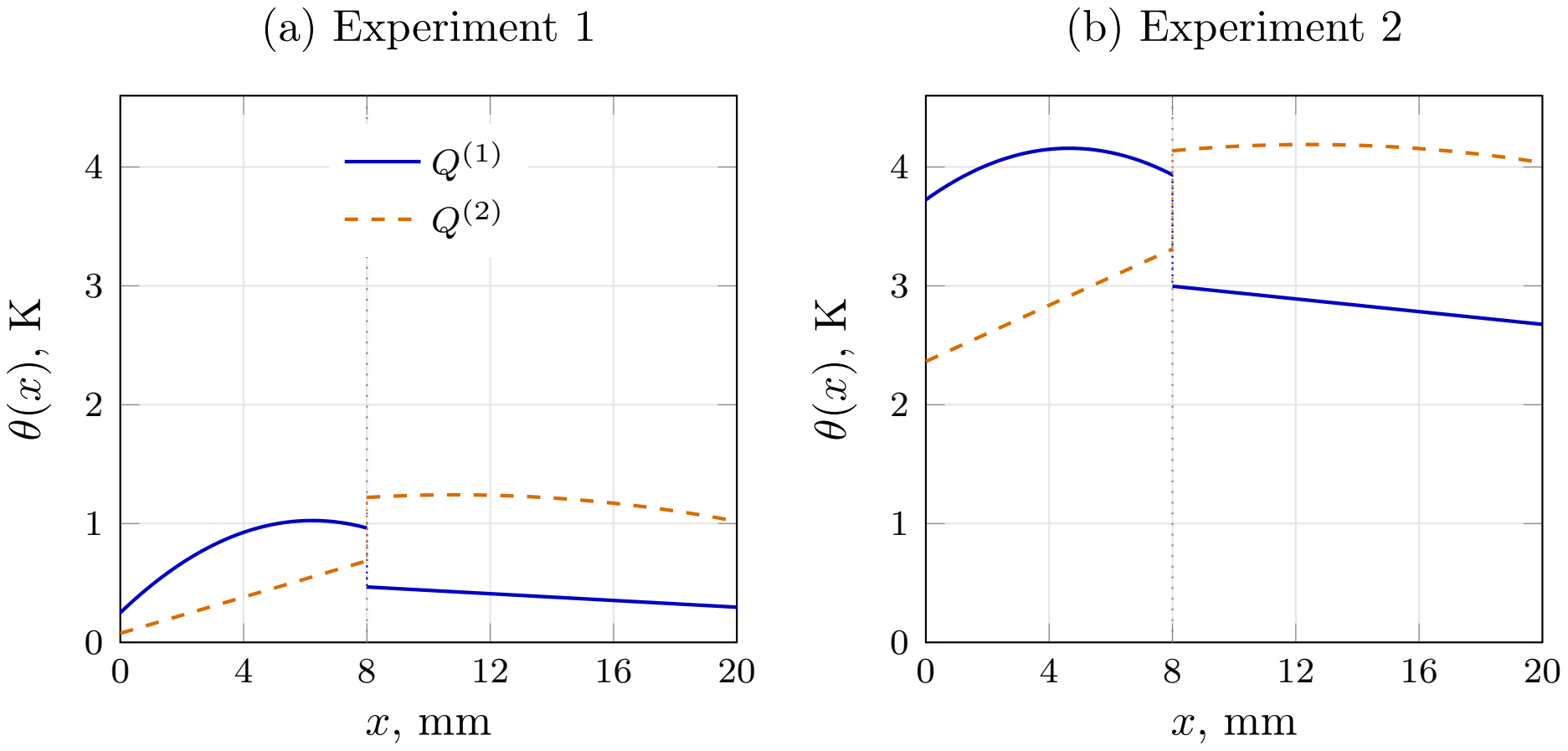

The temperature fields for the matched regimes are shown in Figure~\ref{fig:physical_fields}. The exact mean excess temperatures obtained by layerwise integration are as follows (values in K are rounded):
\[
\begin{array}{c|cc}
 &Y_1&Y_2\\\hline
Q^{(1)}&0.55630&3.3188\\
Q^{(2)}&0.86237&3.6249
\end{array}
\]
The difference is identical for the two profiles. If, however, at the same power of $64$ W/m$^2$, $Q^{(1)}$ is active in the first experiment and $Q^{(2)}$ in the second, formula \eqref{eq:P2_matched} incorrectly gives $71.091$ W/m$^2$ (a bias of $+11.08\%$). Thus constancy of the total power alone is insufficient.

Suppose that the deviation of each effective resistance from its nominal value does not exceed $2\%$, and that the total absolute error in the mean temperature measurement in each experiment does not exceed $0.1$ K. According to \eqref{eq:interval_K}, we obtain
\[
K_-\approx0.041942,\qquad K_+\approx0.044386
\quad(\text{m}^2\!\cdot\!\text{K/W}).
\]
For a nominal observed difference $\Delta Y^\delta\approx2.7625$ K, formula \eqref{eq:P_interval}, evaluated without intermediate rounding and with outward rounding of the bounds, gives $P\in[57.73;70.64]$ W/m$^2$ (the deviations of the unrounded bounds from the reference power are approximately $-9.79\%$ and $+10.36\%$).

The admissible nominal settings must be distinguished from the error intervals for effective resistances: deviations are also allowed in the neighbourhood of the extreme settings here. If the physical constraints on the equipment apply directly to actual resistance values, the feasibility of such settings requires additional verification.

With exactly known resistances and observations subject to the indicated error, the worst-case absolute reconstruction error in \eqref{eq:nominal_error} is $0.2/K_*\approx4.6335$ W/m$^2$, or about $7.24\%$ of the reference value of $64$ W/m$^2$. To achieve a target relative error of at most $5\%$ in this reference case, equal observation error bounds must satisfy $\eta_1=\eta_2\leq0.05\cdot64K_*/2\approx0.06906$ K.

With resistance uncertainty of $\pm2\%$, requiring the entire interval \eqref{eq:P_interval} to lie within $[0.95P_{\rm ref};1.05P_{\rm ref}]$ for the reference value $P_{\rm ref}=64$ W/m$^2$ reduces, for equal observation error bounds $\eta_1=\eta_2=\eta_0$, to the condition
\[
2\eta_0\leq\min\left\{
\Delta Y^\delta-0.95P_{\rm ref}K_+,
\;1.05P_{\rm ref}K_--\Delta Y^\delta
\right\}.
\]
For precisely the nominal observed difference, this gives $\eta_0\leq0.02801$ K after downward rounding. This value is a requirement on the interval width for the specified nominal reading; it does not guarantee an accuracy of $5\%$ for arbitrary realizations of all errors. Robust experimental optimization with uncertain resistances is not addressed in this work.

The two-experiment estimates based on temperature differences do not require a sensor integrating over the entire thickness. Let $\theta_1,\theta_2$ denote the excess temperature fields in the two experiments. With $Q,\lambda_i$ unchanged, their difference is affine within each layer, since $\lambda_i(\theta_2-\theta_1)''=0$ almost everywhere. Hence, for $c_i=(x_{i-1}+x_i)/2$, $\ell_i=x_i-x_{i-1}$, we have
\begin{equation}
Y_2-Y_1=\sum_{i=1}^N\frac{\ell_i}{d}
\bigl[\theta_2(c_i)-\theta_1(c_i)\bigr].
\label{eq:midpoint_difference}
\end{equation}
In the dimensional example, temperature observations at the layer midpoints ($4$ and $14$ mm) with weights $0.4$ and $0.6$ suffice. Exact calculation for both profiles gives a difference of about $2.7625$ K. The weighted readings for an individual experiment do not in general equal $Y_i$; their bias cancels only in the difference. This result also applies to Theorem~\ref{thm:interval}, which uses only the difference observation. The error budget for the difference should include instrument errors, sensor positioning errors, possible effects of the finite size of the sensing region, and errors in the weights and ambient temperature. The attainability of the required accuracy has not been established experimentally.

\subsection{Possible experimental validation procedure}

The following requirements can be formulated for a future validation apparatus.

\begin{enumerate}
\setlength{\itemsep}{2pt}
\setlength{\parsep}{0pt}
\item Maintain both thermostats at the same known temperature in each regime. Boundary resistances may be imposed by calibrated passive layers while the external surfaces are swept by a temperature-controlled fluid with high and, as far as possible, uniform heat transfer coefficients. Ideally, the fluid-side heat transfer resistance should be small compared with that of the passive layer; calibration should account for the total effective resistance. When changing the regime, it is important to maintain the pressure at the internal interfaces and their resistances. ASTM D5470-17(2024) describes the measurement of steady-state thermal resistance of electrical insulation materials~\cite{astm5470}; the applicability of this standard to our apparatus has not been established.
\item Thermal insulation or temperature control of the lateral surfaces and independent assessment of parasitic heat flows. Methods of thermal guarding and uncertainty assessment in a related metrological problem are considered in~\cite{zarr2010}; the error estimates reported there cannot be transferred directly to our apparatus.
\item Calibration of the difference observation \eqref{eq:midpoint_difference} using sensors at the layer midpoints; distributed optical fibre measurements with separation of temperature and strain signals may also be possible~\cite{zhu2019}. The effects of the sensors on the slab structure must be assessed.
\item Use of a reference source with independently measured electrical power, accounting for heat losses through the leads. Establish the first regime, wait for steady state, and then implement the second while keeping the source and internal resistances unchanged. Repeating the first regime allows reproducibility to be assessed; it is not part of the minimum number of identifying experiments.
\item Comparison of the recovered power with the independent reference value and verification that it lies within the calculated interval. Preferably, repeat the procedure with another source location at the same $P$, keeping the source unchanged within each pair of experiments.
\end{enumerate}

\subsection{Scope and limitations of the results}

If the heat transfer coefficients are known and the temperatures of both specimen surfaces are accessible, then, under the model assumptions, integrated power follows directly from the heat balance \eqref{eq:balance} in one steady-state experiment. The proposed approach is intended for a different observation setting: internal temperature measurements enabling the difference of mean temperatures, or the mean temperatures themselves, are available, whereas separate boundary observations are unavailable or insufficiently reliable. No universal advantage over calorimetry has been established.

The essential assumptions are steady one-dimensional heat transfer, known geometry, thermal conductivities and contact resistances, constancy of these parameters and of the spatial source profile between experiments, and realizability of the boundary conditions. Equal integrated source powers do not imply an unchanged spatial distribution. The results do not cover parasitic lateral losses, temperature-dependent material properties, transient heat transfer or uncertainty in internal resistances. In problems involving phase transitions~\cite{siasiev2020} and thermomechanical coupling~\cite{siasiev2026}, medium or source characteristics may be coupled to evolving fields. In particular, the dependence of thermal properties on the temperature field may invalidate the linearity of the observation operator \eqref{eq:observation}. Extending the method to such processes would require a separate justification of the original assumptions.

In the dimensional illustration, the mean temperature difference is several kelvins, but the requirements on resistance calibration, the accuracy of the integral temperature measurement and source reproducibility are substantial. Neither specific materials nor equipment were selected or tested. This study provides an analytical investigation and numerical verification of a mathematical model, not physical validation.

\section{Conclusion}

A functional inverse problem of steady one-dimensional heat conduction in a multilayer slab with thermal resistances at the internal interfaces and external surfaces has been investigated. Rather than reconstructing the spatial source distribution, the objective is to determine its integrated power per unit area from thickness-averaged temperatures in different steady-state regimes.

The mathematical contribution comprises identifiability criteria, an optimal matched design and an interval estimate; the observation representation and independence of the functionals underpin these results.
\begin{enumerate}
\setlength{\itemsep}{3pt}
\setlength{\parsep}{0pt}
\item A representation of the integral temperature observation in terms of three linearly independent source functionals $P,\Phi,B$ was established. The cumulative thermal resistance includes both layer resistances and concentrated contact resistances.
\item Under symmetric heat transfer, it was proved that unique determination of $P$ over the entire class of unchanged sources requires and is ensured by two experiments with distinct resistances when $A=S/2$ and three when $A\ne S/2$. Here $S$ is the total internal thermal resistance and $A$ is the mean accumulated resistance. The condition $A=S/2$ is equivalent to coincidence of the thermal resistance centre with the midplane. The criterion remains valid for the class of nonnegative sources.
\item Under independent boundary control, the necessary and sufficient condition for identifiability of $P$ from two observations is equality of the parameters $\gamma$ of the two regimes with different right boundary resistances. In this case, exact determination of the power does not require recovery of the other source functionals. A single observation is insufficient.
\item For a rectangular domain of admissible resistances, a globally optimal nominal design was found within the class of two matched experiments. Optimality concerns the worst-case absolute error with exactly known resistances and prescribed, regime-independent temperature error bounds with a positive sum. Robust optimality under resistance uncertainty has not been established.
\item For a nonnegative source of positive power and exactly known $S,A$, a guaranteed power interval was obtained provided that the lower bound on the sensitivity coefficient is positive and the noisy observations are generated within the model under the specified error bounds. The interval accounts for bounded temperature and boundary resistance errors without linearization; it is constructed from the observation difference and makes no claim to optimality with respect to the full pair of observations.
\item Independent finite-volume calculations and tests of the interval estimates agree with the analytical results. The weighted difference of temperatures at the layer midpoints suffices to obtain the mean temperature difference for an unchanged source. The dimensional illustration indicates the requirements on observation accuracy and source reproducibility.
\end{enumerate}

The results apply to a steady one-dimensional model with unchanged internal slab characteristics and spatial source profile between experiments. Where separate boundary observations are available, the proposed procedure should be compared with direct determination of power from the heat balance. Future work may investigate uncertainty in internal resistances, robust experimental design under resistance-setting errors and experimental validation of the realizability of the model. Numerical verification cannot replace such validation.

\section*{Disclosure statement}
The author declares no competing interests.

\section*{Funding}
No specific funding was received for this research.

\section*{Declaration of generative AI use}
The author used ChatGPT (OpenAI; model 6.2 Sol for the English-language manuscript) to assist in translating the author's manuscript into English, refining the scientific language, preparing LaTeX files, implementing computational procedures, and verifying numerical results. These uses supported clarity of presentation and reproducibility of the calculations. The author takes full responsibility for the scientific content, accuracy of the translation, and reliability of the results.
\section*{Data availability statement}
The computational data, Python source code, and documentation supporting the findings of this study are openly available in Zenodo, version 1.0.0~\cite{siasiev2026dataset}, at \url{https://doi.org/10.5281/zenodo.25483894}. Research data, documentation and figure materials are distributed under CC BY 4.0, and the Python source code under the MIT License.

\bibliographystyle{tfq}
\bibliography{Siasiev_AMSE_2027}

@article{haji2003,
  author = {Haji-Sheikh, A. and Beck, J. V. and Agonafer, D.},
  title = {Steady-state heat conduction in multi-layer bodies},
  journal = {International Journal of Heat and Mass Transfer},
  year = {2003},
  volume = {46},
  number = {13},
  pages = {2363--2379},
  doi = {10.1016/S0017-9310(02)00542-2},
  note = {{DOI}: 10.1016/S0017-9310(02)00542-2}
}

@article{milewski2025,
  author = {Milewski, S.},
  title = {Direct and inverse steady-state heat conduction in materials with discontinuous thermal conductivity: Hybrid difference/meshless {Monte Carlo} approaches},
  journal = {Materials},
  year = {2025},
  volume = {18},
  number = {18},
  pages = {4358},
  doi = {10.3390/ma18184358},
  note = {{DOI}: 10.3390/ma18184358}
}

@article{boychyk2026,
  author = {Boichuk, M. V. and Lazoryk, V. V.},
  title = {Solving a class of inverse heat conduction problems in an unbounded thin plate},
  journal = {Bukovinian Mathematical Journal},
  year = {2026},
  volume = {14},
  number = {2},
  pages = {110--115},
  doi = {10.31861/bmj2026.02.09},
  note = {In Ukrainian; title translated; {DOI}: 10.31861/bmj2026.02.09}
}

@article{zhou2021,
  author = {Zhou, L. and Parhizi, M. and Jain, A.},
  title = {Theoretical modeling of heat transfer in a multilayer rectangular body with spatially-varying convective heat transfer boundary condition},
  journal = {International Journal of Thermal Sciences},
  year = {2021},
  volume = {170},
  pages = {107156},
  doi = {10.1016/j.ijthermalsci.2021.107156},
  note = {{DOI}: 10.1016/j.ijthermalsci.2021.107156}
}

@article{umbricht2025,
  author = {Umbricht, G. F. and Tarzia, D. A. and Rubio, D.},
  title = {Analytical and numerical study of a convection--diffusion--reaction--source problem in multilayered materials},
  journal = {International Journal of Thermal Sciences},
  year = {2025},
  volume = {211},
  pages = {109690},
  doi = {10.1016/j.ijthermalsci.2025.109690},
  note = {{DOI}: 10.1016/j.ijthermalsci.2025.109690}
}

@article{melese1973,
  author = {Melese-d'Hospital, G. B. and Wilkins, Jr., J. E.},
  title = {Steady-state heat conduction in slabs, cylindrical and spherical shells with non-uniform heat generation},
  journal = {Nuclear Engineering and Design},
  year = {1973},
  volume = {24},
  number = {1},
  pages = {71--87},
  doi = {10.1016/0029-5493(73)90019-8},
  note = {{DOI}: 10.1016/0029-5493(73)90019-8}
}

@article{langford2022,
  author = {Langford, J. J. and McDonald, P.},
  title = {Extremizing temperature functions of rods with {Robin} boundary conditions},
  journal = {Annales Fennici Mathematici},
  year = {2022},
  volume = {47},
  number = {2},
  pages = {759--775},
  doi = {10.54330/afm.119344},
  note = {{DOI}: 10.54330/afm.119344}
}

@article{betsakos2023,
  author = {Betsakos, D. and Solynin, A.},
  title = {Temperature on rods with {Robin} boundary conditions},
  journal = {Journal of Mathematical Analysis and Applications},
  year = {2023},
  volume = {528},
  number = {2},
  pages = {127578},
  doi = {10.1016/j.jmaa.2023.127578},
  note = {{DOI}: 10.1016/j.jmaa.2023.127578}
}

@article{papadimitriou2025,
  author = {Papadimitriou, C.},
  title = {Integral means of solutions of the one-dimensional {Poisson} equation with {Robin} boundary conditions},
  journal = {Journal of Mathematical Analysis and Applications},
  year = {2025},
  volume = {541},
  number = {2},
  pages = {128706},
  doi = {10.1016/j.jmaa.2024.128706},
  note = {{DOI}: 10.1016/j.jmaa.2024.128706}
}

@article{koleva2024,
  author = {Koleva, M. N. and Vulkov, L. G.},
  title = {Numerical reconstruction of time-dependent boundary conditions to {2D} heat equation on disjoint rectangles at integral observations},
  journal = {Mathematics},
  year = {2024},
  volume = {12},
  number = {10},
  pages = {1499},
  doi = {10.3390/math12101499},
  note = {{DOI}: 10.3390/math12101499}
}

@article{hao2014,
  author = {H{\`a}o, D. N. and Thanh, P. X. and Lesnic, D. and Ivanchov, M.},
  title = {Determination of a source in the heat equation from integral observations},
  journal = {Journal of Computational and Applied Mathematics},
  year = {2014},
  volume = {264},
  pages = {82--98},
  doi = {10.1016/j.cam.2014.01.005},
  note = {{DOI}: 10.1016/j.cam.2014.01.005}
}

@article{oanh2023,
  author = {{Nguyen Thi Ngoc Oanh} and {Le Thi Thu Giang}},
  title = {The necessary optimal condition of inverse heat source problem},
  journal = {Evolution Equations and Control Theory},
  year = {2023},
  volume = {12},
  number = {5},
  pages = {1433--1446},
  doi = {10.3934/eect.2023018},
  note = {{DOI}: 10.3934/eect.2023018}
}

@article{berger2017,
  author = {Berger, J. and Dutykh, D. and Mendes, N.},
  title = {On the optimal experiment design for heat and moisture parameter estimation},
  journal = {Experimental Thermal and Fluid Science},
  year = {2017},
  volume = {81},
  pages = {109--122},
  doi = {10.1016/j.expthermflusci.2016.10.008},
  note = {{DOI}: 10.1016/j.expthermflusci.2016.10.008}
}

@article{jumabekova2020,
  author = {Jumabekova, A. and Berger, J. and Foucquier, A. and Dulikravich, G. S.},
  title = {Searching an optimal experiment observation sequence to estimate the thermal properties of a multilayer wall under real climate conditions},
  journal = {International Journal of Heat and Mass Transfer},
  year = {2020},
  volume = {155},
  pages = {119810},
  doi = {10.1016/j.ijheatmasstransfer.2020.119810},
  note = {{DOI}: 10.1016/j.ijheatmasstransfer.2020.119810}
}

@misc{astm5470,
  author = {{ASTM International}},
  title = {Standard test method for thermal transmission properties of thermally conductive electrical insulation materials},
  year = {2024},
  doi = {10.1520/D5470-17R24},
  note = {ASTM D5470-17(2024); {DOI}: 10.1520/D5470-17R24}
}

@article{zarr2010,
  author = {Zarr, R. R.},
  title = {Assessment of uncertainties for the {NIST} 1016 mm guarded-hot-plate apparatus: Extended analysis for low-density fibrous-glass thermal insulation},
  journal = {Journal of Research of the National Institute of Standards and Technology},
  year = {2010},
  volume = {115},
  number = {1},
  pages = {23--59},
  note = {{PMCID}: PMC4548527}
}

@article{zhu2019,
  author = {Zhu, P. and Xie, X. and Sun, X. and Soto, M. A.},
  title = {Distributed modular temperature-strain sensor based on optical fiber embedded in laminated composites},
  journal = {Composites Part B: Engineering},
  year = {2019},
  volume = {168},
  pages = {267--273},
  doi = {10.1016/j.compositesb.2018.12.078},
  note = {{DOI}: 10.1016/j.compositesb.2018.12.078}
}

@article{siasiev2020,
  author = {Siasiev, A. and Dreus, A. and Horbonos, S. and Balanenko, I. and Dziuba, S.},
  title = {The stressed-strained state of a rod at crystallization considering the mutual influence of temperature and mechanical fields},
  journal = {Eastern-European Journal of Enterprise Technologies},
  year = {2020},
  volume = {3},
  number = {5(105)},
  pages = {38--49},
  doi = {10.15587/1729-4061.2020.203330},
  note = {{DOI}: 10.15587/1729-4061.2020.203330}
}

@article{siasiev2026,
  author = {Siasiev, A.},
  title = {A coupled thermomechanical model with {Volterra} memory: Influence of the kernel class on relaxation asymptotics},
  journal = {Mathematics, Informatics, Physics: Science and Education},
  year = {2026},
  volume = {3},
  number = {2},
  pages = {248--261},
  doi = {10.31652/3041-1955-2026-03-02-12},
  note = {{DOI}: 10.31652/3041-1955-2026-03-02-12}
}

@misc{siasiev2026dataset,
  author = {Siasiev, Andrii},
  title = {Computational dataset for identification of integrated heat generation and optimal experiment design in multilayer slabs},
  year = {2026},
  howpublished = {Zenodo},
  doi = {10.5281/zenodo.25483894},
  note = {{Version 1.0.0} [Dataset]; {DOI}: 10.5281/zenodo.25483894}
}
\end{document}